\documentclass[10pt,fleqn]{amsproc}

\usepackage[utf8]{inputenc}
\usepackage[T1]{fontenc}
\usepackage{amsmath,amssymb,amsthm}
\usepackage{lmodern}

\usepackage{mathtools}
\usepackage{mathrsfs}
\usepackage{graphicx}

\usepackage{tikz}
\usepackage{tikz-cd}

\usetikzlibrary{arrows.meta,calc,decorations.markings,intersections}
\usepackage{xcolor}
\usepackage{hyperref}
\hypersetup{colorlinks=true,linkcolor=magenta,citecolor=blue,urlcolor=blue}

\usepackage{enumitem}

\newcommand{\textupbf}[1]{\textbf{\textup{#1}}}

\allowdisplaybreaks

\SetEnumitemKey{auto}{label=\textupbf{(\arabic*)},ref=(\arabic*),leftmargin=*}
\SetEnumitemKey{autoarabic}{label=\textupbf{(\arabic*)},ref=(\arabic*),leftmargin=*}
\SetEnumitemKey{autoalpha}{label=\textupbf{(\alph*)},ref=(\alph*),leftmargin=*}
\SetEnumitemKey{autoroman}{label=\textupbf{(\roman*)},ref=(\roman*),leftmargin=*}
\SetEnumitemKey{autoAlpha}{label=\textupbf{(\Alph*)},ref=(\Alph*),leftmargin=*}
\SetEnumitemKey{autoRoman}{label=\textupbf{(\Roman*)},ref=(\Roman*),leftmargin=*}

\newcommand{\rmop}[1]{\operatorname{#1}}

\newcommand{\bfop}[1]{\operatorname{\mathbf{#1}}}

\renewcommand{\emph}[1]{\textit{\textbf{\textcolor{blue!80!black}{#1}}}}

\numberwithin{equation}{section}
\numberwithin{figure}{section}

\newtagform{bold}{\bfseries(}{\bfseries)}
\usetagform{bold}

\newcommand{\purplebfeq}[1]{\textcolor{purple!80!black}{\bfseries(#1)}}
\newtagform{bfpurple}[\purplebfeq]{}{}
\usetagform{bfpurple}

\newcommand{\frakg}{\mathfrak{g}}

\newcommand{\bbA}{\mathbb{A}}

\newcommand{\bbC}{\mathbb{C}}

\newcommand{\bbF}{\mathbb{F}}

\newcommand{\bbH}{\mathbb{H}}

\newcommand{\bbQ}{\mathbb{Q}}
\newcommand{\bbR}{\mathbb{R}}

\newcommand{\bbZ}{\mathbb{Z}}

\newcommand{\calO}{\mathcal{O}}

\newcommand{\calV}{\mathcal{V}}

\newcommand{\scrC}{\mathscr{C}}
\newcommand{\scrD}{\mathscr{D}}

\newcommand{\scrG}{\mathscr{G}}
\newcommand{\scrH}{\mathscr{H}}
\newcommand{\scrI}{\mathscr{I}}
\newcommand{\scrJ}{\mathscr{J}}

\newcommand{\scrL}{\mathscr{L}}

\newcommand{\scrS}{\mathscr{S}}

\newcommand{\scrX}{\mathscr{X}}

\newcommand{\bfA}{\mathbf{A}}
\newcommand{\bfB}{\mathbf{B}}

\newcommand{\bfG}{\mathbf{G}}
\newcommand{\bfH}{\mathbf{H}}

\newcommand{\bfM}{\mathbf{M}}

\newcommand{\bfT}{\mathbf{T}}
\newcommand{\bfU}{\mathbf{U}}

\newcommand{\bfj}{\mathbf{j}}

\newcommand{\bfp}{\mathbf{p}}

\newcommand{\bfu}{\mathbf{u}}

\newcommand{\rmH}{\mathrm{H}}

\newcommand{\rmf}{\mathrm{f}}

\usepackage[backend=biber,maxbibnames=99,maxalphanames=5,
  giveninits=true,doi=true,isbn=false,url=true]{biblatex}
\AtBeginBibliography{\renewcommand{\emph}{\textit}}

\providecommand{\thmabovespace}{6pt}
\providecommand{\thmbelowspace}{6pt}

\newtheoremstyle{standardblue}%
  {\thmabovespace}{\thmbelowspace}
  {} 
  {0pt}{\bfseries\color{blue!80!black}}{.}{1em}
  {\thmname{#1}\thmnumber{~#2}\thmnote{~({\normalfont{#3}})}}
  
\newtheoremstyle{standarditred}%
  {\thmabovespace}{\thmbelowspace}
  {\itshape} 
  {0pt}{\bfseries\color{red!80!black}}{.}{1em}
  {\thmname{#1}\thmnumber{~#2}\thmnote{~({\normalfont{#3}})}}

\theoremstyle{standarditred}

\newtheorem{thm}{Theorem}

\newtheorem{proposition}{Proposition}[section]
\newtheorem{theorem}[proposition]{Theorem}
\newtheorem{lemma}[proposition]{Lemma}

\newtheorem{corollary}[proposition]{Corollary}
\newtheorem*{claim*}{Claim}

\theoremstyle{standardblue}

\newtheorem*{remark*}{Remark}

\DeclareMathOperator{\nrd}{nrd}

\DeclareMathOperator{\trd}{trd}
\DeclareMathOperator{\tr}{tr}
\DeclareMathOperator{\Hom}{Hom}
\DeclareMathOperator{\End}{End}

\newcommand{\xto}{\xrightarrow}

\newcommand{\medsim}{\ensuremath\mathrel{\scalebox{1.05}{\ensuremath\sim}}}
\newcommand{\stosim}[1][]{\stackrel{\medsim}{\smash{\xrightarrow[#1]{\hspace{0.5em}}}\rule{0pt}{0.2ex}}}

\newcommand{\m}[2][p]{\begin{#1matrix}#2\end{#1matrix}}

\newcommand{\tm}[2][p]{\begin{#1tinymatrix}#2\end{#1tinymatrix}}

\makeatletter
\@ifclassloaded{amsbook}%
{%
\renewcommand\section{\@startsection{section}{1}%
 \z@{.7\linespacing\@plus\linespacing}{.5\linespacing}%
 {\normalfont\bfseries\large}}%
}{}
\makeatother

\makeatletter
\@ifclassloaded{amsbook}%
{%
\renewcommand\subsection{\@startsection{subsection}{1}%
 \z@{.7\linespacing\@plus\linespacing}{.5\linespacing}%
 {\normalfont\bfseries}}%
}{}
\makeatother

\makeatletter
\renewcommand\subsubsection{\@startsection{subsubsection}{3}%
  \normalparindent{.5\linespacing\@plus.7\linespacing}{-.5em}%
 {\itshape\bfseries}}%
\makeatother

\tikzset{
  symbol/.style={
    draw=none,
    every to/.append style={
      edge node={node [sloped, allow upside down, auto=false]{\(#1\)}}}
  }
}

\title[The Siegel isogeny graph]{The Siegel parahoric isogeny graph of principally polarized superspecial abelian varieties}
\author{Lam L. Pham}
\email{lam.pham@ulb.be}
\address{Department of Computer Science, Universit\'e Libre de Bruxelles}
\thanks{L.L. Pham (ULB) is supported by the FRS-FNRS through grant number T.0238.25}
\thanks{\today}

\date{\today}
\newcommand{\Z}{\bbZ}
\newcommand{\R}{\bbR}
\newcommand{\Q}{\bbQ}

\newcommand{\C}{\bbC}

\DeclareMathOperator{\Stab}{Stab}
\DeclareMathOperator{\bfSL}{\mathbf{SL}}
\DeclareMathOperator{\GL}{GL}
\DeclareMathOperator{\bfGL}{\mathbf{GL}}
\DeclareMathOperator{\bfGSp}{\mathbf{GSp}}
\DeclareMathOperator{\bfSp}{\mathbf{Sp}}

\DeclareMathOperator{\bfPGL}{\mathbf{PGL}}

\DeclareMathOperator{\rmSS}{SS}
\DeclareMathOperator{\Aut}{Aut}

\DeclareMathOperator{\Ad}{Ad}
\DeclareMathOperator{\pr}{pr}

\DeclareMathOperator{\rmLie}{Lie}
\DeclareMathOperator{\rmdiag}{diag}

\DeclareMathOperator{\Isog}{Isog}
\DeclareMathOperator{\rmLat}{Lat}
\DeclareMathOperator{\rmCh}{Ch}

\DeclareMathOperator{\Isom}{Isom}

\newcommand{\bs}{\backslash}

\newtheorem{defn}{Definition}
\newtheorem*{definition*}{Definition}

\newcommand{\into}{\hookrightarrow}

\renewcommand{\bar}{\overline}

\DeclareMathOperator{\rmSym}{Sym}
\DeclareMathOperator{\rmLag}{Lag}

\newcommand{\hl}[2][cyan]{%
 \setlength{\fboxsep}{2pt}
  \ifmmode
    \hspace{\fboxsep}
    \rlap{\hspace{-\fboxsep}\smash{{\transparent{0.8}\colorbox{#1!40!white}{$\displaystyle\phantom{#2}$}}}}%
    #2%
    \hspace{\fboxsep}
  \else
    \hspace{\fboxsep}
    \rlap{\hspace{-\fboxsep}\smash{{\transparent{0.8}\colorbox{#1!40!white}{\phantom{#2}}}}}%
    #2%
    \hspace{\fboxsep}
  \fi
}

\usepackage[inline,final]{showlabels}
\renewcommand{\showlabelfont}{\tiny\ttfamily\color{magenta!80}}
\renewcommand{\showlabelsetlabel}[1]{\llap{\raisebox{1.5ex}{\showlabelfont #1\hspace{1em}}}}

\usepackage[savepos]{zref} 

\newcounter{slcounter}

\usepackage{transparent}

\renewcommand{\showlabelfont}{\tiny\ttfamily\color{black}}

\renewcommand{\showlabelsetlabel}[1]{%
  \stepcounter{slcounter}%
  \zsaveposx{slpos\theslcounter}
  \ifdim\zposx{slpos\theslcounter}sp < 0.5\paperwidth
    \rlap{\raisebox{1ex}{\hspace{1em}\transparent{0.5}\colorbox{yellow!40}{\showlabelfont #1}}}%
  \else
    \llap{\raisebox{1ex}{\transparent{0.5}\colorbox{yellow!40}{\showlabelfont #1}\hspace{1em}}}%
  \fi
}

\newcommand{\one}{\mathbf{1}}
\renewcommand{\hl}[1]{#1}

\begin{document}

\begin{abstract}
Let \(p\neq \ell\) be primes, and \(n\geq 2\).
We study the isogeny graph of good extensions of principally polarized superspecial abelian varieties of dimension \(n\) over \(\bar{\bbF_{p}}\) introduced by Decru and Reijnders at CRYPTO 2026 \cite{DecruReijnders2026}.
We prove that this isogeny graph coincides with a Hecke graph on an arithmetic double quotient of the form \(\Gamma \bs \bfGSp_{2n}(\Q_{\ell})/P\).
We define this graph via a parahoric Hecke correspondence given by the Siegel parahoric subgroup \(P\).
We establish a complete identification using elementary Bruhat--Tits theory at \(\ell\), and provide a substantially complete picture of the graph.
In particular, we identify the stationary measure, and prove a spectral gap theorem.
The out-degree of the graph is \(d=\ell^{n(n+1)/2}\) and we prove that every other eigenvalue of the adjacency operator has absolute value at most \(\ell^{n^{2}/2}\), and show that the graph is strongly connected and aperiodic.
\end{abstract}

\maketitle

\tableofcontents

\section{Introduction}

Let \(p\) and \(\ell\) be distinct primes, \(n\geq 2\) an integer.
We consider superspecial abelian varieties over \(\bar{\bbF}_{p}\), which we consider, unless otherwise specified, as principally polarized.
Isogeny graphs are graphs whose vertices are isomorphism classes of principally polarized superspecial abelian varieties, and edges between them correspond to \(\ell\)-isogenies.
Such graphs have long been studied for elliptic curves and recently they have been studied in higher dimension, e.g., in \cite{JordanZaytman2026,AikawaTanakaYamauchi2024,CorteRealSantosKirTaibiWesolowski2026}.
Consider two successive isogenies of multiplier \(\ell\)
\[
(A,\lambda_{A}) \xto{f} (B,\lambda_{B}) \xto{g} (C,\lambda_{C})
\]
between principally polarized superspecial abelian varieties of dimension \(n\).
Although the kernel of \(gf\) always has order \(\ell^{2n}\), its isomorphism type  may vary.
The first isogeny gives a Lagrangian subgroup \(H=f(A[\ell])\) of \(B[\ell]\), and \(\ker(gf)\cong (\Z/\ell^{2}\Z)^{n}\) when \(\ker g\cap H=0\).
For surfaces, this has been studied by Castryck, Decru and Smith \cite[\S 6]{CastryckDecruSmith2020}, where \(g\) is then called a \emph{good extension} of \(f\).
Remembering the subgroup \(H\) at the vertex given by \(B\) can be done at every step of a walk, hence defining a new directed multigraph.
This was defined by Decru and Reijnders at CRYPTO 2026 \cite{DecruReijnders2026} who first analyzed some of its properties and provided some numerical experiments about the relevance of this graph.

Without the level and the requirement of good extensions, much is known about the isogeny graph, starting with the works of Jordan and Zaytman \cite{JordanZaytman2026}, expanded by Aikawa, Tanaka, and Yamauchi \cite{AikawaTanakaYamauchi2024} who first proved that those graphs were expanders, although with a rather poor spectral gap.
The most definitive results about the standard isogeny graphs were established by Corte-Real Santos, Kir, Taibi, and Wesolowski \cite{CorteRealSantosKirTaibiWesolowski2026}, who established an unconditional strong spectral gap, and conditionnally on some results related to Arthur's conjectures, an optimal spectral gap.

On the other hand, very little is known about the graph of good extensions introduced by Decru and Reijnders \cite{DecruReijnders2026}.
In fact, prior to this work, it was not even known whether the graph is connected, or whether the adjacency operator is self-adjoint.
In this work, we provide very detailed answers to these questions, and much more.
We first give a concrete, complete description of the graph using a parahoric Hecke correspondence for arithmetic double quotients and prove that it coincides with the DR graph.
Since virtually nothing is known about this graph, this detailed construction is of independent interest, and we also establish a precise relation with the standard graph, namely, we show that forgetting the level is equivariant.
Our analysis develops a complete ``local-at-\(\ell\)'' dictionary for this graph, via an extensive study of periodic chains of \(\ell\)-adic lattices.
Our main inspiration for working directly with the reductive group \(\bfGSp_{2n}\) rather than with \(\bfSp_{2n}\) or \(\bfop{PGSp}_{2n}\) comes from the works of Haines \cite{Haines2005} and .

We now give a brief (incomplete) description of our results, Theorems \ref{theorem:good-extensions-graph} through \ref{theorem:spectral-gap-isogeny-graph}.
We first give a slightly different definition of the graph than in \cite{DecruReijnders2026}, show that the choices we make are indeed canonical, and prove in Theorem \ref{theorem:good-extensions-graph} that they coincide (Section \ref{section:2}).
In Section \ref{section:3} we establish some general facts about torsion in quaternionic coordinates.
In Theorem \ref{theorem:vertices} (Section \ref{section:4}), we prove that the vertex set of the graph coincides with the double quotient \(\Gamma \bs G/P\), where \(G=\bfGSp_{2n}(\Q_{\ell})\), \(P\) is the Siegel parahoric subgroup of \(\bfGSp_{2n}(\Z_{\ell})\), and \(\Gamma\) the image of \(\bfG(\Z[1/\ell])\) where \(\bfG\) is the unitary group of similitudes of the endomorphism ring of a fixed \(n\)-power of a supersingular elliptic curve.
In Theorem \ref{theorem:edges} (Section \ref{section:5}), we show that we can identify the edges of the graph, represented by admissible kernels at a given vertex with certain cosets \(rP\subset PaP\), connecting a vertex \(\Gamma gP\) to \(\Gamma grP\).
In Corollary \ref{corollary:forget-level} we show what happens to edges when forgetting the level.
Sections \ref{section:4} and \ref{section:5} together establish the complete parahoric Hecke correspondence needed to construct the graph.
In Theorem \ref{theorem:refined-graph} (Section \ref{section:6}), we give a refined analysis of the graph, identifying the automorphism groups with conjugates of the form \(g^{-1}\Gamma g\cap P\), and describe the fibers of the map forgetting the level.
The rest of Section \ref{section:6} develops the tools we need for measure theory and harmonic analysis on homogeneous spaces and arithmetic double quotients and how to study the various Hecke operators that arise in this work.
Theorem \ref{theorem:stationary-measure} identifies the adjoint of the Hecke operator, the stationary measure of the random walk on \(\Gamma \bs G/P\), and what happens to those measures when forgetting the level.
A further difficulty in studying the graph of good extensions is that its transition operator need not be strictly contracting on the subspace orthogonal to the constant functions.
Thus, even though the graph admits a strong spectral gap, it exhibits no one-step contraction in \(L^{2}\), and it is therefore essential to study the powers of the Markov operator.
Finally, in Section \ref{section:7}, harmonic analysis on \(\Gamma \bs G/P\), we show that we can appeal to deep results of Hee Oh \cite{Oh2002} on uniform pointwise bounds for matrix coefficients of unitary representations of reductive groups to prove the spectral gap property for our graph.
Decru and Reijnders \cite[\S 4.1]{DecruReijnders2026} conjectured that the second-largest eigenvalue in modulus converges to \(\ell^{n^{2}/2}\) as \(p\to\infty\).
Although in general the choice of such an eigenvalue need not be unique, its modulus is well-defined.
We show in Theorem \ref{theorem:spectral-gap-G} that every eigenvalue other than \(d\) (the out-degree of the graph) has absolute value at most \(\ell^{n^{2}/2}\), and this holds for every \(p\) and every \(\ell\neq p\).
This spectral bound implies in particular that the random walk exhibits rapid mixing, is aperiodic, and strongly connected.

We conclude this introduction by mentioning that the normalized spectral gap established here is stronger than the bounds obtained in \cite{CorteRealSantosKirTaibiWesolowski2026}.
In that paper, the authors establish two bounds.
The first bound uses similar results of Hee Oh \cite{Oh2002} as in this work, and the second bound is conditional on some results pertaining to Arthur's conjecture.
The bound proved in this paper is strictly better than both of those bounds for every \(n\geq 2\) and every \(\ell\).
The normalized bounds are
\[
\begin{array}{ccccc}
\ell^{-n/2} &\quad < \quad & \displaystyle\frac{2}{\ell^{n/2}+\ell^{-n/2}} &\quad <\quad &\displaystyle\left(\frac{2\sqrt{\ell}}{\ell+1}\right)^{n}\\\\
{}[\text{this work}] & & \text{\cite{CorteRealSantosKirTaibiWesolowski2026}} && \text{\cite{CorteRealSantosKirTaibiWesolowski2026}}\\
&&(\text{conditional})
\end{array}
\]

\section{The isogeny graph of good extensions}
\label{section:2}

\subsection{Symplectic spaces}

We recall some basic facts and definitions about symplectic spaces.
References include the books of \cite{Knus1991,MilnorHusemoller1973,KnusMerkurjevRostTignol1998}.
For a commutative ring \(R\), we let \(\rmSym_{n}(R)\) denote the set of symmetric matrices \(S\in \rmop{M}_{n}(R)\) such that \(S^{T}=S\).

\begin{defn}[symplectic spaces]
\label{definition:symplectic}
Let \(F\) be a field.
\begin{enumerate}[auto]
\item A \emph{symplectic space} over \(F\) is a finite dimensional \(F\)-vector space \(V\) with a nondegenerate alternating bilinear form \(\omega\).
For a subspace \(W\subset V\), let \(W^{\perp}=\{v\in V \mid \omega(v,W)=0\}\).
The subspace \(W\) is \emph{isotropic} if \(W\subset W^{\perp}\), i.e., \(\omega\) vanishes on \(W\), \emph{Lagrangian} or \emph{maximal isotropic} if \(W=W^{\perp}\), and \emph{nondegenerate} if \(W\cap W^{\perp}=0\).
We write \(\rmLag(V)\) for the set of Lagrangian subspaces of \(V\).
A \emph{Lagrangian complement} of a Lagrangian subspace \(H\) is a Lagrangian subspace \(D\) such that \(D\cap H=0\).

\item 
A \emph{symplectic basis} of \(V\) is a basis \((e_{1},\ldots,e_{n},f_{1},\ldots,f_{n})\) such that
\[
\omega(e_{i},f_{j})=\delta_{ij},\quad
\omega(e_{i},e_{j})=\omega(f_{i},f_{j})=0 \quad
(1\leq i,j\leq n).
\]
Unless otherwise specified, when we say ``a symplectic basis \((e_{i},f_{i})_{1\leq i\leq n}\)'', we mean ``a symplectic basis \((e_{1},\ldots,e_{n},f_{1},\ldots,f_{n})\)'', with this ordering.

\item A \emph{similitude} of \(V\) is an \(F\)-linear automorphism \(\gamma\) such that \(\omega(\gamma v,\gamma w)=c\, \omega(v,w)\) for some \(c\in F^{\times}\) and \(v,w\in V\).
It maps \(W^{\perp}\) to \((\gamma W)^{\perp}\), hence Lagrangian subspaces to Lagrangian subspaces.
\end{enumerate}
\end{defn}

Since \(\omega\) is nondegenerate, \(\dim W+ \dim W^{\perp}=\dim V\) for every subspace \(W\).
Applied to \(W\) and to \(W^{\perp}\), this gives \(\dim(W^{\perp})^{\perp}=\dim W\).
Since \(W\subset (W^{\perp})^{\perp}\), we have \((W^{\perp})^{\perp}=W\).
Thus, a Lagrangian subspace has dimension \((\dim V)/2\), and an isotropic subspace is Lagrangian if and only if its dimension is \((\dim V)/2\).
A subspace \(W\) is nondegenerate if and only if the restriction \(\omega|_{W}\) is nondegenerate, in which case, \(V=W\oplus W^{\perp}\) with \(W^{\perp}\) nondegenerate.

Let \(n=(\dim V)/2\).
In a symplectic basis \((e_{1},\ldots,e_{n},f_{1},\ldots,f_{n})\) of \(V\), we write write \((x,y)\in F^{n}\oplus F^{n}\) for the vector \(\sum_{i} x_{i}e_{i}+\sum_{j}y_{j}f_{j}\).
Then,
\[
\omega\bigl((x,y),(x^{\prime},y^{\prime})\bigr)=x^{T}y^{\prime} - y^{T}x^{\prime}.
\]
For \(S\in \rmop{M}_{n}(F)\), we set
\begin{equation}
\label{eq:DS}
D_{S} = \{(Sy,y)\mid y\in F^{n}\},
\end{equation}
a subspace of \(V\) of dimension \(n\);
note that it depends on the choice of basis.

We recall standard properties of Lagrangian subspaces.

\begin{lemma}[Lagrangian subspaces]
\label{lemma:basic-Lagrangian}
Let \((V,\omega)\) be a symplectic space over a field \(F\), with \(\dim V=2n\geq 2\), and let \(H\subset V\) be a Lagrangian subspace.
\begin{enumerate}[auto]
\item There is a symplectic basis \((e_{i},f_{i})_{1\leq i\leq n}\) of \(V\) with \(H=\langle e_{1},\ldots,e_{n}\rangle\).
In particular, \(\langle f_{1},\ldots,f_{n}\rangle\) is a Lagrangian complement.

\item In such a basis, \(H = F^{n} \oplus 0\), and the map
\[
\rmSym_{n}(F) \to \{D\in \rmLag(V)\mid D\cap H =0\},\quad
S \mapsto D_{S},
\]
is a bijection.
In particular, for \(F\) a finite field with \(q\) elements, these sets have exactly \(d=q^{n(n+1)/2}\) elements.
\end{enumerate}
\end{lemma}

\begin{proof}
(1)
This is \cite[Chap. I, Corollary (3.5)]{MilnorHusemoller1973}, and it can be proved by induction on \(n\).

(2)
Let \(D\subset V\) be a subspace of dimension \(n\), with \(D\cap H=0\).
The projection \(V=F^{n}\oplus F^{n} \to F^{n}\), \((x,y)\mapsto y\), has kernel \(H\), so it is injective on \(D\), so it is an isomorphism \(D\stosim F^{n}\).
So there exists a unique matrix \(S\in \rmop{M}_{n}(F)\) such that \(D=D_{S}\).
Then, we compute
\[
\omega((Sy,y),(Sz,z)) = (Sy)^{T}z-y^{T}(Sz)=y^{T}(S^{T}-S)z.
\]
So \(D_{S}\) is isotropic (i.e., Lagrangian since it has dimension \(n\)) if and only if \(S\) is symmetric.
Conversely, every subspace of the form \(D_{S}\) meets \(H\) trivially, since if \((Sy,y)\in H=F^{n}\oplus 0\), then \(y=0\), hence \((Sy,y)=0\).
The last claim follows from counting symmetric matrices over \(F\), given by \(n(n+1)/2\) entries.
\end{proof}

\subsection{Polarized abelian varieties and quotients}

Let \(k=\bar{\bbF}_{p}\) and \(\kappa=\bbF_{\ell}\).

We denote by \(A^{\vee}\) the \emph{dual abelian variety} and \(f^{\vee}:C^{\vee}\to A^{\vee}\) the dual of a homomorphism \(f:A\to C\), \([N]_{A}\) multiplication by \(N\), and \(A[N]=\ker[N]_{A}\).
An \emph{isogeny} is a surjective morphism with finite kernel, and its \emph{degree} is the order of its kernel as a finite group scheme.
A \emph{principal polarization} \(\lambda:A \to A^{\vee}\) is a polarization which is an isomorphism, and a principally polarized abelian variety is an abalian variety together with a principal polarization, \((A,\lambda)\).
A \emph{polarized isomorphism} \(u:(A,\lambda_{A})\to (C,\lambda_{C})\) is an isomorphism of abelian varieties with \(u^{\vee} \circ \lambda_{C} \circ u = \lambda_{A}\), and \(\Aut(A,\lambda)\) is the group of polarized isomorphisms of \((A,\lambda)\) with itself.
It is finite (see \cite[\S 21, Theorem 5]{Mumford2008}, \cite[Prop. 17.5]{Milne1986}).
An abelian variety is \emph{superspecial} if it is isomorphic to a product of supersingular elliptic curves.

Let \((A,\lambda)\) be a principally polarized abelian variety of dimension \(n\).
For \(N\) coprime to \(p\), the morphism \([N]_{A}\) is a separable isogeny of degree \(N^{2\dim A}\), and \(A[N]\) is a finite etale group scheme with \(A[N](k)\cong (\Z/N\Z)^{2\dim A}\).
Subgroup schemes of \(A[N]\) correspond bijectively to the subgroups of the finite group \(A[N](k)\).
For a subgroup \(D\subset A[N]\) in either sense, we denote by \(|D|\) its order.
For such a subgroup \(D\), there is a \emph{quotient isogeny} \(q_{D}:A \to A/D\), \(\ker q_{D}=D\), \(\deg q_{D}=|D|\), and every homomorphism \(f:A\to C\) with \(D\subset \ker f\) factors as \(f=\bar{f}\circ q_{D}\) for a unique morphism \(\bar{f}:A/D\to C\).
The pair \((A/D,q_{D})\)  is determined up to isomorphism (see \cite[Chap. II, \S 7, Theorem 4]{Mumford2008}).

For two polarized varieties \((A,\lambda_{A})\) and \((C,\lambda_{C})\), and a (polarized) homomorphism \(f:(A,\lambda_{A}) \to (C,\lambda_{C})\), the \emph{polarized adjoint} is the homomorphism
\[
f^{\dagger}=\lambda_{A}^{-1} f^{\vee} \lambda_{C} : C \to A.
\]
The polarized homomorphism \(f\) has multiplier \(N\) if
\[
f^{\vee}\lambda_{C} f = N \lambda_{A},\quad\text{or, equivalently},\quad
f^{\dagger}f=[N]_{A}.
\]
A polarized isomorphism is an isomorphism with multiplier \(1\).

We write \(\Aut(A,\lambda)\) for the set of polarized isomorphisms from \((A,\lambda)\) to itself;
this is a finite group \cite[\S 21, Theorem 5]{Mumford2008}, \cite[Proposition 17.5]{Milne1986}.

\subsubsection*{Weil pairings and Lagrangians}

Let \(N\) be prime to \(p\), and \(\mu_{N}\) the group scheme of \(N\)-th roots of unity.

\begin{defn}[Weil pairing, Lagrangians]
Let \((A,\lambda)\) be a principally polarized abelian variety of dimension \(n\), and let \(N\) be coprime to \(p\).
Let \(e_{A,N}:A[N]\times A^{\vee}[N]\to \mu_{N}(k)\) denote the \emph{Weil pairing}.
For any homomorphism \(f:A\to C\), \(x\in A[N]\), \(y\in C^{\vee}[N]\), we have \(e_{C,N}(f(x),y) = e_{A,N}(x,f^{\vee}(y))\).
The polarization \(\lambda\) of \(A\) defines a pairing, the \emph{polarized Weil pairing}:
\[
e_{\lambda,N}:A[N]\times A[N]\to \mu_{N}(k),\quad
e_{\lambda,N}(x,y)=e_{A,N}(x,\lambda(y))\quad (x,y\in A[N]),
\]
which is perfect and alternating, i.e., \(e_{\lambda,N}(x,x)=1\) (the abelian group is written multiplicatively).

For a subgroup \(D\subset A[N]\), define
\[
D^{\perp} = \{x\in A[N] \mid e_{\lambda,N}(x,y)=1,\,\forall y\in D\}.
\]
The subgroup \(D\) is \emph{isotropic} if \(D\subset D^{\perp}\) and \emph{Lagrangian} or \emph{maximal isotropic} if \(D=D^{\perp}\).

For \(N=\ell\), fix a generator \(\zeta\) of \(\mu_{\ell}(k)\).
The \emph{symplectic form of \((A,\lambda)\) on \(A[\ell]\)} is the map
\[
\omega_{\lambda}: A[\ell] \times A[\ell] \to \kappa,\quad
\text{defined by}\quad
e_{\lambda,\ell}(x,y) = \zeta^{\omega_{\lambda}(x,y)}.
\]
\end{defn}

(See Knus' book or any book on the classical groups.)

The map \(x\mapsto e_{\lambda,N}(x,-)\) identifies \(D^{\perp}\) with the group of homomorphisms \(A[N]/D \to \mu_{N}(k)\), so that \(|D|\cdot|D^{\perp}|=N^{2n}\).
Thus, \(D\) is Lagrangian if and only if \(D\) is isotropic and \(|D|=N^{n}\).

It follows that \((A[\ell],\omega_{\lambda})\) is a symplectic space of dimension \(2n\) over \(\kappa\).

\subsubsection*{Polarized quotients}

We recall the properties of the quotients that we need in what follows (see \cite[Proposition 30]{JordanZaytman2026}).

\begin{proposition}[Polarized quotients]
\label{proposition:quotient-lagrangian}
Let \((A,\lambda_{A})\) be a principally polarized superspecial abelian variety of dimension \(n\), \(N\) prime to \(p\).
Let \(D\subset A[N]\) be a subgroup.
The following are equivalent:
\begin{enumerate}[auto]
\item There exists a principal polarization \(\lambda_{D}\) of \(A/D\) such that \(q_{D}^{\vee} \lambda_{D} q_{D} = N \lambda_{A}\).

\item The subgroup \(D\subset A[N]\) is Lagrangian, i.e., maximal isotropic.
\end{enumerate}
In this case, \(\lambda_{D}\) is unique, and if \(A\) is superspecial, then so is \(A/D\).
\end{proposition}

\begin{defn}[Adjoint, multpilier]
Let \(f:(A,\lambda_{C}) \to (C,\lambda_{C})\) be a homomorphism between principally polarized abelian varieties.
The \emph{polarized adjoint} is \(f^{\dagger}=\lambda_{A}^{-1} \circ f^{\vee} \circ \lambda_{C}:C \to A\).
The homomorphism \(f\) is an \emph{isogeny of multiplier \(N\)} if it is an isogeny with \(f^{\vee} \circ \lambda_{C} \circ f = N\,\lambda_{A}\), i.e., \(f^{\dagger}f=[N]_{A}\).
\end{defn}

A polarized isomorphism \(u\) is an isogeny of multiplier \(1\) and \(u^{\dagger}=u^{-1}\).

\begin{lemma}[Isogenies of multiplier \(N\)]
\label{lemma:isogeny-multiplier}
Let \(f:(A,\lambda_{C}) \to (C,\lambda_{C})\) be an isogeny of multiplier \(N\) between principally polarized abelian varieties.
Assume that \(N\) is prime to \(p\), and let \(D=\ker f\).
\begin{enumerate}[auto]
\item \(f^{\dagger}\) is an isogeny of multiplier \(N\), i.e., \(f^{\dagger}f=[N]_{A}\), \(ff^{\dagger}=[N]_{C}\), and \(D\subset A[N]\).
\item \(D\) is Lagrangian in \(A[N]\), and \(f=\nu\circ q_{D}\) for a unique polarized isomorphism \(\nu:(A/D,\lambda_{D})\to (C,\lambda_{C})\).
\[
\begin{tikzcd}
(A,\lambda_{A}) \dar[swap]{q_{D}} \rar{f} & (C,\lambda_{C})\\
(A/D,\lambda_{D}) \arrow[swap]{ur}{u}
\end{tikzcd}
\]
\item \(f^{\dagger}(C[N])=\ker f\), \(f(A[N])=\ker f^{\dagger}\), and this is a Lagrangian subgroup of \(C[N]\).
\end{enumerate}
\end{lemma}

\begin{proof}
(1)
We have \(f f^{\dagger} f = f[N]_{A} = [N]_{C}f\), and \(f\) is surjective, so \(ff^{\dagger}=[N]_{C}\).
Since \((f^{\dagger})^{\dagger}=f\), \(f^{\dagger}\) has multiplier \(N\), and \(D\subset \ker(f^{\dagger}f)=A[N]\).

(2)
We have \(\ker f =D\subset A[N]\), so \(f\) factors through \(f=\nu q_{D}\) for a unique homomorphism \(\nu:A/D\to C\) which is an isomorphism.
The map \(\mu=\nu^{\vee}\lambda_{C}\nu:A/D \to (A/D)^{\vee}\) is a principal polarization on \(A/D\) and satisfies \(q_{D}^{\vee} \mu q_{D} =f^{\vee} \lambda_{C} f = N\lambda_{A}\):
\[
\begin{tikzcd}
A \dar[swap]{N\lambda_{A}}\rar{q_{D}} & A/D \dar{\mu}\rar{\nu} & C \dar{\lambda_{C}} \\
A^{\vee} & (A/D)^{\vee} \lar{q_{D}^{\vee}} & C^{\vee} \lar{\nu^{\vee}}
\end{tikzcd}
\]
By Proposition \ref{proposition:quotient-lagrangian}, \(D\) is Lagrangian and \(\mu=\lambda_{D}\), so \(\nu\) is a polarized isomorphism.

(3)
Since \(f\) is surjective and \(A[N]=\ker(f^{\dagger}f)\), we have \(f(A[N])=f(\ker(f^{\dagger}f))=f(f^{-1}(\ker f^{\dagger}))=\ker f^{\dagger}\).
Applying this to \(f^{\dagger}\) instead of \(f\) gives the last claim.
\end{proof}


\subsubsection*{Vertices, admissible kernels, targets}

A \emph{superspecial} abelian variety is an abelian variety which is isomorphic to a product of supersingular elliptic curves.
We write \(\rmSS_{n}(p)\) for the set of isomorphism classes of principally polarized superspecial abelian varieties of dimension \(n\).

\begin{defn}[Levels, triples, admissible kernels]
\label{definition:levels}
Let \([(A,\lambda)]\in \rmSS_{n}(p)\).
\begin{enumerate}[auto]
\item A \emph{level} on \((A,\lambda)\) is a Lagrangian subgroup \(H\subset A[\ell]\).
We denote by
\[
\scrL(A,\lambda) = \rmLag(A[\ell],\omega_{\lambda})
\]
the set of levels (of Lagrangian subgroups).
\item A \emph{triple} is a triple \(\bfT=(A,\lambda,H)\) with \(H\in \scrL(A,\lambda)\).
An isomorphism of triples \(u:\bfT \to \bfT^{\prime} = (A^{\prime},\lambda^{\prime},H^{\prime})\) is a polarized isomorphism \(u:(A,\lambda) \to (A^{\prime},\lambda^{\prime})\) such that \(u(H)=H^{\prime}\).
We write \(\Isom(\bfT,\bfT')\) for the set of isomorphisms of triples \(\bfT\to\bfT'\), \([\bfT]\) for the isomorphism class of \(\bfT\), and \(\scrX_{n}(p,\ell)\) for the set of isomorphism classes of triples which we shall call \emph{vertices}.
The group \(\Aut(\bfT)\) is the group of isomorphisms \(\bfT \to \bfT\), the stabilizer of \(H\) in \(\Aut(A,\lambda)\).
An isomorphism of triples \(u:\bfT \to \bfT^{\prime}\) induces an isomorphism of groups
\[
c_{u}:\Aut(\bfT) \to \Aut(\bfT^{\prime}),\quad
v\mapsto uvu^{-1},
\]
so the order \(|\Aut(\bfT)|\) depends only on \(x=[\bfT]\), we denote it by \(|\Aut(x)|\).
Similarly, \(\Aut(A,\lambda)\) depends only on the class \([(A,\lambda)]\).

\item The set of \emph{admissible kernels} for a triple \(\bfT\) is:
\[
\scrC(\bfT) = \{D\in \scrL(A,\lambda)\mid D\cap H=0\}.
\]
For \(D\in \scrC(\bfT)\), we define a \emph{quotient triple} by setting
\[
\bfT/D=(A/D,\lambda_{D},q_{D}(H))\quad\text{and}\quad
y_{D}=[\bfT/D].
\]
We say that \(y_{D}\) is the \emph{target} of \(D\).

\item The group \(\Aut(\bfT)\) acts on the left on \(\scrC(\bfT)\) by
\[
\nu \cdot D = \nu(D) \quad (\nu \in \Aut(\bfT),\, D\in \scrC(\bfT)).
\]
(By functoriality of the Weil pairing, \(\nu\) preserves \(e_{\lambda,\ell}\), so \(\nu(D)\) is Lagrangian and \(\nu(D)\cap H=\nu(D\cap H)=0\).)
We write \(\Aut(\bfT)\cdot D\) for the orbit and \(\Aut(\bfT)_{D}\) for the stabilizer of \(D\), thus
\[
\Aut(\bfT)\cdot D = \{ \nu(D) \mid \nu \in \Aut(\bfT)\},\quad
\Aut(\bfT)_{D} = \{ \nu\in \Aut(\bfT) \mid \nu(D)=D\}.
\]
\end{enumerate}
\end{defn}

The next lemma verifies that indeed, \(\bfT/D\) is a triple, and that \(y_{D}\) is compatible with isomorphisms of triples.

\begin{lemma}[Quotient triples]
\label{lemma:quotient-triple}
Let \(\bfT=(A,\lambda,H)\) be a triple.
\begin{enumerate}[auto]
\item For \(D\in \scrC(\bfT)\), we have \(A[\ell]=H \oplus D\) and \(q_{D}(H) = q_{D}(A[\ell])=\ker q_{D}^{\dagger}\).
This subgroup is Lagrangian in \((A/D)[\ell]\) for \(e_{\lambda_{D},\ell}\), so this is a level on \((A/D,\lambda_{D})\), hence \(\bfT/D\) is a triple.

\item Let \(u:(A,\lambda) \to (A^{\prime},\lambda^{\prime})\) be a polarized isomorphism.
Then, we have a bijection
\[
\scrL(A,\lambda) \to \scrL(A^{\prime},\lambda^{\prime}),\quad
D\mapsto u(D).
\]
For every \(D\in \scrL(A,\lambda)\), with \(D^{\prime}=u(D)\), there is a unique polarized isomorphism \(\bar{u}\) making the following square commute:
\[
\begin{tikzcd}
A \dar[swap]{q_{D}} \rar{u} & A^{\prime}\dar{q_{D^{\prime}}}\\
(A/D,\lambda_{D}) \rar[swap]{\bar{u}} & (A^{\prime}/D^{\prime},\lambda_{D^{\prime}}^{\prime})
\end{tikzcd}\quad
\bar{u} \circ q_{D} = q_{u(D)} \circ u.
\]

\item Let \(u:\bfT \to \bfT^{\prime}\) be an isomorphism of triples.
Then, we have a bijection \(\scrC(\bfT) \to \scrC(\bfT^{\prime})\), \(D\mapsto u(D)\).
For every \(D\in \scrL(A,\lambda)\) with \(D^{\prime}=u(D)\), the isomorphism \(\bar{u}\) of (2) is an isomorphism of triples \(\bfT/D \to \bfT^{\prime}/D^{\prime}\), \(y_{D^{\prime}}=y_{D}\), and the diagram
\[
\begin{tikzcd}
(A,\lambda,H) = \bfT \dar[swap]{q_{D}} \rar{u} & \bfT^{\prime}=(A^{\prime},\lambda^{\prime},H^{\prime})\dar{q_{D^{\prime}}}\\
(A/D,\lambda_{D},q_{D}(H)) = \bfT/D \rar{\bar{u}}[swap]{\cong} & \bfT^{\prime}/D^{\prime}=(A^{\prime}/D^{\prime},\lambda_{D^{\prime}}^{\prime},q_{D^{\prime}} (H^{\prime}))
\end{tikzcd}
\]
commute.

\item The target is constant on the orbits of \(\Aut(\bfT)\) in \(\scrC(\bfT)\), i.e., \(y_{\nu\cdot D}=y_{D}\) for \(\nu\in \Aut(\bfT)\).
Thus, each subset \(\scrC_{y}(\bfT)\) is \(\Aut(\bfT)\)-stable, and we have a decomposition
\[
\scrC(\bfT) = \bigcup_{y\in \scrX_{n}(p,\ell)} \scrC_{y}(\bfT)\qquad(\text{disjoint union}),
\]
where each subset in the decomposition is \(\Aut(\bfT)\)-stable, and a collection of \(\Aut(\bfT)\)-orbits.
If \(u:\bfT \to \bfT^{\prime}\) is an isomorphism of triples, then
\[
u(\nu \cdot D ) = c_{u}(\nu) \cdot u(D) \quad (\nu \in \Aut(\bfT),\, D\in \scrC(\bfT)).
\]
Hence, the bijection \(D\mapsto u(D)\) maps each \(\Aut(\bfT)\)-orbit onto an \(\Aut(\bfT^{\prime})\)-orbit, and
\[
u(\Aut(\bfT)\cdot D) = \Aut(\bfT^{\prime}) \cdot u(D),\quad
\Aut(\bfT^{\prime})_{u(D)} = u\,\Aut(\bfT)_{D} \,u^{-1}.
\]
\end{enumerate}
\end{lemma}

\begin{proof}
(1)
Both \(H\) and \(D\) have dimension \(n\) in \(A[\ell]\) which has dimension \(2n\).
Since \(D\cap H=0\), \(\dim(H+D)=2n\), hence \(A[\ell]=H \oplus D\) and since \(q_{D}\) is trivial on \(D\), \(q_{D}(H)=q_{D}(A[\ell])\).
By Proposition \ref{proposition:quotient-lagrangian}, \((A/D,\lambda_{D})\) is principally polarized and superspecial, and \(q_{D}\) has multiplier \(\ell\).
The rest follows from Lemma \ref{lemma:isogeny-multiplier} applied to \(f=q_{D}\).
This implies that \(q_{D}(A[\ell])=\ker q_{D}^{\dagger}\) is Lagrangian in \((A/D)[\ell]\).

(2)
Since \(u\) is a polarized isomorphism \(\lambda=u^{\vee} \lambda' u\), and the Weyl pairing (see \cite[Lemma 16.2]{Milne1986}) carries
\begin{align*}
e_{\lambda',\ell}(ux,uy)
& = e_{A',\ell}(ux,\lambda'uy)
 = e_{A',\ell}(ux,(u^{\vee})^{-1}\lambda y)
 = e_{A,\ell}(x,\lambda y)\\
& = e_{\lambda,\ell}(x,y).
\end{align*}
So Lagrangian subgroups are carried to Lagrangian subgroups.
Put \(D'=u(D)\).
The isogeny \(q_{D'}\circ u:(A,\lambda) \to (A'/D',\lambda_{D'}^{\prime})\) has multiplier \(\ell\) since \(u\) is a polarized isomorphism, and the kernel of the isogeny \(q_{D'}u\) is \(u^{-1}(D')=D\).
Lemma \ref{lemma:isogeny-multiplier} then gives \(\bar{u}\) uniquely, such that \(\bar{u}q_{D}=q_{D'}u\).

(3)
Since \(u(H)=H'\), the bijection of (2) preserves the condition of trivial intersection with the level, so we get a bijection \(\scrC(\bfT)\to \scrC(\bfT')\).
With \(D'=u(D)\), the commutative square of (2) then gives \(\bar{u}(q_{D}(H))=q_{D'}(H')=q_{D'}(H')\).
Thus, \(\bar{u}\) becomes an isomorphism of triples \(\bar{u}:\bfT/D \to \bfT'/D'\), hence \(y_{u(D)}=y_{G}\).

(4)
This follows from (3).
The identity \(u(v(D))=(uvu^{-1})(u(D))=c_{u}(v)(u(D))\) gives the identity for the orbits, and shows that \(v(D)=D\) if and only if \(c_{u}(v)\) fixes \(u(D)\).
\end{proof}

Note that for \(u=\rmop{id}_{A}\), the above (2) shows that we can use arbitrary realizations of the quotients \(A/D\), which are then related by a unique polarized isomorphism compatible with the quotient maps, mapping the image of \(H\) in one quotient to the image of \(H\) in the other quotient.
This shows that the target \(y_{D}\) does not depend on the realization of the quotient.

\subsubsection*{Vertices in a fiber over a class}

Forgetting the level defines the forgetful map
\[
\pi:\scrX_{n}(p,\ell) \to \rmSS_{n}(p),\quad
[(A,\lambda,H)] \mapsto [(A,\lambda)].
\]
It is well defined because an isomorphism of triples is in particular a polarized isomorphism of the underlying varieties.
By Lemma \ref{lemma:quotient-triple}(2) above, the group \(\Aut(A,\lambda)\) acts on \(\scrL(A,\lambda)\) by \(u\cdot H=u(H)\).
The map \(H\mapsto [(A,\lambda,H)]\) induces a bijection
\begin{equation}
\label{eq:Lagrangians-up-to-automorphisms}
\Aut(A,\lambda)\bs \scrL(A,\lambda) \stosim \pi^{-1}([(A,\lambda)]),\quad
\Aut(A,\lambda)\cdot H' \mapsto [(A,\lambda,H')].
\end{equation}
Indeed, every triple \((B,\mu,J)\) representing a vertex in this fiber admits a polarized isomorphism \(u:(B,\mu)\to(A,\lambda)\).
By (2) above, \(u(J)\) is Lagrangian, so \(u\) identifies this triple with \((A,\lambda,u(J))\), and two triples \((A,\lambda,H)\) and \((A,\lambda,H')\) are isomorphic if and only if \(H'=v(H)\) for some \(v\in \Aut(A,\lambda)\).

\begin{defn}[The graph]
\label{definition:kernel-graph}
For \(x,y\in \scrX_{n}(p,\ell)\), let \(\bfT\) be a representative of \(x\).
We put
\[
\scrC_{y}(\bfT)=\{G\in \scrC(\bfT) \mid y_{D}=y\},\quad
w(x,y) = |\scrC_{y}(\bfT)|.
\]
The set \(\scrC_{y}(\bfT)\) consists of \emph{admissible kernels with target \(y\)}.
Then, by Lemma \ref{lemma:quotient-triple} the \emph{multiplicity} \(w(x,y)\) does not depend on the representative \(\bfT\) of \(x\), and the set \(\scrC_{y}(\bfT)\) is stable under the action of \(\Aut(\bfT)\), hence a collection of orbits.
We define the directed multigraph \(\scrD_{n}(p,\ell)\) as follows.
Its vertex set is \(\scrX_{n}(p,\ell)\), and the \emph{edges} leaving \(x\) are the elements of \(\scrC(\bfT)\), with the edge \(D\)  going from \(x\) to its target \(y_{D}\), hence there are \(w(x,y)\) edges from \(x\) to \(y\):
\[
x=[\bfT]=[(A,\lambda,H)] \xto[D\cap H=0]{D} y_{D} = [\bfT/D].
\]
The adjacency operator \(U_{\ell}\) acts on complex-valued functions \(F:\scrX_{n}(p,\ell)\to\C\) as
\[
(U_{\ell}F)(x) = \sum_{D\in \scrC(\bfT)} F(y_{D})
= \sum_{y} w(x,y) F(y).
\]
Note that this does not depend on \(\bfT\).
\end{defn}

Note that kernels are exchanged by automorphisms and counted separately.

\begin{defn}[\((\ell)\)-isogenies]
\label{definition:ell-isogeny-triple}
\begin{enumerate}[auto]
\item Let \([(A,\lambda_{A})], [(B,\lambda_{B})]\in \rmSS_{n}(p)\).
We write \(\Isog_{\ell}((A,\lambda_{A}),(B,\lambda_{B}))\) for the set of polarized isogenies of multiplier \(\ell\) from \((A,\lambda_{A})\) to \((B,\lambda_{B})\), i.e., \(f^{\vee}\lambda_{B}f=\ell\lambda_{A}\).
For \(f\in \Isog_{\ell}((A,\lambda_{A}),(B,\lambda_{B}))\), put
\[
\bfT_{f} = (B,\lambda_{B},\ker f^{\dagger}).
\]
This is a triple:
the subgroup \(\ker f^{\dagger}\) is a level on \((B,\lambda_{B})\) (Lemma \ref{lemma:isogeny-multiplier}).

An isomorphism from \(f\) to \(f^{\prime}\in\Isog_{\ell}((A^{\prime},\lambda_{A^{\prime}}),(B^{\prime},\lambda_{B^{\prime}}))\) is a pair \((u,v)\) of polarized isomorphisms \(u:A \to A^{\prime} \), \(v:B\to B^{\prime}\) such that \(v\circ f = f^{\prime} \circ u\).
For the set of isomorphism classes of isogenies, we write \(\Isog_{\ell}/\cong\), and we write \(\Aut(f)\) for the group of isomorphisms \(f\to f\).

\item For composable \(f\) and \(g\in \Isog_{\ell}((B,\lambda_{B}),(C,\lambda_{C}))\), we let \(\Aut(f,g)\) be the group of triples \((u,v,s)\) of polarized automorphisms of \(A\), \(B\), \(C\), with \(v\circ f = f \circ u\) and \(s\circ g = g \circ v\).
We say that \(g\) is a \emph{good extension} of \(f\) if \(\ker(gf)\cong (\Z/\ell^{2}\Z)^{n}\).

\item Let \(\bfT=(A,\lambda,H)\) and \(\bfT^{\prime}=(A^{\prime},\lambda^{\prime},H^{\prime})\) be triples.
We define the \emph{\(\ell\)-incidence set} as
\[
\scrI_{\ell}(\bfT,\bfT^{\prime}) =
\bigl\{f\in \Isog_{\ell}((A,\lambda),(A^{\prime},\lambda^{\prime}) 
\mid
\ker f \cap H= 0,\;
f(H)  = H^{\prime}
\bigr\}.
\]
\end{enumerate}
\end{defn}

We put \(d=\ell^{n(n+1)/2}\).

\begin{thm}[The graph of good extensions]
\label{theorem:good-extensions-graph}
Let \(\bfT=(A,\lambda,H)\) and \(\bfT^{\prime}=(A^{\prime},\lambda^{\prime},H^{\prime})\) be triples, with \(x=[\bfT]\) and \(y=[\bfT^{\prime}]\).
\begin{enumerate}[auto]
\item \emph{Regularity.}
In a symplectic basis of \((A[\ell],\omega_{\lambda})\) with \(H=\langle e_{1},\ldots,e_{n}\rangle\), we have \(\scrC(\bfT)=\{D_{S}\mid S\in \rmSym_{n}(\kappa)\}\), where \(D_{S}\) is defined by \eqref{eq:DS}.
Every vertex of \(\scrD_{n}(p,\ell)\) has exactly \(d\) outgoing edges:
\(|\scrC(\bfT)|= d = \ell^{n(n+1)/2}\).
\item \emph{Multiplicities.}
Let \(D_{1},\ldots,D_{r}\)  be representatives of the \(\Aut(\bfT)\)-orbits contained in the stable subset \(\scrC_{y}(\bfT)=\{D\mid y_{D}=y\}\).
Then,
\begin{equation}
w(x,y)= \sum_{i=1}^{r} [\Aut(\bfT):\Aut(\bfT)_{D_{i}}]
=\frac{|\scrI_{\ell}(\bfT,\bfT^{\prime})|}{|\Aut(\bfT^{\prime})|}
= \frac{|\scrI_{\ell}(x,y)|}{|\Aut(y)|}.
\end{equation}
The number \(r\) and the indices \([\Aut(\bfT):\Aut(\bfT)_{D_{i}}]\), up to order, do not depend on the choices of representatives \(\bfT\) or \(D_{i}\)'s, and \(|\scrI_{\ell}(\bfT,\bfT^{\prime})|\) depends only on \(x\) and \(y\).
More precisely, for \(D\in \scrC(\bfT)\), \(\{g\in \scrI_{\ell}(\bfT,\bfT^{\prime})\mid \ker g =D\}=\emptyset\) if \(y_{D}\neq y\), and if \(y_{D}=y\), then the group \(\Aut(\bfT^{\prime})\) acts on this set simply transitively by composition.

\item \emph{Vertices are incoming isogenies.}
For any two isogenies \(f\in \Isog_{\ell}((A,\lambda_{A}),(B,\lambda_{B}))\), \(f'\in \Isog_{\ell}((A',\lambda_{A'}),(B',\lambda_{B'}))\), the projection 
\[
\Isom(f,f') \to \Isom(\bfT_{f},\bfT_{f'}),\quad
(u,v)\mapsto v,
\]
is a bijection.
In particular, it induces an isomorphism of groups \(\Aut(f) \to \Aut(\bfT_{f})\), hence, \(v\in \Aut(\bfT_{f})\) if and only if there exists a unique \(u\in \Aut(A,\lambda_{A})\) such that \(vf=fu\).
The map
\[
\Isog_{\ell}/\cong \stosim \scrX_{n}(p,\ell),\quad
\bigl[(A,\lambda_{A}) \xto{f} (B,\lambda_{B})\bigr] \mapsto [\bfT_{f}],
\]
is a bijection, with inverse
\[
[(B,\lambda_{B},H)] \mapsto \bigl[(B/H,\lambda_{H}) \xto{q_{H}^{\dagger}} (B,\lambda_{B})\bigr].
\]
As such, we call \(q_{H}^{\dagger}\) the \emph{incoming isogeny} of the triple \((B,\lambda_{B},H)\).

\item \emph{Edges are good extensions.}
Let
\((A,\lambda_{A})\xto{f}(B,\lambda_{B})\xto{g} (C,\lambda_{C})\)
be isogenies of multiplier \(\ell\), and let \(D=\ker g\).
If \( c =\dim_{\kappa}(D\cap \ker f^{\dagger})\), then
\[
\ker(gf)\cong (\Z/\ell^{2})^{n- c } \oplus (\Z/\ell)^{2 c }.
\]
Thus, \(D\in \scrC(\bfT_{f})\) if and only if \(g\) is a good extension of \(f\).
In this case, \(y_{D}=[\bfT_{g}]\), and the map
\[
\Aut(f,g) \to \Aut(\bfT_{f})_{D},\quad
(u,v,s)\mapsto v,
\]
is an isomorphism of groups.
Every \(D\in \scrC(\bfT_{f})\) is the kernel of such a \(g\).
\end{enumerate}
\end{thm}

The construction of this graph is due to Decru and Reijnders \cite{DecruReijnders2026}.
They proved some, but not all, of the statements of this theorem.

\begin{proof}
(1)
This follows from Lemma \ref{lemma:basic-Lagrangian}.

(2)
Let \(\Isom(\bfT/D,\bfT')\) be the set of isomorphisms of triples \(\bfT/D\to \bfT'\).
We claim that the map
\[
\coprod_{D\in \scrC_{y}(\bfT)} \Isom(\bfT/D,\bfT') \to \scrI_{\ell}(\bfT,\bfT'),\quad
(D,t) \mapsto t\circ q_{D},
\]
is a bijection.
Indeed, \(tq_{D}\) has multiplier \(\ell\), its kernel is \(D\), and \(tq_{D}(H)=H'\).
Conversely, let \(g\in \scrI_{\ell}(\bfT,\bfT')\) and let \(D=\ker g\).
By Lemma \ref{lemma:isogeny-multiplier}, \(D\) is Lagrangian, and \(g=tq_{D}\) for a unique polarized isomorphism \(t:(A/D,\lambda_{D})\to (A',\lambda')\).
Since \(g\in \scrI_{\ell}(\bfT,\bfT')\), we have \(D\cap H=0\), so \(D\in\scrC(\bfT)\), and \(g(H)=H'\) upgrades \(t\) to an isomorphism of triples \(\bfT/D\to \bfT'\), hence \(y_{D}=y\).
Put \(\scrI_{D}=\{g\in \scrI_{\ell}(\bfT,\bfT')\mid \ker g =D\}\).
Then we have established a precise bijection \(\Isom(\bfT/D,\bfT') \to \scrI_{D}\), \(t\mapsto t\circ q_{D}\).
The group \(\Aut(\bfT')\) acts on \(\scrI_{D}\) by post-composition, and this action is simply transitive, given two factorizations \(g_{i}=t_{i}q_{D}\), the unique \(u\in \Aut(\bfT')\) such that \(ug_{1}=g_{2}\) is \(u=t_{2}t_{1}^{-1}\).
This shows that \(|\scrI_{D}|=|\Aut(\bfT')|\), and since \(\scrI_{\ell}(\bfT,\bfT')=\coprod_{D\in \scrC_{y}(\bfT)} \scrI_{D}\), we get
\[
|\scrI_{\ell}(\bfT,\bfT')| = \sum_{D\in \scrC_{y}(\bfT)} |\scrI_{D}| = |\scrC_{y}(\bfT)|\cdot|\Aut(\bfT')|=w(x,y)\cdot|\Aut(\bfT')|.
\]
Thus, \(w(x,y)=|\scrI_{\ell}(\bfT,\bfT')|/|\Aut(\bfT')|\).
By Lemma \ref{lemma:quotient-triple}, \(\scrC(\bfT)\) is a union of \(\Aut(\bfT)\)-orbits, we have \(\scrC_{y}(\bfT)=\coprod_{i=1}^{r} \Aut(\bfT)\cdot D_{i}\).
Thus,
\[
w(x,y)
=\sum_{i=1}^{r} |\Aut(\bfT)\cdot D_{i}|
=\sum_{i=1}^{r} [\Aut(\bfT):\Aut(\bfT)_{D_{i}}].
\]
The independence of the choices follows from Lemma \ref{lemma:quotient-triple}(4).
In particular, note that if \(u:\bfT \to \bfT_{1}\) and \(u':\bfT'\to \bfT_{1}'\) are isomorphisms of triples, then we have a bijection
\[
\scrI_{\ell}(\bfT,\bfT')\to \scrI_{\ell}(\bfT_{1},\bfT_{1}'),
\quad
g\mapsto u'gu^{-1}.
\]

(3)
Let \(f\in \Isog_{\ell}((A,\lambda_{A}),(B,\lambda_{B}))\), \(f'\in \Isog_{\ell}((A',\lambda_{A'}),(B',\lambda_{B'}))\).
Put \(H=\ker f^{\dagger}\) and \(H'=\ker f^{\prime\dagger}\).
By Lemma \ref{lemma:isogeny-multiplier}(3), \(\ker f^{\dagger}\) is Lagrangian in \(B[\ell]\), so \(\bfT_{f}\) is indeed a triple.
Let \(u:A\to A'\) and \(v:B\to B'\) be polarized isomorphisms such that \(vf=f'u\) so that \((u,v)\) is an isomorphism from \(f\) to \(f'\).
Taking adjoints and using \(u^{\dagger}=u^{-1}\), \(v^{\dagger}=v^{-1}\), we get \(uf^{\dagger}=f^{\prime \dagger}v\).
Thus, \(vf=f'u\) if and only if \(uf^{\dagger}=f^{\prime \dagger}v\).
Taking kernels, we see that \(H=\ker(uf^{\dagger})=\ker(f^{\prime \dagger}v)=v^{-1}(H')\), since \(u\) is injective.
Thus \(v\) is an isomorphism of triples \(\bfT_{f} \to \bfT_{f'}\).

Conversely, let \(v:\bfT_{f} \to \bfT_{f'}\) be an isomorphism of triples and let \(H=\ker f^{\dagger}\).
The isogenies \(f^{\dagger}:B \to A\) and \(f^{\prime \dagger}v:B \to A'\) have multiplier \(\ell\) and the same kernel since \(\ker(f^{\prime\dagger}v)=v^{-1}(\ker f^{\prime\dagger})=v^{-1}(H')=H\).
By Lemma \ref{lemma:isogeny-multiplier}, \(f^{\dagger}=tq_{H}\) and \(f^{\prime \dagger}v=t'q_{H}\) with polarized isomorphisms
\[
t:(B/H,\lambda_{H}) \to (A,\lambda_{A}),\quad
t':(B/H,\lambda_{H}) \to (A',\lambda_{A'}).
\]
So \(u=t't^{-1}\) is a polarized isomorphism such that \(uf^{\dagger}=f^{\prime\dagger}v\).
Since \(f^{\dagger}\), hence \(q_{H}\), is surjective, \(u=t't^{-1}\) is unique, for, any other such \(u\) would give \(utq_{H}=t'q_{H}\) hence \(ut=t'\).
This proves the stated bijection.
For \(f'=f\), this becomes an isomorphism of groups.

We now prove that the map \([f]\mapsto [\bfT_{f}]\) is a bijection.
By the above, \(f\cong f'\) if and only if \(\bfT_{f}\cong \bfT_{f'}\), the map is well defined on isomorphism classes and injective.

Finally, let \((B,\lambda_{B},H)\) be a triple with class \(x\in \scrX_{n}(p,\ell)\).
By Proposition \ref{proposition:quotient-lagrangian} and Lemma \ref{lemma:isogeny-multiplier}, the incoming isogeny \(q_{H}^{\dagger}:(B/H,\lambda_{H}) \to (B,\lambda_{B})\) is an isogeny of multiplier \(\ell\) between principally polarized superspecial abelian varieties.
Since \(\ker(q_{H}^{\dagger})^{\dagger})=\ker(q_{H})=H\), we have \(\bfT_{q_{H}^{\dagger}}=(B,\lambda_{B},H)\).
This proves surjectivity and completes the proof of (3).

(4)
Put \(H=\ker f^{\dagger}\) and \(M=\ker(gf)\).
The isogeny \(gf\) has multiplier \(\ell^{2}\), so by Lemma \ref{lemma:isogeny-multiplier}, the group \(M\) is annihilated by \(\ell^{2}\).
So \(M\) is Lagrangian in \(A[\ell^{2}]\) which has dimension \(\ell^{4n}\), hence \(|M|=\ell^{2n}\).
We have
\[
M[\ell]=\{z\in A[\ell]\mid gf(z)=0\} = \{z\in A[\ell]\mid f(z)\in D\}.
\]
By Lemma \ref{lemma:isogeny-multiplier}, \(f(A[\ell])=\ker f^{\dagger}=H\).
Restricting \(f\) to \(M[\ell]\), we have \(\ker(f|_{M[\ell]})=\ker f\cap M[\ell]=\ker f\) because \(\ker f\subset A[\ell]\) and \(\ker f\subset \ker(gf)=M\).
Then \(f(M[\ell])=f(A[\ell])\cap D=H\cap D\).
Thus we get an exact sequence \(0 \to \ker f \to M[\ell] \xto{f} D\cap H \to 0\), and taking orders, we get \(|M[\ell]|=|\ker f|\cdot |H\cap D|=\ell^{n}\cdot\ell^{c}=\ell^{n+c}\).
Write \(M\cong (\Z/\ell^{2})^{a}\oplus (\Z/\ell)^{b}\).
Then, \(|M|=\ell^{2a+b}\), whereas \(M[\ell]\cong (\Z/\ell)^{a+b}\).
Thus, we get \(2a+b=2n\) and \(a+b=n+c\), which gives \(a=n-c\), \(b=2c\), proving \(M\cong (\Z/\ell^{2})^{n-c}\oplus (\Z/\ell)^{2c}\).
Since \(D\) is Lagrangian, \(D\in \scrC(\bfT_{f})\) if and only if \(D\cap H=0\), if and only if \(c=0\).
On the other hand, \(f\) is a good extension of \(f\) if and only if \(\ker(gf)\cong (\Z/\ell^{2}\Z)^{n}\) if and only if \(c=0\).
This proves the equivalence of the statements.

Assume now that \(c=0\).
By Lemma \ref{lemma:isogeny-multiplier}, \(g=tq_{D}\) with \(t:(B/D,\lambda_{D})\to (C,\lambda_{C})\) a polarized isomorphism, and \(t(q_{D}(H))=g(H)=g(B[\ell])=\ker g^{\dagger}\) by Lemmas \ref{lemma:quotient-triple} and \ref{lemma:isogeny-multiplier} (since \(B[\ell]=H\oplus D\) and \(g(D)=0\)).
Since \(\bfT_{f}/D=(B/D,\lambda_{D},q_{D}(h))\) and \(\bfT_{g}=(C,\lambda_{C},\ker g^{\dagger})\), it follows that \(t\) is an isomorphism of triples \(\bfT_{f}/D\to \bfT_{g}\) and \(y_{D}=[\bfT_{g}]\).

Let \(v\in \Aut(\bfT_{f})\).
By (3), there is a unique polarized automorphism \(u\) of \(A\) such that \(vf=fu\).
Is \(s\) is a polarized automorphism of \(C\) with \(sg=gv\), then \(v^{-1}(D)=v^{-1}(\ker g)=\ker(gv)=\ker(sg)=\ker(g)=D\) (since \(s\) is injective).
Thus, \(v(D)=D\).
Thus, the map \((u,v,s)\mapsto v\) takes values in the stabilizer \(\Aut(\bfT_{f})_{D}\).

Conversely, let \(v\in \Aut(\bfT_{f})_{D}\).
By (3), there exists a unique \(u\in \Aut(A,\lambda_{A})\) such that \(vf=fu\).
Moreover, since \(v(H)=H\) and \(v(D)=D\), so we have
\[
gv(H)=g(H)=\ker g^{\dagger},\quad
\ker(gv)=v^{-1}(D)=D.
\]
Recall that \(\bfT_{f}=(B,\lambda_{B},H)\) and \(\bfT_{g}=(C,\lambda_{C},\ker g^{\dagger})\), so the other defining condition of \(\scrI_{\ell}(\bfT_{f},\bfT_{g})\) is that \(H\) be mapped to \(\ker g^{\dagger}\).
We already established that \(g(H)=\ker g^{\dagger}\), and we just established that \(gv\) maps \(H\) to \(\ker g^{\dagger}\).
Thus, \(g\) and \(gv\) both belong to \(\scrI_{\ell}(\bfT_{f},\bfT_{g})\) and have the same kernel \(D\).
By the simple transitivity of (2), there is a unique \(s\in \Aut(\bfT_{g})\) such that \(sg=gv\).
This proves \((u,v,s)\mapsto v\) is an isomorphism
Finally, every \(D\in \scrC(\bfT_{f})\) occurs as the kernel of a good extension of \(f\), namely the quotient isogeny \(q_{D}\) of Proposition \ref{proposition:quotient-lagrangian}.
\end{proof}

\subsubsection*{Definition of Decru and Reijnders}

We briefly recall the definition of the digraph given by Decru--Reijnders (see \cite[Definition 3]{DecruReijnders2026}) and explain how it coincides with our graph \(\scrD_{n}(p,\ell)\).
In DR26, Decru and Reijnders constructed the \emph{superspecial \((\ell)^{n}\)-isogeny digraph} \(\scrG_{n}(p,\ell)\) defined as follows.
Its vertices are the isomorphism classes \([(A,H)]\) where \(A\) is an \(n\)-dimensional principally polarized superspecial abelian variety over \(k\) and \(H\subset A[\ell]\) is a maximal isotropic subgroup, with the polarizations suppressed from notation.
The multiset of edges consists of an edge given by an ordered pair \((A_{1},H_{1}),(A_{2},H_{2}))\) for every maximal isotropic subgroup \(D\subset A_{1}[\ell]\) such that \(D\cap H_{1}=0\) and such that there exists an isogeny \(\Psi:A_{1} \to A_{2}\) for which \(\ker\Psi=D\) and \(\Psi(H_{1})=H_{2}\).

\begin{proposition}
The graphs \(\scrG_{n}(p,\ell)\) and \(\scrD_{n}(p,\ell)\) have the same vertices and the same number of edges between any two vertices.
For triples \(\bfT,\bfT^{\prime}\) with classes \(x,y\), and for \(D\in \scrC(\bfT)\), there is \(\Psi\in \scrI_{\ell}(\bfT,\bfT^{\prime})\) with \(\ker\Psi=D\) if and only if \(y_{D}=y\).
\end{proposition}

\begin{proof}
By construction, the vertex sets agree.
By Theorem \ref{theorem:good-extensions-graph}(2), the set of \(\Psi\in \scrI_{\ell}(\bfT,\bfT')\) with \(\ker\Psi=D\) is empty unless \(y_{D}=y\).
So \(D\) contributes an edge from \(x\) to \(y\) in \(\scrG_{n}(p,\ell)\) if and only if \(y=y_{D}\), if and only if \(D\in \scrC_{y}(\bfT)\).
\end{proof}

\section{Quaternionic coordinates and torsion}
\label{section:3}

In this section, we establish quaternionic coordinates.
Part of this is standard, so we shall be brief, except for added details regarding torsion coordinates.
For basic facts on quaternion algebras, see \cite{Vigneras1980,Voight2021}.

\subsection{Polarizations and isogenies as quaternionic matrices}

Basic references for this section include \cite{IbukiyamaKatsuraOort1986,JordanZaytman2026}.

We fix a supersingular elliptic curve \(E\) over \(k\), and put
\[
\calO=\End(E),\quad
B=\calO \otimes_{\Z}\Q.
\]
Then, \(B\) is the quaternion algebra over \(\Q\) ramified exactly at \(p\) and \(\infty\), and \(\calO\) is a maximal order of \(B\).
We denote by \(a\mapsto \bar{a}\) the canonical quaternion involution of \(B\), so that \(a+\bar{a}=\trd(a)\) and \(a\bar{a}=\nrd(a)\) are the reduced trace and the reduced norm.
Let \(\lambda_{E}:E \to E^{\vee}\) be the canonical principal polarization of \(E\).
The dual isogeny of \(a\in \calO\) is \(\bar{a}=\lambda_{E}^{-1}a^{\vee} \lambda_{E}\).

For a ring \(R\), not necessarily commutative, we write \(\rmop{M}_{n}(R)\) for the ring of \(n\times n\) matrices and \(\GL_{n}(R)=\rmop{M}_{n}(R)^{\times}\) for the group of units (with an inverse with entries in \(R\)).

We now fix the superspecial surface \(E^{n}\), whose endomorphism ring is \(\rmop{M}_{n}(\calO)\).
For \(X\in \rmop{M}_{n}(\calO)\), we write \(X=(x_{ij})\).
We put
\[
\lambda_{0} = \lambda_{E}^{\times n}:E^{n} \to (E^{n})^{\vee}=(E^{\vee})^{n},\quad
X^{*} = \bar{X}{}^{T}=(\bar{x}_{ji})_{ij},
\]
for the product polarization and the conjugate transpose, respectively.
For an isogeny \(X\), the dual isogeny has matrix \((x_{ji}^{\vee})_{ij}\) of \(\End((E^{\vee})^{n})\), so that
\[
X^{*} = \lambda_{0}^{-1} X^{\vee} \lambda_{0} \quad (X\in \rmop{M}_{n}(\calO)).
\]
A matrix \(h\in \rmop{M}_{n}(B\otimes F)\) with \(h^{*}=h\) is called \emph{hermitian}.
We let
\[
\scrH_{n}=\{h\in \GL_{n}(\calO)\mid h^{*}=h,\,
x^{*}hx>0~\text{for all}~x\in B^{n}\setminus\{0\}\},
\]
the set of positive definite hermitian matrices which are invertible over \(\calO\).
For \(h\in \scrH_{n}\), let
\[
\Aut(h)=\{U\in \GL_{n}(\calO) \mid U^{*}hU=h\}.
\]

We now recall the IKO correspondence (see \cite{IbukiyamaKatsuraOort1986,JordanZaytman2026}).

\begin{theorem}
\label{theorem:IKO}
\begin{enumerate}[auto]
\item Every superspecial abelian variety of dimension \(n\geq 2\) is isomorphic to \(E^{n}\).
\item The map
\[
\scrH_{n} \to \{\text{principal polarizations of}~E^{n}\},\quad
h\mapsto \lambda_{0}h,
\]
is a bijection.
\end{enumerate}
\end{theorem}

\begin{defn}[IKO coordinates]
Let \([(A,\lambda_{A})]\in \rmSS_{n}(p)\).
A \emph{coordinate} on \(A\) is an isomorphism of unpolarized abelian varieties \(\iota:A\stosim E^{n}\).
The \emph{form} of \(\iota:A \to E^{n}\) is the unique matrix \(h\in \scrH_{n}\) such that
\[
\lambda = \iota^{\vee} \lambda_{0}h \iota,\quad\text{i.e.},\quad
h_{A} = \lambda_{0}^{-1}(\iota_{A}^{-1})^{\vee}\lambda_{A} \iota_{A}^{-1},
\]
so that \(\iota:(A,\lambda) \to (E^{n},\lambda_{0}h)\) is a polarized isomorphism.
For a homomorphism \(f:A \to C\), its \emph{matrix} in coordinates \(\iota_{A}\), \(\iota_{C}\) on \(A\), \(C\), is the matrix \(F=\iota_{C} f  \iota_{A}^{-1}\in \rmop{M}_{n}(\calO)\).
\end{defn}

We recall the multiplier equation in IKO coordinates.

\begin{lemma}[Multiplier in coordinates]
\label{lemma:multipliers}
Let \(f:(A,\lambda_{A})\to (C,\lambda_{C})\) have matrix \(F\) in IKO coordinates with forms \(h_{A}\), \(h_{C}\), and let \(N\) be a positive integer.
Then, the matrix of \(f^{\dagger}\) is \(h_{A}^{-1}F^{*}h_{C}\), and
\[
f^{\vee} \lambda_{C} f = N \lambda_{A}
\quad\Leftrightarrow\quad
F^{*}h_{C}F=Nh_{A}.
\]
Conversely, every \(F\in \rmop{M}_{n}(\calO)\) with \(F^{*}h_{C}F=Nh_{A}\) is the matrix of an isogeny of multiplier \(N\).
\end{lemma}

\subsection{The inner form of \(\bfGSp_{2n}\)}

We use the group \(\bfG\) of unitary similitudes of the standard hermitian form \(\sum_{i} \bar{x}_{i}y_{i}\) over \(\calO\), an inner form of \(\bfGSp_{2n}\), split at \(\ell\):
\(\bfG(\Q_{\ell})=\bfGSp_{2n}(\Q_{\ell})\).

More precisely, if \(R\) is a commutative ring, put \(\calO_{R}=\calO\otimes R\) with the appropriate extension of involutions.
Let \(\bfGL_{n,\calO}\) be the affine group scheme over \(\Z\) with \(\bfGL_{n,\calO}(R)=\GL_{n}(\calO_{R})\), and let \(\bfG_{m}\) be the multiplicative group.
We regard \(\calO\otimes \Z[1/\ell]\) as a subring of \(B=\calO\otimes \Q\).

\begin{defn}
\begin{enumerate}[auto]
\item Let \(\bfG\) be the \emph{quaternionic unitary group of similitudes}, a closed subgroup scheme of \(\bfGL_{n,\calO}\), with
\[
\bfG(R) = \{x\in \GL_{n}(\calO \otimes R) \mid x^{*}x=\nu(x)I_{n}~\text{for some}~\nu(x)\in R^{\times}\}.
\]
The \emph{multiplier} is the character \(\nu_{\bfG}:\bfG\to \bfG_{m}\), wuch that \(x^{*}x=\nu_{\bfG}(x)I_{n}\), and \(\bfG^{1} = \ker \nu_{\bfG}\), i.e., \(\bfG^{1}(R)= \{x\in \GL_{n}(\calO \otimes R) \mid x^{*}x=I_{n}\}\).

\item 
Let \(J=\tm{ & I_{n} \\ -I_{n}}\).
The \emph{generalized symplectic group of similitudes} is the closed subgroup scheme \(\bfGSp_{2n}\) of \(\bfGL_{2n}\) over \(\Z\) with
\[
\bfGSp_{2n}(R) = \{g\in \GL_{2n}(R) \mid g^{T}Jg\in R^{\times}J\},
\]
with multiplier \(\nu:\bfGSp_{2n} \to \bfG_{m}\) such that \(g^{T}Jg=\nu(g)J\) and \(\bfSp_{2n}=\ker\nu\).
\end{enumerate}
\end{defn}

Let \(B_{\ell}=B\otimes \Q_{\ell}\) and \(\calO_{\ell} = \calO\otimes \Z_{\ell}\).
Put
\[
V=\Q_{\ell}^{2n},\quad
\Lambda=\Z_{\ell}^{2n},\quad
\langle v,w\rangle = v^{T}Jw,\quad
J_{2} = \m{ 0 & 1 \\ -1 & 0}.
\]
For \(v=(x_{1},\ldots,x_{n},y_{1},\ldots,y_{n})^{T}\in V\) write \(v_{i}=(x_{i},y_{i})^{T}\in \Q_{\ell}^{2}\) so that \(\langle v,w\rangle = \sum_{i=1}^{n} v_{i}^{T} J_{2} w_{i}\).

For a homomorphism of \(\Q_{\ell}\)-algebras \(\epsilon:B_{\ell}\to \rmop{M}_{2}(\Q_{\ell})\), we define
\[
\rho_{\epsilon}:\rmop{M}_{n}(B_{\ell}) \to \rmop{M}_{2n}(\Q_{\ell}),\quad
(\rho(X)v)_{i} = \sum_{j=1}^{n} \epsilon(x_{ij}) v_{j}\quad
\bigl(X=(x_{ij}),\, v\in V\bigr).
\]
The map \(\rho\) depends on \(\epsilon\) but we will suppress the dependence.
Te map \(\epsilon\) will be a splitting of \(B\) at \(\ell\), and \(\rho\) will extend it to matrix algebras.

\begin{lemma}[Splitting at an unramified prime \(\ell\)]
\label{lemma:unramified}
\begin{enumerate}[auto]
\item There is an isomorphism of \(\Q_{\ell}\)-algebras \(\epsilon:B_{\ell} \stosim \rmop{M}_{2}(\Q_{\ell})\) with \(\epsilon(\calO_{\ell})=\rmop{M}_{2}(\Z_{\ell})\).
Every such \(\epsilon\) satisfies \(\epsilon(\bar{b})=J_{2}^{-1} \epsilon(b)^{T}J_{2}\) for \(b\in B_{\ell}\).

\item Fix \(\epsilon\) as in (1).
The map \(\rho=\rho_{\epsilon}:\rmop{M}_{n}(B_{\ell}) \to \rmop{M}_{2n}(\Q_{\ell})\) is an isomorphism of \(\Q_{\ell}\)-algebras such that \(\rho(\rmop{M}_{n}(\calO_{\ell}))=\rmop{M}_{2n}(\Z_{\ell})\), and for \(X\in \rmop{M}_{n}(B_{\ell})\) and \(v,w\in V\),
\[
\langle \rho(X)v,w\rangle = \langle v,\rho(X^{*})w\rangle,\quad
\rho(X^{*})=J^{-1}\rho(X)^{T}J.
\]
\item The map
\[
\bfG_{\Z_{\ell}} \to \bfGSp_{2n,\Z_{\ell}},\quad
X\mapsto \rho(X),
\]
is an isomorphism of group schemes compatible with multipliers: \(\nu(\rho(X))=\nu_{\bfG}(X)\).

\item Let \(\calO[1/\ell]=\calO\otimes\Z[1/\ell]\subset B \subset B_{\ell}\).
An element \(Z\in \rmop{M}_{n}(\calO[1/\ell])\) such that \(\rho(X)\Lambda \subset \Lambda\) must lie in \(\rmop{M}_{n}(\calO)\).
\end{enumerate}
\end{lemma}

\begin{proof}
For (1) and (2), see, e.g., \cite[\S 3.3.2, proof of Theorem 19]{JordanZaytman2026}.
The formula for the canonical involution holds for every splitting because \(\epsilon(\bar{b})=\tr(\epsilon(b))I_{2}-\epsilon(b)\), which is equal to \(J_{2}^{-1}\epsilon(b)^{T}J_{2}\).

For (3), extending scalars in (2) to commutative \(\Z_{\ell}\)-algebras \(R\) shows that \(X^{*}X=cI_{n}\) if and only if \(\rho_{R}(X^{*})\rho_{R}(X)=cI_{2n}\), if and only if \(\rho_{R}(X)^{T}J\rho_{R}(X)=cJ\).
This defines precisely the \(R\)-points of the desired groups.

(4) follows from (2) and the equality \(\calO[1/\ell]\cap \calO_{\ell}=\calO\) inside \(B_{\ell}\), which can be seen from choosing a \(\Z\)-basis of \(\calO\) and the fact that \(\Z[1/\ell]\cap \Z_{\ell}=\Z\).
\end{proof}

\begin{defn}
Fix \(\epsilon\) and \(\rho\) as in Lemma \ref{lemma:unramified}.
Put
\[
G_{0}=\bfG(\Q_{\ell}),\quad
K_{0}=\bfG(\Z_{\ell}),\quad
\Gamma_{0} = \bfG(\Z[1/\ell])\subset G_{0}.
\]
These are groups of matrices of size \(n\).
Put
\[
G \cong \bfGSp_{2n}(\Q_{\ell}),\quad
K\cong \bfGSp_{2n}(\Z_{\ell}),\quad
G^{+} \cong \bfSp_{2n}(\Q_{\ell}),\quad
\Gamma = \rho(\Gamma_{0}).
\]
These are groups of matrices of size \(2n\).
\end{defn}

By Lemma \ref{lemma:unramified}, \(\rho\) restricts to an isomorphism of groups \(G_{0}\to G\) with
\[
\rho(K_{0})=K,\quad
\rho(\bfG^{1}(\Q_{\ell}))=G^{+},\quad
\nu(\rho(X))=\nu_{\bfG}(X)\quad (X\in G_{0}).
\]
So \(\Gamma\) is a subgroup of \(G\).
More precisely, \(\Gamma_{0}\) is the group of matrices \(X\in \GL_{n}(\calO\otimes \Z[1/\ell])\) with \(X^{*}X\in \Z[1/\ell]^{\times}I_{n}\), and \(\Gamma\) is the group of matrices \(\rho(X)\) with \(X\in \Gamma_{0}\).
The group \(G\) acts on \(V\) and every \(g\in G\) satisfies \(\langle gv,gw\rangle = \nu(g)\, \langle v,w\rangle\).
The group \(\bfG_{\Q}\) is an inner form of \(\bfGSp_{2n,\Q}\) split at \(\ell\) by \(\rho\).

We shall make an attempt for clarity to distinguish matrices of size \(n\) and \(2n\) by either the map \(\rho\) or by the subscript \(0\), although occasionally this will not be possible.

\begin{lemma}
\label{lemma:strong-approximation}
\begin{enumerate}[auto]
\item For every \([(A,\lambda)]\in \rmSS_{n}(p)\), there exist an integer \(m\geq 0\) and an isogeny \((E^{n},\lambda_{0}) \to (A,\lambda)\) of multiplier \(\ell^{m}\).
\item We have \(\nu(\Gamma)=\{\ell^{m}\mid m\in\Z\}\).
\end{enumerate}
\end{lemma}

\begin{proof}
(1)
This is a consequence of strong approximation for \(\bfG\).
Use quaternionic coordinates and apply \cite[Theorem 43]{JordanZaytman2026}, which is an immediate application of the strong approximation theorem for the absolutely almost simple simply connected \(\Q\)-group \(\bfG^{1}\) of type \(C_{n}\).

(2)
This also follows from strong approximation, but for the simply connected group \(\bfSL_{1}(B)\).
For \(\eta_{0}\in \Gamma_{0}\), \(c=\nu_{\bfG}(\eta_{0})\in \Z[1/\ell]^{\times} = \pm \ell^{\Z}\).
Since the first diagonal entry of \(\eta_{0}^{*}\eta_{0}=cI_{n}\) is \(\sum_{i} \nrd(x_{i1})>0\), it follows that \(\nu_{\bfG}(\Gamma_{0})\subset \ell^{\Z}\).
The converse follows from \cite[Lemma 6]{JordanZaytman2026}.
Strong approximation gives an element \(b\in \calO\otimes \Z[1/\ell]\) with \(\nrd(b)=\ell\), and its inverse \(\ell^{-1}\bar{b}\) lies in \(\calO\otimes \Z[1/\ell]\), so \(bI_{n}\in \Gamma_{0}\), so \(bI_{n}\in \Gamma_{0}\), and \(\nu_{\bfG}(bI_{n})=\bar{b}b=\ell\).
The claim for \(\Gamma\) follows by compatibility of multipliers and \(\Gamma=\rho(\Gamma_{0})\).
\end{proof}

\subsection{Torsion coordinates and the lattice associated to a kernel}

We now use coordinates for torsion.
Let \(\iota\) be a coordinate for \((A,\lambda)\).
Then, \(\iota\) is a polarized isomorphism \((A,\lambda) \to (E^{n},\lambda_{0}h)\) for its form \(h\in \scrH_{n}\).
Thus, \(\iota\) identifies \(A[\ell^{m}]\) with \(E^{n}[\ell^{m}]\) and the Weil pairing of \(\lambda\) with that of \(\lambda_{0}h\).
Thanks to the splitting \(\rho\), we can read the torsion of \(A\) through \(\iota\), replacing the \(\ell\)-adic Tate modules.
Here, \(\Lambda\) plays the role of \(T_{\ell}(E^{n})\), and for an appropriate choice of matrix \(X\), the lattice \(\rho(X)^{-1}\Lambda\) plays the role of \(V_{\ell}(X)^{-1}T_{\ell}(E^{n})\).

For \(h\in \scrH_{n}\), put \(\langle v,w\rangle_{h}=\langle v, \rho(h)w\rangle\) on \(V\).
For a lattice \(L\subset V\), i.e., a \(\Z_{\ell}\)-submodule generated by a basis of \(V\), let
\[
L^{\#}=\{v\in V \mid \langle v,L\rangle \subset \Z_{\ell}\}
\]
be its \emph{dual}.
Thus, \(\Lambda^{\#} = \Lambda\), and \((cL)^{\#} = c^{-1} L^{\#}\) for \(c\in \Q_{\ell}^{\times}\).
For \(X\in \GL_{n}(B_{\ell})\), Lemma \ref{lemma:unramified} gives \(\langle v,\rho(X)w\rangle = \langle \rho(X^{*})v,w\rangle\) for \(v,w\in V\).
Hence, for every lattice \(L\subset V\),
\begin{equation}
\label{eq:dual-transformed-lattice}
\bigl(\rho(X)L\bigr)^{\#} = \rho(X^{*})^{-1}L^{\#}.
\end{equation}

\subsubsection*{The torsion identification}

Let \(m\geq 1\) and let \(R_{m}=\Z/\ell^{m}\Z\).
Since \(\ell\neq p\), by \cite[Proof of theorem 42.1.9]{Voight2021} and \cite[Corollary III.6.4]{Silverman2009}, the \(R_{m}\)-module \(E[\ell^{m}]\) is free of rank \(2\), and the natural map \(\calO/\ell^{m}\calO \to \End_{R_{m}}(E[\ell^{m}])\) is an isomorphism.
Through \(\epsilon\), the ring \(\rmop{M}_{2}(R_{m})\cong \rmop{M}_{2}(\Z_{\ell})/\ell^{m}I_{2}\) thus acts on \(E[\ell^{m}]\).
Denote the matrix units by \(e_{ij}\).
Then, \(E[\ell^{m}]=e_{11}E[\ell^{m}]\oplus e_{22} E[\ell^{m}]\), and \(e_{21}\) maps the first summand isomorphically onto the second with inverse \(e_{12}\).
Since free modules are projective, the summands are projective, hence free since \(R_{m}\) is a local ring (e.g., \cite[Theorem 2.5]{Matsumura1989}), so each summand is free of rank \(1\).
We pick a generator \(w_{1}\) of \(e_{11}E[\ell^{m}]\) and let \(w_{2}=e_{21}w_{1}\).
Then, \(e_{ij} w_{k} = \delta_{jk} w_{i}\), so each \(b\in \calO\) acts on \(E[\ell^{m}]\) in the basis \((w_{1},w_{2})\) by the matrix \(\epsilon(b) \mod \ell^{m}\).

For \(z=(z_{1},\ldots,z_{n})^{T}\in E^{n}[\ell^{m}]\) write \(z_{i} = \alpha_{i} w_{1} + \gamma_{i} w_{2}\) with \(\alpha_{i},\gamma_{i}\in R_{m}\).
We identify \(R_{m}\) with \(\Z_{\ell}/\ell^{m}\Z_{\ell}\), hence \(R_{m}^{2n}\) with \(\Lambda/\ell^{m}\Lambda\).
Mapping \(z\) to its coordinate column \((\alpha_{1},\ldots,\alpha_{n},\gamma_{1},\ldots,\gamma_{n})^{T}\in R_{m}^{2n} = \Lambda / \ell^{m}\Lambda\) is an isomorphism of abelian groups, and multiplication by \(\ell^{-m}\) is the canonical isomorphism \(\Lambda/\ell^{m}\Lambda \to \ell^{-m}\Lambda/\Lambda\), \(t+\ell^{m}\Lambda\mapsto \ell^{-m}t+\Lambda\).
We define \(\Theta_{m}\) as their composition, and put
\refstepcounter{equation}
\label{eq:torsion-identification}
\begin{align}
\tag{\theequation a}
\Theta_{m}&:E^{n}[\ell^{m}] \xto{\text{coord.~column.}}\Lambda / \ell^{m}\Lambda \xto{\times \ell^{-m}} \ell^{-m}\Lambda/\Lambda,\\
\tag{\theequation b}
\zeta_{m} &= e_{\lambda_{E},\ell^{m}}(w_{1},w_{2})\in \mu_{\ell^{m}}(k).
\end{align}
Thus, \(\Theta_{m}(z)=\ell^{-m}t+\Lambda\) for any lift \(t\in \Lambda\) of the coordinate column of \(z\).
We write
\[
\ell^{m}\Theta_{m}: E^{n}[\ell^{m}] \to \Lambda / \ell^{m}\Lambda
\]
for the first isomorphism, so that \(\ell^{m}\Theta_{m}(z)\) is the column of the coordinates of \(z\), and \(\Theta_{m}\) is \(\ell^{m}\Theta_{m}\) followed by multiplication by \(\ell^{-m}\).
For every \(m\geq 1\), we fix such a basis \((w_{1},w_{2})\) of \(E[\ell^{m}]\), and with it \(\Theta_{m}\) and \(\zeta_{m}\).

\begin{lemma}[Torsion coordinates]
\label{lemma:torsion-coordinates}
Let \(m\geq 1\).
The map
\[
\Theta_{m}:E^{n}[\ell^{m}] \stosim \ell^{-m}\Lambda/\Lambda,
\]
is an isomorphism of groups, and \(\zeta_{m}\) is a generator of \(\mu_{\ell^{m}}(k)\).
Moreover, the following properties hold.
\begin{enumerate}[auto]
\item \(\Theta_{m}(Xz)=\rho(X)\Theta_{m}(z)\) for \(X\in \rmop{M}_{n}(\calO)\) and \(z\in E^{n}[\ell^{m}]\).
\item
For \(h\in \scrH_{n}\) and \(x,y\in E^{n}[\ell^{m}]\),
\[
e_{\lambda_{0}h,\ell^{m}}(x,y) = \zeta_{m}^{\langle \ell^{m}\Theta_{m}(x),\ell^{m}\Theta_{m}(y)\rangle_{h}},
\]
where the exponent is computed with the reduction modulo \(\ell^{m}\) of the form \(\langle\;,\;\rangle_{h}\) on \(\Lambda\), which has values in \(\Z_{\ell}/\ell^{m}\Z_{\ell}\).
In particular, \(x\) and \(y\) are orthogonal for \(e_{\lambda_{0}h,\ell^{m}}\) if and only if \(\ell^{m}\Theta_{m}(x)\) and \(\ell^{m}\Theta_{m}(y)\) are orthogonal for this reduction.

\item Let \(h\in \scrH_{n}\) and let \(D\subset E^{n}[\ell^{m}]\) be a subgroup, with orthogonal \(D^{\perp}\) for \(e_{\lambda_{0}h,\ell^{m}}\) and let \(L\) be the lattice with \(\Lambda \subset L \subset \ell^{-m}\Lambda\) and \(\Theta_{m}(D)=L/\Lambda\).
Then,
\[
\Theta_{m}(D^{\perp}) = \ell^{-m} \rho(h)^{-1} L^{\#}/\Lambda.
\]
Hence, \(D\) is Lagrangian for \(e_{\lambda_{0}h,\ell^{m}}\) if and only if \(L^{\#}=\ell^{m} \rho(h)L\).
For \(h=I_{n}\), these conditions read
\[
\Theta_{m}(D^{\perp}) = \ell^{-m} L^{\#} /\Lambda
\quad\text{and}\quad
L^{\#} = \ell^{m}L.
\]
\end{enumerate}
\end{lemma}

Thus, \(\Theta_{m}\) transforms the subgroups of \(E^{n}[\ell^{m}]\) into the lattices between \(\Lambda\) and \(\ell^{-m}\Lambda\).
Under this correspondence, taking orthogonal complements sends the lattice \(L\) to \(\ell^{-m}\rho(h)^{-1}L^{\#}\).
For instance, \(D=0\) corresponds to \(L=\Lambda\), and \(D^{\perp}=E^{n}[\ell^{m}]\) to \(\ell^{-m}\Lambda\).

\begin{proof}
The map \(\Theta_{m}\) is clearly an isomorphism of groups.

(1)
Let \(X=(x_{ij})\in \rmop{M}_{n}(\calO)\) and write \(t_{j}\in \Z_{\ell}^{2}\) for the \(j\)-th pair of coordinates of \(t\), hence a lift of \((\alpha_{j},\gamma_{j})^{T}\).
By the construction of the basis \((w_{1},w_{2})\), the coordinates of \((Xz)_{i}=\sum_{j=1}^{n} x_{ij}z_{j}\) are \(\sum_{j=1}^{n} \epsilon(x_{ij})t_{j} \mod \ell^{m}\), i.e., the reduction mod \(\ell^{m}\) of \((\rho(X)t)_{i}\) by the definition of \(\rho\).
So \(\ell^{m}\Theta_{m}(Xz)=\rho(X)t+\ell^{m}\Lambda\).
Hence, \(\Theta_{m}(Xz)=\ell^{-m}\rho(X)t+\Lambda=\rho(X)(\ell^{-m}t+\Lambda)=\rho(X)\Theta_{m}(z)\).
The action on the quotient is well defined because \(\rho(X)\Lambda\subset \Lambda\).

If \(\zeta_{m}\) had order \(<\ell^{m}\), then \(\zeta_{m}^{\ell^{m-1}}=1\).
Put \(u=\ell^{m-1}w_{1}\neq 0\) since \(w_{1}\) is a basis element.
Then, by the properties of the Weil pairing, and in the multiplicative notation,
\begin{align*}
e_{\lambda_{E},\ell^{m}}(u,w_{1})
& = e_{\lambda_{E},\ell^{m}}(w_{1},w_{1})^{\ell^{m-1}} = 1,\\
e_{\lambda_{E},\ell^{m}}(u,w_{2}) & = \zeta_{m}^{\ell^{m-1}}=1.
\end{align*}
Since \(w_{1},w_{2}\) generate \(E[\ell^{m}]\), we get \(e_{\lambda_{E},\ell^{m}}(u,w)=1\) for every \(w\in E[\ell^{m}]\), hence by nondegeneracy of the pairing, \(u=0\), a contradiction.
Thus \(\zeta_{m}\) has order \(\ell^{m}\).

Write \(e=e_{\lambda_{E},\ell^{m}}\) for short.
Since the pairing is alternating and bilinear, we have
\[
e(\alpha w_{1}+\gamma w_{2},\alpha' w_{1}+\gamma' w_{2}) = \zeta_{m}^{\alpha\gamma'-\gamma\alpha'},\quad
\alpha\gamma'-\gamma\alpha' = \m{\alpha & \gamma} J_{2} \m{\alpha'\\ \gamma'}.
\]
The dual of the \(i\)-th inclusion \(E\to E^{n}\) is the \(i\)-th projection of \((E^{n})^{\vee}=(E^{\vee})^{n}\), so by writing \(x\) as a sum of its projections, we get
\[
e_{\lambda_{0},\ell^{m}}(x,y) = e_{E^{n},\ell^{m}}(x,\lambda_{0}y)
=\prod_{i=1}^{n} e_{\lambda_{E},\ell^{m}}(x_{i},y_{i}).
\]
Then, if \(s,t\in\Lambda\) are lifts of \(\ell^{m}\Theta_{m}(x),\ell^{m}\Theta_{m}(y)\) respectively, we have \(e_{\lambda_{0},\ell^{m}}(x,y)=\zeta_{m}^{s^{T}Jt}=\zeta_{m}^{\langle s,t\rangle}\).
For an arbitrary principal polarization, the same argument gives
\[
e_{\lambda_{0}h,\ell^{m}}(x,y) = e_{\lambda_{0},\ell^{m}}(x,hy) = 
\zeta_{m}^{s^{T}J\rho(h)t} = \zeta_{m}^{\langle s,t\rangle_{h}},
\]
because the column of \(hy\) is \(\rho(h)t\) by (1).
Since \(s\) and \(t\) represent \(\ell^{m}\Theta_{m}(x)\) and \(\ell^{m}\Theta_{m}(y)\), this is (2).
Since \(\zeta_{m}\) has order \(\ell^{m}\), \(e_{\lambda_{0}h,\ell^{m}}(x,y)=1\) if and only if \(\langle s,t\rangle_{h} \in \ell^{m}\Z_{\ell}\).

(3)
Let \(D\subset E^{n}[\ell^{m}]\) correspond to the lattice \(L\) under \(\Theta_{m}\) as in the statement.
Multiplication by \(\ell^{m}\) maps \(L/\Lambda\) onto \(\ell^{m}L/\ell^{m}\Lambda\) so \(\ell^{m}\Theta_{m}(D)=\ell^{m}L/\ell^{m}\Lambda\).
By (2), an element with coordinate column \(t+\ell^{m}\Lambda\) belongs to \(D^{\perp}\) exactly when \(\langle s,t\rangle_{h} \in \ell^{m}\Z_{\ell}\) for every \(s\in \ell^{m}L\).
Therefore,
\[
\ell^{m}\Theta_{m}(D^{\perp}) =
\{t\in \Lambda \mid \langle \ell^{m}L,t\rangle_{h}\subset \ell^{m}\Z_{\ell}\}/\ell^{m}\Lambda.
\]
But
\[
\langle \ell^{m}L,t\rangle_{h} \subset \ell^{m}\Z_{\ell}
\Leftrightarrow \langle L,\rho(h)t\rangle \subset \Z_{\ell}
\Leftrightarrow \rho(h)t\in L^{\#}
\Leftrightarrow t\in \rho(h)^{-1}L^{\#}.
\]
Thus, \(\ell^{m}\Theta_{m}(D^{\perp})=\rho(h)^{-1}L^{\#}/\ell^{m}\Lambda\).
From \(\Lambda\subset L\subset \ell^{-m}\Lambda\), we get \(\ell^{m}\Lambda\subset L^{\#}\subset \Lambda\) since \(\Lambda\) is self-dual.
Since \(\rho(h)\) stabilizes \(\Lambda\), we also have \(\ell^{m}\Lambda\subset \rho(h)^{-1}L^{\#}\subset \Lambda\).
Therefore, \(\Theta_{m}(D^{\perp})=\ell^{-m}\rho(h)^{-1}L^{\#}/\Lambda\).

Finally, \(D\) is Lagrangian if and only if \(\Theta_{m}(D)=\Theta_{m}(D^{\perp})\), if and only if \(L/\Lambda=\ell^{-m}\rho(h)^{-1}L^{\#}/\Lambda\) if and only if \(L=\ell^{-m}\rho(h)^{-1}L^{\#}\), if and only if \(L^{\#} = \ell^{m}\rho(h)L\).
\end{proof}

\begin{lemma}[The lattice associated to a kernel]
\label{lemma:lattice-kernel}
Let \(h,h^{\prime}\in \scrH_{n}\), \(m\geq 0\), and let \(X\in \rmop{M}_{n}(\calO)\) satisfy \(X^{*}h^{\prime}X=\ell^{m}h\).
The following hold.
\begin{enumerate}[auto]
\item \(\Lambda \subset \rho(X)^{-1}\Lambda\subset \ell^{-m}\Lambda\) and \(\Theta_{m}(\ker X)=\rho(X)^{-1}\Lambda/\Lambda\) if \(m\geq 1\).
\item \(\langle \rho(X)v,\rho(X)w\rangle_{h^{\prime}} = \ell^{m}\langle v,w\rangle_{h}\) for \(v,w\in V\).
\item If \(h=I_{n}\), the lattice \(L=\rho(X)^{-1}\Lambda\) satisfies \(L^{\#}=\ell^{m}L\).
\end{enumerate}
\end{lemma}

\begin{proof}
(1)
Since \(h,h^{-1}\in \GL_{n}(\calO)\), we have \(X^{\dagger}=h^{-1}X^{*}h^{\prime}\in \rmop{M}_{n}(\calO)\), and from \(X^{*} h^{\prime}X=\ell^{m}h\), we get \(X^{\dagger}X=\ell^{m}I_{n}\).
So \(X\) is invertible in \(\rmop{M}_{n}(B)\), with \(X^{-1}=\ell^{-m}X^{\dagger}\).
By Lemma \ref{lemma:unramified}, \(\rho(X),\rho(X^{\dagger})\in \rmop{M}_{2n}(\Z_{\ell})\), so \(\rho(X)\Lambda\subset \Lambda\) and \(\rho(X^{\dagger})\Lambda\subset\Lambda\), from which we get
\[
\Lambda \subset \rho(X)^{-1}\Lambda,\quad
\rho(X)^{-1}\Lambda = \ell^{-m} \rho(X^{\dagger}\Lambda \subset \ell^{-m}\Lambda.
\]

Let \(m\geq 1\).
If \(z\in E^{n}(k)\) and \(z\in \ker X\), so that \(Xz=0\), then \(\ell^{m}z=X^{\dagger}Xz=0\), so \(\ker X\subset E^{n}[\ell^{m}]\).
By Lemma \ref{lemma:torsion-coordinates}, \(\Theta_{m}\) carries the endomorphism \(X\) of \(E^{n}[\ell^{m}]\) to the endomorphism \(v+\Lambda \mapsto \rho(X)v+\Lambda\) of \(\ell^{-m}\Lambda/\Lambda\), whose kernel is the image \(\Theta_{m}(\ker X)\).
Let \(v\in \ell^{-m}\Lambda\).
Then, \(v+\Lambda\) is in the kernel of the image of \(X\) if and only if \(\rho(X)v+\Lambda=\Lambda\), if and only if \(v\in \rho(X)^{-1}\Lambda\).
Thus, the kernel is \((\rho(X)^{-1}\Lambda\cap \ell^{-m}\Lambda)/\Lambda\).
Since we also have \(\Lambda\subset \rho(X)^{-1}\Lambda \subset \ell^{-m}\Lambda\), this simplifies to \(\Theta_{m}(\ker X)=\rho(X)^{-1}\Lambda/\Lambda\) as asserted.

(2)
By Lemma \ref{lemma:unramified}, \(\rho(X^{*})\) is the adjoint of \(\rho(X)\) for the form \(\langle\;,\;\rangle\), so we have
\begin{align*}
\langle \rho(X)v,\rho(X)w\rangle_{h^{\prime}}
& = \langle \rho(X)v,\rho(h^{\prime}X)w\rangle\\
& = \langle v,\rho(X^{*}h^{\prime}X)w\rangle
 = \ell^{m}\langle v,\rho(h)w\rangle
 = \ell^{m}\langle v,w\rangle_{h}.
\end{align*}

(3)
Let \(h=I_{n}\), so that \(X^{*}h'X=\ell^{m}I_{n}\), hence \(X^{*}=\ell^{m}X^{-1}h^{\prime-1}\).
Let \(L=\rho(X)^{-1}\Lambda\).
Applying \eqref{eq:dual-transformed-lattice} to \(X^{-1}\) and the lattice \(\Lambda\), we have \((\rho(X^{-1})\Lambda)^{\#}=\rho(X^{*})\Lambda^{\#}\).
Combined with \(\Lambda^{\#}=\Lambda\) and \(\rho(h')\Lambda=\Lambda\), we get
\[
L^{\#} = \bigl(\rho(X)^{-1}\Lambda\bigr)^{\#}
=\rho(X^{*})\Lambda
= \ell^{m} \rho(X)^{-1} \rho(h^{\prime-1})\Lambda
= \ell^{m} \rho(X)^{-1} \Lambda
= \ell^{m} L.
\]
This completes the proof.
\end{proof}

\section{Vertices as pairs of lattices}
\label{section:4}

To a triple \((A,\lambda,H)\) and an isogeny \(\phi:(E^{n},\lambda_{0})\to (A,\lambda)\) of \(\ell\)-power multiplier, we attach \emph{two} lattices \(L_{\phi}\) and \(L_{\phi,H}\) which record \(\ker\phi\) and \(\ker q_{H}\phi\), respectively:
\[
\begin{tikzcd}[row sep=0em]
E^{n} \rar{\phi} & A \rar{q_{H}} & A/H \\
\Lambda \rar[symbol={\subset}] & L_{\phi} \rar[symbol={\subset}] & L_{\phi,H}
\end{tikzcd}
\]
The goal of this section is to understand the action of \(G\) on these lattices.
In related works, homothety classes of lattices are used when studying the \emph{projective} symplectic group;
this has some drawbacks for us because we specifically work with \(\bfGSp_{2n}\).

\subsection{Lattices and parahoric subgroups}

We work with lattices in \(V\) and the similitude group \(G\), identifying the stabilizers \(K\) and \(P\).
For this construction, we follow Haines \cite[\S 3.1.2]{Haines2005}, though we keep our symplectic convention (Definition \ref{definition:symplectic}).
Let \(V=\Q_{\ell}^{2n}\) as before, with the standard symplectic basis \((e_{1},\ldots,e_{n},f_{1},\ldots,f_{n})\), i.e.,
\[
\langle e_{i}, f_{j} \rangle = \delta_{ij},\quad
\langle e_{i}, e_{j} \rangle = \langle f_{i}, f_{j}\rangle = 0.
\]
The same vectors, ordered in Haines' notation \cite[\S 3.1.2]{Haines2005}, would give \((e_{1},\ldots,e_{n},f_{n},\ldots,f_{1})\), indexed from \(1\) to \(2n\), giving the matrix \(\tm{0 & R_{n} \\ - R_{n} & 0}\) for the alternating form, where \(R_{n}\) is the antidiagonal identity matrix.
In our convention, the form is the matrix \(J=\tm{0 & I_{n} \\ -I_{n} & 0}\).

For integers \(1\leq \alpha\leq \beta\leq n\), and \(x=e\) or \(x=f\), we write
\[
\Lambda[x\mid \alpha,\beta]=\bigoplus_{r=\alpha}^{\beta} \Z_{\ell} x_{r},\quad
\Lambda[x]=\Lambda[x\mid 1,n].
\]
If \(\alpha>\beta\), the lattice is zero.
Thus, \(\Lambda=\Lambda[e]\oplus \Lambda[f]\), with \(\Lambda^{\#}=\Lambda\).
We write \(\Lambda_{i}^{\rmH}\) for the lattices denoted \(\Lambda_{i}\) in \cite{Haines2005}.
In his setting, his chain multiplies the first \(i\) vectors of the basis by \(\ell^{-1}\) as in the case of \(\GL_{2n}\).
So for his ordering (from \(1\) to \(2n\)), we need to reverse the order for the second half (thus going from \(1\) to \(n\), then from \(2n\) down to \(n+1\)).
Thus, for \(0\leq i\leq n\),
\begin{alignat*}{2}
\Lambda_{i}^{\rmH} & = \ell^{-1} \Lambda[e\mid 1,i] \oplus \Lambda[e\mid i+1,n] \oplus \Lambda[f],&\quad
\Lambda_{n}^{\rmH} & = \ell^{-1}\Lambda[e]\oplus \Lambda[f],\\
\Lambda_{2n-i}^{\rmH} & = \ell^{-1} \Lambda[e] \oplus \Lambda[f\mid 1,i] \oplus \ell^{-1}\Lambda[f\mid i+1,n],&\quad
\Lambda_{2n}^{\rmH} & = \ell^{-1}\Lambda.
\end{alignat*}
The first chain multiplies \(e_{1},\ldots,e_{n}\) by \(\ell^{-1}\), in this order, and then \(f_{n},\ldots,f_{1}\) by \(\ell^{-1}\) in that order.
These two formulas coincide for \(i=n\).
We then define the other lattices periodically, \(\Lambda_{i+2n}^{\rmH} = \ell^{-1} \Lambda_{i}^{\rmH}\) for \(i\in \Z\).
We then have
\[
\Lambda_{0}^{\rmH} =\Lambda \subset \Lambda_{1}^{\rmH} \subset \Lambda_{2}^{\rmH} \subset \cdots \subset \Lambda_{2n}^{\rmH} = \ell^{-1}\Lambda.
\]
since \(e_{r}\) is paired with \(f_{r}\), the dual of \(\Lambda_{i}^{\rmH}\) is \(\Lambda[e]\oplus \ell\Lambda[f\mid 1,i]\oplus \Lambda[f\mid i+1,n]\), which is \(\ell\) times \(\Lambda_{2n-i}^{\rmH}\).
Thus, the duality is
\[
(\Lambda_{i}^{\rmH})^{\#} = \ell \Lambda_{2n-i}^{\rmH} = \Lambda_{-i}^{\rmH} \quad (\forall i\in \Z),
\]
first for \(0\leq i\leq n\), then for \(n\leq i\leq 2n\) by taking duals, and then extending the duality for all \(i\) by periodicity.
Let \(\scrJ\subset \{-n,\ldots,n\}\) be a nonempty subset such that \(\scrJ=-\scrJ\) (this set is denoted by \(J\) in \cite{Haines2005}).
This defines a \emph{parahoric subgroup}
\[
P_{\scrJ} = \bigcap_{i\in \scrJ} \Stab_{G}(\Lambda_{i}^{\rmH}).
\]
Thus, \(P_{\scrJ}\) stabilizes each lattice individually, and all of them simultaneously.
In this work, we only need the following two cases: \(\scrJ=\{0\}\) and \(\scrJ=\{-n,0,n\}\).
For \(\scrJ=\{0\}\), the lattice \(\Lambda_{0}^{\rmH}\) is just \(\Lambda\).
Thus,
\[
P_{\{0\}}=\Stab_{G}(\Lambda)=K=\bfGSp_{2n}(\Z_{\ell}).
\]
Indeed, an element in \(\bfGSp_{2n}(\Z_{\ell})\) and its inverse have entries in \(\Z_{\ell}\) so stabilizes \(\Lambda\), and conversely, if \(g\in G\) and \(g\Lambda=\Lambda\), then \(g\in \GL_{2n}(\Z_{\ell})\cap G\), and \(\nu(g)J=g^{T}Jg\) is invertible over \(\Z_{\ell}\), s \(\nu(g)\in \Z_{\ell}^{\times}\), and \(g\in \bfGSp_{2n}(\Z_{\ell})\).
Now consider \(\scrJ=\{-n,0,n\}\).
Since \(\Lambda_{-n}^{\rmH}=\ell \Lambda_{n}^{\rmH}\) and \(G\) commutes with scalars, the lattices \(\Lambda_{\pm n}^{\rmH}\) have the same stabilizer.
Thus,
\[
P_{\{-n,0,n\}} = \{g\in G \mid g\Lambda_{0}^{\rmH}=\Lambda_{0}^{\rmH} ,\, g\Lambda_{n}^{\rmH}=\Lambda_{n}^{\rmH}\}.
\]
We thus consider the chain of lattices
\[
\cdots \subset \ell \Lambda_{n}^{\rmH} \subset \Lambda_{0}^{\rmH} \subset \Lambda_{n}^{\rmH} \subset \ell^{-1} \Lambda_{0}^{\rmH} \subset \ell^{-1} \Lambda_{n}^{\rmH} \subset \cdots,
\]
all of them scalar \(\ell\)-power multiples of \(\Lambda_{0}^{\rmH}=\Lambda\) and of \(\Lambda_{n}^{\rmH} = \ell^{-1}\Lambda[e]\oplus \Lambda[f]\).
Thus, \(g\in G\) stabilizes the chain if and only if it stabilizes \(\Lambda_{0}^{\rmH}\) and \(\Lambda_{n}^{\rmH}\), so for every \(n\), we only need two lattices.
For clarity, let us write out one period of the chain in the case \(n=2\).
We have
\begin{align*}
\Lambda_{0}^{\rmH}
& = \Lambda[e] \oplus \Lambda[f]
&& = \langle e_{1},e_{2},f_{1},f_{2}\rangle,\\
\Lambda_{1}^{\rmH}
& = \ell^{-1}\Lambda[e\mid 1,1] \oplus \Lambda[e\mid 2,2]\oplus \Lambda[f]
&& = \langle \ell^{-1}e_{1},e_{2},f_{1},f_{2}\rangle,\\
\Lambda_{2}^{\rmH}
& = \ell^{-1}\Lambda[e]\oplus \Lambda[f]
&& = \langle \ell^{-1}e_{1},\ell^{-1}e_{2},f_{1},f_{2}\rangle,\\
\Lambda_{3}^{\rmH}
& = \ell^{-1}\Lambda[e] \oplus \Lambda[f\mid 1,1]\oplus \ell^{-1}\Lambda[f\mid 2,2]
&& = \langle \ell^{-1}e_{1},\ell^{-1}e_{2},f_{1},\ell^{-1}f_{2}\rangle,\\
\Lambda_{4}^{\rmH}
& = \ell^{-1}\Lambda[e] \oplus \ell^{-1}\Lambda[f]
&& = \ell^{-1} \Lambda_{0}^{\rmH},
\end{align*}
where we write \(\langle \;\;\rangle\) for the \(\Z_{\ell}\)-span.
The two main lattices of the chain are \(\Lambda_{0}^{\rmH}\) and \(\Lambda_{2}^{\rmH}\).

Our goal is to identify the sets of lattices that occur in these two cases with \(G/K\) (for \(\scrJ=\{0\}\)) and with \(G/P\) (for \(\scrJ=\{-n,0,n\}\)) respectively.

\begin{defn}[Lattices, chains, and parahoric subgroups]
\label{definition:lattice-chains-parahoric-subgroups}
\begin{enumerate}[auto]
\item For \(j\in \Z\), let \(\rmLat_{j}\) be the set of lattices \(L\subset V\) with \(L^{\#}=\ell^{j}L\), and \(\rmLat=\bigcup_{j} \rmLat_{j}\).
For \(L\in \rmLat_{j}\), the form \(b_{j}(\;,\;)=\ell^{j} \langle \;,\;\rangle\) is alternating and perfect on \(L\), since the condition \(L^{\#}=\ell^{j}L\) means that \(L\) is self-dual for \(b_{j}\).
We equip the \(\kappa\)-vector space \(L/\ell L\) with the nondegenerate alternating form \(\bar{b}_{j}\) induced by \(b_{j}\).
In the other direction, for a subspace \(W\subset L/\ell L\), we write \(W^{\circ} \subset L\) for its inverse image.

\item We define the set \(\rmCh\) to be the set of pairs of lattices \((L,L^{\prime})\) such that
\[
L\subset L^{\prime} \subset \ell^{-1}L,\quad\text{where}~
L\in \rmLat_{j},\;
L^{\prime}\in \rmLat_{j+1},\;\text{for some}~j\in \Z.
\]
\item Put
\[
U_{0} = \kappa^{n} \oplus 0 \subset \Lambda / \ell \Lambda,\quad
a = \m{\ell I_{n} & 0 \\ 0 & I_{n}}\in G,\quad
\Lambda_{\bullet} = (\Lambda_{0}^{\rmH},\Lambda_{n}^{\rmH})
=(\Lambda,a^{-1}\Lambda).
\]
The \emph{Siegel parahoric subgroup} is \(P=P_{\{-n,0,n\}}\), the stabilizer of \(\Lambda_{\bullet}\) in \(G\):
\[
P = \{g\in G \mid g\Lambda = \Lambda,\, g(a^{-1}\Lambda) = a^{-1}\Lambda\}\subset K.
\]
For \(k\in K\), we write \(\bar{k}\) for its reduction modulo \(\ell\).
\end{enumerate}
\end{defn}

A direct computation gives \(a^{T}Ja=\ell J\), so \(a\in G\) and \(\nu(a)=\ell\).
Thus, the multiplier (in \(\bfGSp_{2n}\)) of \(a\) is \(\nu(a)=\ell\), and \(a^{-1}\Lambda=\ell^{-1}\Lambda[e]\oplus\Lambda[f]=\Lambda_{n}^{\rmH}\), so \(\ell a^{-1}\Lambda= U_{0}^{\circ}\), and \((a^{-1}\Lambda)^{\#}=\ell (a^{-1}\Lambda)\) by the duality formula for \(\Lambda_{n}^{\rmH}\).
Thus, \(\Lambda\in \rmLat_{0}\), \(a^{-1}\Lambda\in \rmLat_{1}\), and \(\Lambda_{\bullet}\in \rmCh\), with \(j=0\).

For \(L\in \rmLat_{j}\), the pair \((L/\ell L,\bar{b}_{j})\) is a symplectic space over \(\kappa\).
For \(L=\Lambda\) and \(j=0\), the form is \(\bar{b}_{0}(v,w)=v^{T} \bar{J}w\) on \(\kappa^{2n}\), where \(\bar{J}\) is \(J\) reduced mod \(\ell\).
Thus, the reduction \((\bar{e}_{1},\ldots,\bar{e}_{n},\bar{f}_{1},\ldots,\bar{f}_{n})\) of the standard basis is a symplectic basis of \(\kappa^{2n}\), and \(U_{0}=\langle \bar{e}_{1},\ldots,\bar{e}_{n}\rangle\).
Thus, \(U_{0}\) is Lagrangian, and its Lagrangian complements are the subspaces \(D_{S} = \{(Sy,y)\}\) where \(S\in \rmSym_{n}(\kappa)\) by Lemma \ref{lemma:basic-Lagrangian}.
For \(g\in G\), and a lattice \(L\), we have \(\langle z,gw\rangle = \nu(g) \, \langle g^{-1}z,w\rangle\), so we have
\begin{equation}
\label{eq:transform-duality}
(gL)^{\#} = \nu(g)^{-1} \, gL^{\#}.
\end{equation}
If \(\nu(g)=\ell^{i}u\) with \(u\in \Z_{\ell}^{\times}\) a unit, and \(L\in \rmLat_{j}\), then \((gL)^{\#}=\ell^{j-i}(gL)\), so \(gL\in \rmLat_{j-i}\).
If now \((L,L')\in \rmCh\), with \(L\in\rmLat_{j}\), \(L'\in \rmLat_{j+1}\), and \(L\subset L'\subset \ell^{-1}L\), then \(gL\subset gL'\subset g(\ell^{-1}L)=\ell^{-1}(gL)\), thus \(gL\in \rmLat_{j-i}\) and \(gL'\in \rmLat_{(j-i)+1}\), so \((gL,gL')\in \rmCh\).
Thus, \(G\) acts on \(\rmLat\) and on \(\rmCh\).

For \(g\in G\), we have \(g(\rmLat_{j})\subset \rmLat_{j-i}\) precisely when \(\nu(g)\in \ell^{i}\Z_{\ell}^{\times}\).
Let \(Z\subset G\) denote the center, so that \(Z=\Q_{\ell}^{\times} I_{2n}\), the group of scalar matrices in \(G\).
Then, \(Z=\ell^{\Z} \times \Z_{\ell}^{\times}\), and \(\nu(cI_{2n})=c^{2}\).

The next proposition studies the properties of \(G/K\) and \(G/P\).

\begin{proposition}
\label{proposition:lattices-chains-to-orbits}
\begin{enumerate}[auto]
\item The stabilizer of \(\Lambda\) in \(G\) is \(K\), and
\[
P=K\cap (a^{-1}Ka)= \{k\in K\mid \bar{k} U_{0}=U_{0}\}.
\]
This is a compact open subgroup.
In block form, \(P\) consists of elements of \(K\) whose lower left \(n\times n\) block is divisible by \(\ell\).

\item Let \(L\in \rmLat_{j}\).
Then, the map
\begin{align*}
\{W\mid W~ \text{is a subspace},\, W\subset L/\ell L\}&\to
\{M\mid M~\text{is a lattice},\, L\subset M\subset\ell^{-1}L\},\\
W &\mapsto \ell^{-1}  W^{\circ} ,
\end{align*}
is a bijection, with inverse \(M \mapsto \ell M / \ell L\).
Further, we have \((\ell^{-1}  W^{\circ} )^{\#}=\ell^{j} (W^{\perp})^{\circ}\), where \(W^{\perp}\) is the orthogonal of \(W\) for \(\bar{b}_{j}\).
In particular, \((L,\ell^{-1} W^{\circ} )\in \rmCh\) if and only if \(W\) is Lagrangian.

\item The maps
\[
\begin{aligned}
G/K &\to \rmLat,\\
gK & \mapsto g\Lambda,
\end{aligned}\quad
\begin{aligned}
G/P &\to \rmCh,\\
gP & \mapsto g\Lambda_{\bullet},
\end{aligned}
\]
are bijections.
In particular, we have the bijection
\[
K/P \to \rmLag(\Lambda/ \ell \Lambda, \bar{b}_{0}),\quad
kP\mapsto \bar{k} U_{0},
\]
and \([K:P]=\prod_{i=1}^{n} (\ell^{i}+1)\).

\item The scalars \(\Z_{\ell}^{\times}\) act trivially on \(\rmLat\) and on \(\rmCh\), and \(\ell\) maps \(\rmLat_{j}\) onto \(\rmLat_{j-2}\).
Moreover, \(\Z_{\ell}^{\times} I_{2n} \subset P \subset K\), \(\ell^{\Z}I_{2n}\subset \Gamma\), so that
\[
\Gamma gK=\Gamma g ZK,\quad
\Gamma gP=\Gamma g ZP,\quad
\text{for every}~g\in G.
\]
\end{enumerate}
\end{proposition}

Note that in (4), the scalar matrix \(\ell^{i}I_{2n}\) is \(\rho(\ell^{i}I_{n})\) with \(\ell^{i}I_{n}\in \Gamma_{0}\).

\begin{proof}
(1)
We already know that \(P_{\{0\}}=\Stab_{G}(\Lambda)=K\), so the stabilizer of \(a^{-1}\Lambda\) in \(G\) is the conjugate \(a^{-1}Ka\), hence \(P=K\cap a^{-1}Ka\), a compact open subgroup of \(G\) since \(K\) is compact open.
For the block form, note that \(\ell a^{-1}\Lambda=\Lambda[e]\oplus \ell \Lambda[f]\), which is the inverse image in \(\Lambda\) of \(U_{0} = \langle \bar{e}_{1},\ldots,\bar{e}_{n}\rangle\), thus this is \( U_{0}^{\circ}\).
It follows that \(k\in K\) stabilizes \(a^{-1}\Lambda\) if and only if it stabilizes \(\ell a^{-1}\Lambda= U_{0}^{\circ}\), hence if and only if \(\bar{k} U_{0} = U_{0}\), i.e., the lower left block of \(\bar{k}\) is zero.

(2)
The \(\Z_{\ell}\)-submodule \( W^{\circ} \) is the inverse image of \(W\) under the reduction mod \(\ell\) map \(L\to L/\ell L\), so \(\ell L \subset  W^{\circ} \subset L\).
It has finite index in \(L\) so it is a lattice, and we have \(L\subset \ell^{-1} W^{\circ} \subset \ell^{-1} L\).
For the inverse map, if \(L\subset L^{\prime} \subset \ell^{-1}L\), then \(\ell L\subset \ell L^{\prime}\subset L\), and \(\ell L^{\prime}/\ell L\) is an \(\Z_{\ell}\)-submodule of \(L/\ell L\), that is, a \(\kappa\)-subspace.
Starting from \(\ell^{-1} W^{\circ} \), the inverse map as defined gives \( W^{\circ} /\ell L = W\).
The other direction is similar, and both maps preserve inclusions.

For the duality, let \(z\in V\) with \(\langle z,  W^{\circ} \rangle \subset \Z_{\ell}\).
Since \(\ell L\subset  W^{\circ} \), we get \(z\in (\ell L)^{\#}=\ell^{-1}L^{\#}=\ell^{j-1}L\) since \((cL)^{\#} = c^{-1}L^{\#}\) for \(c\in \Q_{\ell}^{\times}\) and \(L^{\#}=\ell^{j}L\) since \(L\in \rmLat_{j}\).
From \(z\in \ell^{j-1}L\), write \(z=\ell^{j-1}x\) with \(x\in L\).
Then, \(\langle z, W^{\circ} \rangle \subset \Z_{\ell}\) means that \(\langle \ell^{j-1}x, W^{\circ} \rangle\subset \Z_{\ell}\), i.e., \(b_{j}(x, W^{\circ} )\subset \ell \Z_{\ell}\), i.e., \(x\in  W^{\perp,\circ} \).
Hence, \( (W^{\circ}) ^{\#}=\ell^{j-1} W^{\perp,\circ} \), and \((\ell^{-1} W^{\circ} )^{\#}=\ell^{j}  W^{\perp,\circ} \).
Then, \((L,\ell^{-1} W^{\circ} )\in \rmCh\) if and only if \(\ell^{-1} W^{\circ} \) lies between \(L\) and \(\ell^{-1}L\), which we have already verified, and the additional condition that \(\ell^{-1} W^{\circ} \in \rmLat_{j+1}\).
The dual condition is \((\ell^{-1} W^{\circ} )^{\#}=\ell^{j+1}(\ell^{-1} W^{\circ} )=\ell^{j} W^{\circ} \), hence the condition boils down to \(W=W^{\perp}\).

(3)
By part (1), \(K\) and \(P\) are the stabilizers of \(\Lambda\) and of \(\Lambda_{\bullet}\) respectively, so it remains to prove that the \(G\) acts transitively on \(\rmLat\) and on \(\rmCh\).
Let \(L\in \rmLat_{j}\).
Since \(L^{\#}=\ell^{j}L\), the dual of \(L\) with respect to \(b_{j}=\ell^{j}\langle\;,\;\rangle\) is then \(\ell^{-j}L^{\#}=L\).
By \cite[Proposition 1.3]{Shimura1963} applied to the alternating form \(b_{j}\) on \(V\) and the \(\Z_{\ell}\)-lattice \(L\), there exists a symplectic basis \(y_{1},\ldots,y_{n},z_{1},\ldots,z_{n})\) of \((V,b_{j})\) and integers \(c_{1},\ldots,c_{n}\), such that
\[
L = \bigoplus_{r=1}^{n} \Z_{\ell} y_{r} \oplus \bigoplus_{r=1}^{n} \ell^{c_{r}} \Z_{\ell} z_{r}.
\]
Since \(b_{j}(y_{r},z_{s})=\delta_{rs}\), the dual of this lattice with respect to \(b_{j}\) is \(\bigoplus_{r=1}^{n} \ell^{-c_{r}}\Z_{\ell} y_{r} \oplus \bigoplus_{r=1}^{n}  \Z_{\ell} z_{r}\).
Since \(L\) is self-dual, this implies \(c_{r}=0\) for every \(r\).
Let \(g_{1}\) be the matrix whose columns are the vectors of this symplectic basis expressed in the standard basis of \(V\).
Then, \(g_{1}\Lambda=L\).
Moreover, the matrix of \(b_{j}\) in the standard basis is \(\ell^{j}J\), whereas its matrix in the new chosen symplectic basis is \(J\).
The change of basis then implies \(g_{1}^{T}(\ell^{j}J)g_{1} = J\), so \(g_{1}\in G\) with \(\nu(g_{1})=\ell^{-j}\).
This proves that \(G\) acts transitively on \(\rmLat\).

Let now \((L,L^{\prime})\in \rmCh\), with \(L\in \rmLat_{j}\), and choose \(g_{1}\) as above.
Since \(G\) acts on \(\rmCh\), we have \(g_{1}^{-1}(L,L')=(\Lambda,g_{1}^{-1}L')\in \rmCh\).
By (2), the second lattice can be expressed as \(g_{1}^{-1}L'=\ell^{-1}W^{\circ}\) for a unique Lagrangian subspace \(W\) of \((\Lambda/\ell\Lambda,\bar{b}_{0})\).
By Lemma \ref{lemma:basic-Lagrangian}, there is a symplectic basis \((u_{1},\ldots, u_{n},v_{1},\ldots,v_{n})\) of this space with \(W=\langle u_{1},\ldots,u_{n}\rangle\).
Let \(s\) be the matrix with these vectors whose columns are these vectors in the reduction of the standard basis.
Since both bases are symplectic for \(\bar{b}_{0}\), we have \(s^{T}\bar{J}s=\bar{J}\), so \(s\in \bfSp_{2n}(\kappa)\), and moreover, \(sU_{0}=W\), since \(s\bar{e}_{i} = u_{i}\).
This symplectic matrix can be lifted to \(k\in \bfSp_{2n}(\Z)\subset K\) with \(\bar{k}=s\);
this follows from the fact that the symplectic group is generated by symplectic transvections (see \cite{Artin1957}), so one can just lift those generators, or for a convenient result, one can use \cite[Theorem 1]{NewmanSmart1964} (the symplectic transvection lift also proves the theorem cited).
Taking inverse images under reduction gives \(kU_{0}^{\circ}=W^{\circ}\).
Since \(\ell a^{-1}\Lambda=U_{0}^{\circ}\), the element \(g=g_{1}k\) satisfies
\[
g\Lambda = g_{1}\Lambda = L,\quad
ga^{-1}\Lambda =g\ell^{-1}U_{0}^{\circ}=\ell^{-1}g_{1}kU_{0}^{\circ} = \ell^{-1}g_{1}W^{\circ}=L'.
\]
Thus, \(g(\Lambda,a^{-1}\Lambda)=(L,L')\), so \(G\) acts transitively on \(\rmCh\).

For the last claim, the bijection \(G/P \to \rmCh\), \(gP\mapsto g\Lambda_{\bullet}\) restricts to a bijection from \(K/P\) to the set of pairs in \(\rmCh\) with first lattice \(\Lambda\), since \(k\in K\), the stabilizer of \(\Lambda\) in \(G\).
So \(kP \mapsto (k\Lambda,ka^{-1}\Lambda)=(\Lambda,ka^{-1}\Lambda)\).
By (2), the lattices \(L^{\prime}\) with \((\Lambda,L^{\prime})\in\rmCh\) are of the form \(\ell^{-1} W^{\circ} \) with \(W\in \rmLag(\Lambda/\ell \Lambda,\bar{b}_{0})\).
With \(L^{\prime}=ka^{-1}\Lambda\), we have \(\ell L^{\prime}=k(\ell a^{-1}\Lambda)=k U_{0}^{\circ}\).
Then, \(k\in K\) acts on \(\Lambda/\ell \Lambda\) by \(\bar{k}\), and \(k U_{0}^{\circ}\) maps to \(\bar{k}U_{0}\).
Thus, the map \(kP \mapsto \bar{k}U_{0}\) is a bijection \(K/P \to \rmLag(\Lambda/\ell \Lambda,\bar{b}_{0})\).
The count follows, e.g., from \cite[(3)]{JordanZaytman2026}.

(4)
For a unit \(u\in \Z_{\ell}^{\times}\), we have \(uL=L\) for every lattice \(L\), so \(uI_{2n}\) acts trivially and stabilizes \(\Lambda\) and \(a^{-1}\Lambda\), i.e., \(uI_{2n}\in P\subset K\).
Since \((\ell I_{n})^{*}(\ell I_{n})= \ell^{2} I_{n}\), so \(\ell I_{2n}\) has multiplier \(\ell^{2}\) and by \eqref{eq:transform-duality}, it maps \(\rmLat_{j}\) onto \(\rmLat_{j-2}\).
For \(i\in \Z\), the matrix \(\ell^{i}I_{n}\) lies in \(\Gamma_{0}\), and \(\rho(\ell^{i}I_{n})=\ell^{i}I_{2n}\), so \(\ell^{\Z}I_{2n}\subset \Gamma\).
Let \(g\in G\) and \(z=\ell^{i} u I_{2n}\in Z\), with \(\in \Z\) and \(u\in \Z_{\ell}^{\times}\).
Since \(z\) is central and \(uI_{2n}\in P\), we have \(gzP=\ell^{i}g(uI_{2n})P=\ell^{i}gP\subset \Gamma gP\).
Thus, \(\Gamma gZP=\Gamma gP\), hence also \(\Gamma gZK=\Gamma GK\) since \(PK=K\).
\end{proof}

\subsection{The lattices of an \(\ell\)-power isogeny}

We now construct the objects needed to study our isogenies.

\begin{defn}
\label{definition:lattice-ell-power}
Let \([(A,\lambda)]\in \rmSS_{p}\).
We define an \emph{\(\ell\)-power isogeny to \((A,\lambda)\)} to be an isogeny \(\phi:(E^{n},\lambda_{0})\to (A,\lambda)\) of multiplier \(\ell^{m}\) for some \(m\geq 0\).
Let \(\iota:A \to E^{n}\) be a coordinate on \(A\) with form \(h\), and let \(\gamma=\iota\circ \phi \in \rmop{M}_{n}(\calO)\) be the matrix of \(\phi\), so that the multiplier equation is \(\gamma^{*}h\gamma=\ell^{m}I_{n}\).
Put
\begin{align*}
L_{\phi}
& = \rho(\gamma)^{-1}\Lambda,\\
\beta_{\phi}:A[\ell] &\stosim \ell^{-1} L_{\phi}/L_{\phi},\quad
z\mapsto \rho(\gamma)^{-1}\Theta_{1}(\iota z).
\end{align*}
Here, \(\beta_{\phi}\) is an isomorphism of abelian groups as the composite
\[
A[\ell] \xto{\iota} E^{n}[\ell] \xto{\Theta_{1}} \ell^{-1}\Lambda/\Lambda \xto{\rho(\gamma)^{-1}} \ell^{-1}L_{\phi}/L_{\phi}.
\]
(See Lemma \ref{lemma:torsion-coordinates} for \(\Theta_{1}\).)
Both groups are annihilated by \(\ell\), so this is an isomorphism of vector spaces over \(\kappa\).
We write \(\ell\beta_{\phi}\) for the isomorphism
\[
\ell \beta_{\phi}:A[\ell] \xto{\beta_{\phi}} \ell^{-1}L_{\phi}/L_{\phi} \xto{\times \ell} L_{\phi} / \ell L_{\phi}.
\]
For a subgroup \(D\subset A[\ell]\), let \(W_{D}=\ell\beta_{\phi}(D)\subset L_{\phi}/\ell L_{\phi}\) be its image;
it depends on \(\phi\) which is fixed.
Put
\[
L_{\phi,D} = \ell^{-1}W_{D}^{\circ},
\]
where \(W^{\circ}\subset L_{\phi}\) denotes the inverse image of a subspace \(W\subset L_{\phi}/\ell L_{\phi}\).
Equivalently, \(L_{\phi,D}\) is the inverse image of \(\beta_{\phi}(D)\) in \(\ell^{-1}L_{\phi}\).
Thus,
\[
L_{\phi} \subset L_{\phi,D} \subset \ell^{-1}L_{\phi},\quad\text{and}\quad
L_{\phi,D}/L_{\phi}=\beta_{\phi}(D).
\]
\end{defn}

Note that inverses of isogenies are taken over \(\Q\), so that \(\phi^{-1} = \ell^{-m} \phi^{\dagger} \in \Hom(A,E^{n})\otimes\Q\), with matrix \(\gamma^{-1}\).
The matrix \(\gamma^{-1}\) maps \(\ell^{-1}\Lambda/\Lambda\) isomorphically onto \(\ell^{-1}L_{\phi}/L_{\phi}\).
If \(\iota\) is replaced by \(U\iota\) with \(U\in \GL_{n}(\calO)\), then \(\gamma\) is replaced by \(U\gamma\);
since \(\rho(U)\Lambda=\Lambda\) and \(\Theta_{1}(U\iota z) = \rho(U) \Theta_{1}(\iota z)\), the lattice \(L_{\phi}\) and the map \(\beta_{\phi}\) depend only on \(\phi\).
Every \((A,\lambda)\) has an \(\ell\)-power isogeny by Lemma \ref{lemma:strong-approximation}.

Let \(\phi\) be an \(\ell\)-power isogeny to \((A,\lambda)\) of multiplier \(\ell^{m}\), and let \(\phi'\) \(\ell\)-power isogeny to \((A',\lambda')\) of multiplier \(\ell^{m'}\).
For a polarized isomorphism \(u:(A,\lambda) \to (A',\lambda')\), we put
\[
\eta_{u,0} = \phi^{\prime -1 } u \phi \in \End(E^{n}) \otimes \Q = M_{n}(B),\quad
\eta_{u} = \rho(\eta_{u,0})\in M_{2n}(\Q_{\ell}).
\]

\begin{lemma}[The lattices of an isogeny]
\label{lemma:lattice-isogeny}
Let \(\phi,\phi',\eta_{u}\) be as above.
\begin{enumerate}[auto]
\item We have \(\Lambda \subset L_{\phi} \subset \ell^{-m}\Lambda\), \(L_{\phi}\in \rmLat_{m}\), and \(\Theta_{m}(\ker\phi)=L_{\phi}/\Lambda\) if \(m\geq 1\).

\item We have a bijection
\begin{align*}
\{\text{subgroups of}~A[\ell]\}&\to \{\text{lattices}~M\mid L_{\phi} \subset M\subset \ell^{-1}L_{\phi}\},\\
D&\mapsto L_{\phi,D}.
\end{align*}
It preserves inclusions and intersections, and \(L_{\phi,D^{\perp}}=\ell^{-(m+1)}L_{\phi,D}^{\#}\).
In particular, \(D\) is Lagrangian if and only if \((L_{\phi},L_{\phi,D})\in \rmCh\).

\item Let \(f\in \Isog_{\ell}((A,\lambda),(C,\lambda_{C}))\) and \(D=\ker f\).
Then \(f\phi\) is an \(\ell\)-power isogeny to \((C,\lambda_{C})\), and
\[
L_{f\phi}=L_{\phi,D},\quad
L_{f\phi,f(A[\ell])}=\ell^{-1}L_{\phi}.
\]

\item Let \(u:(A,\lambda) \to (A^{\prime},\lambda^{\prime})\) be a polarized isomorphism.
Then, the matrix \(\eta_{u,0}\) belongs to \(\Gamma_{0}\), so \(\eta=\eta_{u}\) belongs to \(\Gamma\).
Moreover, \(\nu(\eta)=\ell^{m-m^{\prime}}\), and
\[
\eta L_{\phi} = L_{\phi^{\prime}},\quad
\beta_{\phi^{\prime}}\circ u = \eta \circ \beta_{\phi},\quad
\eta L_{\phi,D} = L_{\phi^{\prime},u(D)}\quad
(D\subset A[\ell]).
\]

\item Keep the notation of (4).
Then, the map
\begin{align*}
\{\text{polarized isomorphisms}~(A,\lambda) \to (A',\lambda')\} &\to \{\eta\in \Gamma\mid \eta L_{\phi}=L_{\phi'}\},\\
u &\mapsto \eta_{u},
\end{align*}
is a bijection with inverse \(\rho(\eta_{0})\mapsto \phi'\eta_{0}\phi^{-1}\) for \(\eta_{0}\in \Gamma_{0}\).
For a polarized isomorphism \(u\) and subgroups \(D\subset A[\ell],D'\subset A'[\ell]\), we have \(u(D)=D'\) if and only if \(\eta_{u} L_{\phi,D} = L_{\phi',D'}\).
\end{enumerate}
\end{lemma}

By (4), for every subgroup \(D\subset A[\ell]\),
\[
\eta (L_{\phi},L_{\phi,D}) = (L_{\phi^{\prime}},L_{\phi^{\prime},u(D)}).
\]
The above says that the squares
\[
\begin{tikzcd}
E^{n} \dar[swap]{\eta_{u,0}}\rar{\phi} & A \dar{u} &
A[\ell] \dar[swap]{u} \rar{\beta_{\phi}} & \ell^{-1}L_{\phi}/L_{\phi}\dar{\eta}\\
E^{n} \rar[swap]{\phi'}& A'&
A'[\ell] \rar[swap]{\beta_{\phi'}} & \ell^{-1}L_{\phi'}/L_{\phi'}
\end{tikzcd}
\]
commute.

\begin{proof}
(1)
Apply Lemma \ref{lemma:lattice-kernel} for \(X=\gamma\), whose kernel is \(\ker\phi\), and whose associated form is the matrix \(I_{n}\).

(2)
The map \(\beta_{\phi}\) is an isomorphism \(A[\ell]\to \ell^{-1}L_{\phi}/L_{\phi}\), and \(L_{\phi,D}\) is the inverse image of \(\beta_{\phi}(D)\) in \(\ell^{-1}L_{\phi}\).
So \(D\mapsto L_{\phi,D}\) is a bijection and preserves intersections and inclusions.

Let \(D\subset A[\ell]\) be a subgroup, and let \(M=\rho(\gamma)L_{\phi,D}\).
Since \(\rho(\gamma)\) maps \(L_{\phi}\) onto \(\Lambda\), we have \(\Lambda \subset M \subset \ell^{-1}\Lambda\) and \(M/\Lambda = \Theta_{1}(\iota D)\).
The same holds for every subgroup of \(A[\ell]\) in place of \(D\), in particular, it applies to \(\rho(\gamma) L_{\phi,D^{\perp}}\).
Since \(\iota\) is a polarized isomorphism onto \((E^{n},\lambda_{0}h)\), it preserves Weil pairings, so \(\iota(D^{\perp})\) is the orthogonal of \(\iota(D)\) for \(e_{\lambda_{0}h,\ell}\).
By Lemma \ref{lemma:torsion-coordinates}, \(\Theta_{1}(\iota D^{\perp})=\ell^{-1}\rho(h)^{-1} M^{\#}/\Lambda\).
As \(\rho(\gamma) L_{\phi,D^{\perp}}\) and \(\ell^{-1}\rho(h)^{-1}M^{\#}\) both lie between \(\Lambda\) and \(\ell^{-1}\Lambda\) and have this image in \(\ell^{-1}\Lambda/\Lambda\), they are equal, that is,
\[
L_{\phi,D^{\perp}} = \ell^{-1} \rho(\gamma)^{-1}\rho(h)^{-1} M^{\#}.
\]
On the other hand, \(\gamma^{*}h\gamma=\ell^{m} I_{n}\), so \(\gamma^{*}=\ell^{m}\gamma^{-1}h^{-1}\), so by \eqref{eq:dual-transformed-lattice} for \(\gamma^{-1}\),
\[
L_{\phi,D}^{\#} = (\rho(\gamma)^{-1}M)^{\#}
=\rho(\gamma^{*})M^{\#}
=\ell^{m} \rho(\gamma)^{-1}\rho(h)^{-1}M^{\#} = \ell^{m+1} L_{\phi,D^{\perp}}.
\]
Hence, \(D=D^{\perp}\) if and only if \(L_{\phi,D}^{\#}=\ell^{m+1}L_{\phi,D}\), i.e., \(L_{\phi,D}\in \rmLat_{m+1}\).
As \(L_{\phi}\in \rmLat_{m}\) by (1), and \(L_{\phi} \subset L_{\phi,D}\subset \ell^{-1}L_{\phi}\), this says that \((L_{\phi},L_{\phi,D})\in \rmCh\).

(3)
The isogeny \(f\phi\) has multiplier \(\ell^{m+1}\).
Choose a coordinate \(\iota_{C}\) on \(C\) with form \(h_{C}\) and let \(F=\iota_{C} f \iota^{-1}\) be the matrix of \(f\).
Then, \(F\gamma\) is the matrix of \(f\phi\).
By Lemma \ref{lemma:multipliers}, \(F^{*}h_{C}F=\ell h\), so by Lemma \ref{lemma:lattice-kernel} for \(F\), \(\Lambda \subset \rho(F)^{-1}\Lambda \subset \ell^{-1}\Lambda\) and \(\rho(F)^{-1}\Lambda/\Lambda=\Theta_{1}(\ker F)=\Theta_{1}(\iota D)\).
Applying \(\rho(\gamma)^{-1}\), which maps \(\Lambda\) onto \(L_{\phi}\),
\[
L_{f\phi}/L_{\phi} = \rho(F\gamma)^{-1}\Lambda/\rho(\gamma)^{-1}\Lambda = \rho(\gamma)^{-1}\Theta_{1}(\iota D) = \beta_{\phi}(D),
\]
i.e., \(L_{f\phi}=L_{\phi,D}\).
This gives the first formula.
For the second, we apply the first formula with \(\phi\) replaced by \(f\phi\) and with \(f\) replaced by \(f^{\dagger}\), whose kernel is \(f(A[\ell])\) by Lemma \ref{lemma:isogeny-multiplier}:
\[
L_{f\phi,f(A[\ell])} = L_{f^{\dagger}f\phi} = L_{[\ell]_{A}\phi} = \rho(\ell\gamma)^{-1}\Lambda = \ell^{-1}L_{\phi}.
\]

(4)
We use prime symbols for \(\phi'\).
Let \(U=\iota'u\iota^{-1}\) be the matrix of \(u\).
Then, \(U\in \GL_{n}(\calO)\), \(U^{*}h'U=h\) by Lemma \ref{lemma:multipliers}, and \(\eta_{0}=\eta_{u,0}=\gamma^{\prime -1} U\gamma\).
As \(\gamma^{-1}=\ell^{-m}\gamma^{*}h\) and \(\gamma^{\prime-1}=\ell^{-m'}\gamma^{\prime\ast}h'\), the matrices \(\eta_{0}\) and \(\eta_{0}^{-1}\) have entries in \(\calO\otimes \Z[1/\ell]\), and \((\gamma^{\prime-1})^{*}\gamma^{\prime-1}=\ell^{-m'}h'\), so
\[
\eta_{0}^{*}\eta_{0} = \ell^{-m'} \gamma^{*}U^{*}h'U\gamma = \ell^{-m'}\gamma^{*} h\gamma = \ell^{m-m'}I_{n},
\]
and \(\eta_{0}\in \Gamma_{0}\), with \(\nu_{\bfG}(\eta_{0})=\ell^{m-m'}\).
Hence \(\eta=\rho(\eta_{0})\in\Gamma\) and \(\nu(\eta)=\ell^{m-m'}\).
Since \(\rho(U)\) stabilizes \(\Lambda\), we have \(\eta L_{\phi} = \rho(\gamma')^{-1}\rho(U)\rho(\gamma)\rho(\gamma)^{-1}\Lambda=L_{\phi'}\).
By Lemma \ref{lemma:torsion-coordinates}, for \(z\in A[\ell]\), we have
\begin{align*}
\beta_{\phi'}(uz)
&=\rho(\gamma')^{-1}\Theta_{1}(\iota'uz)
=\rho(\gamma')^{-1}\Theta_{1}(U\iota z)
=\rho(\gamma')^{-1}\rho(U)\Theta_{1}(\iota z)\\
&=\rho(\gamma')^{-1}\rho(U)\rho(\gamma)\rho(\gamma)^{-1}\Theta_{1}(\iota z)
=\eta \beta_{\phi}(z).
\end{align*}
By definition, \(L_{\phi,D}=\{x\in \ell^{-1}L_{\phi} \mid x+L_{\phi}\in \beta_{\phi}(D)\}\).
We just established that \(\eta(\beta_{\phi}(D))=\beta_{\phi'}(u(D))\), so for every \(x\in \ell^{-1}L_{\phi}\),
\[
x\in L_{\phi,D} \Leftrightarrow
x+L_{\phi}\in \beta_{\phi}(D) \Leftrightarrow
\eta x+L_{\phi'}\in \beta_{\phi'}(u(D)) \Leftrightarrow
\eta x\in L_{\phi',u(D)}.
\]
Since \(\eta\) maps \(\ell^{-1}L_{\phi}\) bijectively onto \(\ell^{-1}L_{\phi'}\), this proves that \(\eta L_{\phi,D}=L_{\phi',u(D)}\).

(5)
Keep the notation of (4).
Then, \(\eta_{u,0}=\gamma^{\prime-1}U_{u}\gamma\) for the matrix \(U_{u}=\iota' u \iota^{-1}\) of \(u\), and \(\eta_{u}\in \Gamma\), \(\eta_{u} L_{\phi}=L_{\phi'}\) by (4).
Sicne \(\rho\) is injective, this implies that \(u\mapsto \eta_{u}\) is injective, and \(\eta_{u,0}\) determines \(U_{u}=\gamma'\eta_{u,0}\gamma^{-1}\) so it determines \(u\).
Conversely, let \(\eta=\rho(\eta_{0})\) with \(\eta_{0}\in \Gamma_{0}\) such that \(\eta L_{\phi}=L_{\phi'}\).
To find \(u\) such that \(\eta_{u}=\eta\), we must put \(U=\gamma'\eta_{0}\gamma^{-1}\).
We need to show that \(U\) is integral and compatible with the polarizations.
Note that \(U^{\pm 1}\) has entries in \(\calO\otimes \Z[1/\ell]\), since \(U=\gamma'\eta_{0}\gamma^{-1}\) and \(U^{-1}=\gamma \eta_{0}^{-1}\gamma^{\prime-1}\).
To establish that the entries are in fact in \(\calO\), we observe that
\[
\rho(U)\Lambda = \rho(\gamma') \rho(\eta_{0})\rho(\gamma)^{-1}\Lambda
= \rho(\gamma') \eta L_{\phi}
= \rho(\gamma') L_{\phi'}
= \rho(\gamma') \rho(\gamma')^{-1}\Lambda=\Lambda.
\]
So both \(\rho(U)\) and \(\rho(U^{-1})\) stabilize \(\Lambda\).
By Lemma \ref{lemma:unramified}, they have entries in \(\calO\).
Taking duals in \(\eta L_{\phi}=L_{\phi'}\), we have from \eqref{eq:transform-duality} \((gL)^{\#}=\nu(g)^{-1}gL^{\#}\).
By (1), \(L_{\phi}^{\#}=\ell^{m}L_{\phi}\) and \(L_{\phi'}^{\#}=\ell^{m'}L_{\phi'}\).
Thus,
\[
\ell^{m'}L_{\phi'} = L_{\phi'}^{\#} = (\eta L_{\phi})^{\#} = \nu(\eta)^{-1} \eta L_{\phi}^{\#} = \nu(\eta)^{-1} \ell^{m} \eta L_{\phi} = \nu(\eta)^{-1} \ell^{m} L_{\phi'}.
\]
By Lemma \ref{lemma:strong-approximation}, \(\nu(\eta)=\ell^{r}\) for some integer \(r\), so \(\ell^{m'}L_{\phi'}=\ell^{m-r}L_{\phi'}\).
Thus, \(m'=m-r\) and \(\nu(\eta)=\ell^{m-m'}\).
Hence,
\[
U^{*}h'U = (\gamma^{-1})^{*}\eta_{0}^{*}(\gamma^{\prime*}h'\gamma')\eta_{0}\gamma^{-1}
= \ell^{m'}\ell^{m-m'}(\gamma^{-1})^{*}\gamma^{-1}=h.
\]
Thus, \(u=\iota^{\prime-1}U\iota = \phi'\eta_{0}\phi^{-1}\) is a polarized isomorphism by Lemma \ref{lemma:multipliers} with \(\eta_{u}=\eta\).
This proves surjectivity and the inverse formula.
Finally, we know that \(\eta_{u} L_{\phi,D}=L_{\phi',u(D)}\) by (4).
Thus,
\[
\eta_{u} L_{\phi,D}=L_{\phi',D'} \;\Leftrightarrow\;
L_{\phi',u(D)}=L_{\phi',D'} \;\Leftrightarrow\;
u(D)=D',
\]
since the correspondence \(D'\mapsto L_{\phi',D'}\) is bijective by (2).
\end{proof}

\subsection{The vertices of the graph}

Let \(\phi\) be an \(\ell\)-power isogeny to \((A,\lambda)\).
For a subgroup \(D\subset A[\ell]\), the pair \((L_{\phi},L_{\phi,D})\) satisfies \(L_{\phi}\subset L_{\phi,D}\subset \ell^{-1}L_{\phi}\), and by Lemma \ref{lemma:lattice-isogeny}, it is in \(\rmCh\) if and only if \(D\) is Lagrangian.
For a Lagrangian subgroup \(D\subset A[\ell]\), we write
\[
L_{\bullet}(\phi,D) = (L_{\phi},L_{\phi,D})\in \rmCh.
\]
Let \(\bfT=(A,\lambda,H)\)  be a triple.
By Lemma \ref{lemma:lattice-isogeny}, \(L_{\bullet}(\phi,H)=(L_{\phi},L_{\phi,H})\in \rmCh\).
By Proposition \ref{proposition:lattices-chains-to-orbits}, there exists \(g\in G\), unique up to right multiplication by \(P\), such that
\begin{equation}
\label{eq:triple-choice}
g\Lambda_{\bullet} = L_{\bullet}(\phi,H)=(L_{\phi}, L_{\phi,H}),
\end{equation}
that is,
\begin{equation}
\tag{\ref{eq:triple-choice}\(^{\prime}\)}
\label{eq:lattice-pair-choice}
g\Lambda = L_{\phi},\quad
ga^{-1}\Lambda = L_{\phi,H}.
\end{equation}
We call the pair \(L_{\bullet}(\phi,H)\) the \emph{pair of lattices} of \(\bfT\) for \(\phi\), and we call \((\phi,g)\) a \emph{choice} for \(\bfT\).
Note that the matrix \(\gamma\) of \(\phi\) relates two separate hermitian forms in general, whereas \(g\) is a similitude of the fixed form \(J\).
The two matrices, viewed via \(\rho\) as two matrices of size \(2n\) over \(\Q_{\ell}\), are related by \(\rho(\gamma)^{-1}\Lambda=g\Lambda\).

Define the maps
\begin{alignat*}{2}
\pi:\scrX_{n}(p,\ell) &\to \rmSS_{n}(p),&\quad 
[(A,\lambda,H)]&\mapsto [(A,\lambda)],\\
\pr:\Gamma \bs G/P &\to \Gamma \bs G/K,&\quad
\Gamma g P &\mapsto \Gamma gK.
\end{alignat*}
A vertex \(x\), or a triple representing it, lies \emph{over} the class \(\pi(x)\).

\subsubsection*{The data attached to an element of \(G\)}

Let \(g\in G\).
Since \(g\Lambda\) is a lttice, there is \(r\geq 0\) such that the pair \(\ell^{-r}g\Lambda_{\bullet}=(L,L')\in\rmCh\) satisfies \(\Lambda \subset L\).
Let \(m\) be the integer with \(L\in \rmLat_{m}\).
Thus,
\[
\Lambda \subset L \subset L' \subset \ell^{-1}L,\quad
L\in \rmLat_{m},\;
L'\in \rmLat_{m+1}.
\]
The inclusions \(L\subset L'\subset \ell^{-1}L\) and \(L'\in \rmLat_{m+1}\) hold because \((L,L')\in \rmCh\) and \(G\) acts on \(\rmCh\).
From \(\Lambda\subset L\), we get
\[
\ell^{m} L = L^{\#} \subset \Lambda^{\#} = \Lambda \subset L,
\]
so \(m\geq 0\), \(L\subset \ell^{-m}\Lambda\) and \(L'\subset \ell^{-1}L\subset \ell^{-(m+1)}\Lambda\).
We put
\begin{align*}
D
& = \Theta_{m}^{-1}(L/\Lambda) \subset E^{n}[\ell^{m}]\quad (D = 0~\text{if}~m = 0),\\
D'
& = \Theta_{m+1}^{-1}(L'/\Lambda) \subset E^{n}[\ell^{m+1}].
\end{align*}

We can now construct the vertex set of our isogeny graph.

\begin{thm}
\label{theorem:vertices}
\begin{enumerate}[auto]
\item \emph{Vertex maps.}
Given a choice \((\phi,g)\) for a triple \(\bfT=(A,\lambda,H)\), the double cosets \(\Gamma gP\) and \(\Gamma gK\) depend only on the classes \([\bfT]\) and \([(A,\lambda)]\).
The maps
\begin{alignat*}{2}
\Phi_{P}:\scrX_{n}(p,\ell) &\to \Gamma \bs G/P,&\qquad
\Phi_{K}:\rmSS_{n}(p) &\to \Gamma \bs G/K,\\
[\bfT]& \mapsto \Gamma gP,&\qquad
[(A,\lambda)]& \mapsto \Gamma gK,
\end{alignat*}
are bijections of finite sets making the diagram
\[
\begin{tikzcd}
\scrX_{n}(p,\ell) \dar[swap]{\pi} \rar{\Phi_{P}} & \Gamma \bs G/P\dar{\pr}\\
\rmSS_{n}(p) \rar[swap]{\Phi_{K}} & \Gamma \bs G/K
\end{tikzcd}
\]
commute.

\item \emph{Isomorphisms.}
Let \(\bfT=(A,\lambda,H)\) and \(\bfT^{\prime}=(A^{\prime},\lambda^{\prime},H^{\prime})\) be triples, with choices \((\phi,g)\) and \((\phi^{\prime},g^{\prime})\) respectively.
Then, the bijection \(u\mapsto \eta_{u}\) of Lemma \ref{lemma:lattice-isogeny} restricts to a bijection
\begin{align*}
\{\text{isomorphisms of triples}~\bfT \to \bfT'\} & \to \{\eta\in\Gamma \mid \eta L_{\bullet}(\phi,H)=L_{\bullet}(\phi',H')\},\\
u&\mapsto \eta_{u}
\end{align*}
with inverse \(\eta\mapsto \phi^{\prime} \circ \rho^{-1}(\eta)\circ \phi^{-1}\).
The same formula gives a bijection from the set of polarized isomorphisms \((A,\lambda) \to (A^{\prime},\lambda^{\prime})\) onto the set of \(\eta\in \Gamma\) such that \(\eta L_{\phi} = L_{\phi^{\prime}}\).
If \(u:\bfT \to \bfT^{\prime}\) is an isomorphism of triples with image \(\eta\), then \(g^{\prime}\in \eta_{u} g P\).

\item \emph{Inverse.}
Let \(g\in G\), with \(r\), \((L,L')=\ell^{-r}g\Lambda_{\bullet}\), \(m\), \(D\), \(D'\) as above.
\begin{enumerate}[autoalpha]
\item The subgroup \(D\) is Lagrangian in \(E^{n}[\ell^{m}]\), so \((E^{n}/D,\lambda_{D})\) is principally polarized and superspecial, and \(q_{D}:(E^{n},\lambda_{0}) \to (E^{n}/D,\lambda_{D})\) is an \(\ell\)-power isogeny of multiplier \(\ell^{m}\) with \(L_{q_{D}}=L\).
\item \(D\subset D'\) and \(H=q_{D}(D')\) is the unique level on \((E^{n}/D,\lambda_{D})\) with \(L_{q_{D},H}=L'\).
\item \((L,L')=L_{\bullet}(q_{D},q_{D}(D'))\), so \((q_{D},\ell^{-r}g)\) is  a choice for the triple \((E^{n}/D,\lambda_{D},q_{D}(D'))\), and
\[
\Phi_{P}^{-1}(\Gamma gP) = [(E^{n}/D,\lambda_{D},q_{D}(D'))],\quad
\Phi_{K}^{-1}(\Gamma gK) = [(E^{n}/D,\lambda_{D})].
\]
\end{enumerate}
\end{enumerate}
\end{thm}

\begin{proof}
We prove (1) and (2) together, apart from surjectivity in (1).
Let \((\phi,g)\) and \((\phi',g')\) be choices for the triples \(\bfT\) and \(\bfT'\).
By Lemma \ref{lemma:lattice-isogeny} for \(D=H\) and \(D'=H'\), a polarized isomorphism \(u:(A,\lambda) \to (A',\lambda')\) satisfies \(u(H)=H'\) if and only if \(\eta_{u} L_{\phi,H} = L_{\phi',H'}\).
So \(u\mapsto \eta_{u}\) restricts to a bijection from the set of isomorphisms of triples \(\bfT \to \bfT'\) onto the set of \(\eta\in\Gamma\) with \(\eta L_{\bullet}(\phi,H)=L_{\bullet}(\phi',H')\).
By \eqref{eq:triple-choice}, these pairs of lattices are \(g\Lambda_{\bullet}\) and \(g'\Lambda_{\bullet}\), and \(gP\mapsto g\Lambda_{\bullet}\) is a bijection \(G/P\to \rmCh\) (Proposition \ref{proposition:lattices-chains-to-orbits}), so the condition on \(\eta\) says that \(\eta gP= g'P\).
This proves (2) and shows that \(\bfT\) and \(\bfT'\) are isomorphic if and only if \(\Gamma gP=\Gamma g'P\).
For \(\bfT'=\bfT\), the double coset \(\Gamma gP\) does not depend on the choice;
in general \(\Phi_{P}\) is well defined and injective.
Similarly, by Lemma \ref{lemma:lattice-isogeny} and the bijection \(gK\mapsto g\Lambda\) from \(G/K\) onto \(\rmLat\) (Proposition \ref{proposition:lattices-chains-to-orbits}), there is a polarized isomorphism \((A,\lambda) \to (A',\lambda')\) if and only if \(\Gamma gK=\Gamma g'K\), so \(\Phi_{K}\) is well defined and injective.
The square commutes by construction.

We now prove (3) and surjectivity in (1).
The scalar matrix \(\ell^{-r}I_{2n}\) is in \(\Gamma\) by Proposition \ref{proposition:lattices-chains-to-orbits}, to \(\Gamma \ell^{-r}gP=\Gamma gP\).

(a)
If \(m=0\), then \(L=\Lambda\), \(D=0\), we we may take \(q_{D}=\rmop{id}_{E^{n}}\).
In particular, \(L_{q_{D}}=\Lambda=L\).
Let \(m\geq 1\), with \(D\subset E^{n}[\ell^{m}]\).
As \(\Theta_{m}(D)=L/\Lambda\) and \(L^{\#}=\ell^{m}L\), by Lemma \ref{lemma:torsion-coordinates} with \(h=I_{n}\), we have
\[
\Theta_{m}(D^{\perp}) = \ell^{-m}L^{\#}/\Lambda = L/\Lambda = \Theta_{m}(D),
\]
so \(D^{\perp}=D\), hence the subgroup \(D\) is Lagrangian.
Thus we can apply Proposition \ref{proposition:quotient-lagrangian}, and conclude that \((E^{n}/D,\lambda_{D})\) is principally polarized and superspecial, and \(q_{D}\) is an \(\ell\)-power isogeny to it, of multiplier \(\ell^{m}\).
By Lemma \ref{lemma:lattice-isogeny} applied to \(q_{D}\), \(L_{q_{D}}/\Lambda = \Theta_{m}(D)=L/\Lambda\), so \(L_{q_{D}}=L\).

(b)
By Lemma \ref{lemma:lattice-isogeny}, there is a unique level \(H\subset (E^{n}/D)[\ell]\) on \((E^{n}/D,\lambda_{D})\) with \(L_{q_{D},H}=L'\).
We show \(D\subset D'\) and \(H=q_{D}(D')\).
Since \(H=\ker(q_{H})\) and \(q_{H}\) has multiplier \(\ell\), by Lemma \ref{lemma:lattice-isogeny}, \(L_{q_{H}q_{D}} = L_{q_{D},H}=L'\), and \(q_{H}q_{D}\) has multiplier \(\ell^{m+1}\).
By Lemma \ref{lemma:lattice-isogeny} for \(q_{H}q_{D}\),
\[
q_{D}^{-1}(H) = \ker(q_{H}q_{D})=\Theta_{m+1}^{-1}(L_{q_{H}q_{D}}/\Lambda)
=\Theta_{m+1}^{-1}(L'/\Lambda)=D'.
\]
Hence, \(D=\ker q_{D}\subset \ker(q_{H}q_{D})=D'\) and \(H=q_{D}(D')\).

(c)
We started with the pair \((L,L')=\ell^{-r}g\Lambda_{\bullet}\).
From (a), we have a principally polarized abelian variety \((E^{n}/D,\lambda_{D})\) and an \(\ell\)-power isogeny \(q_{D}:E^{n} \to E^{n}/D\) such that \(L_{q_{D}}=L\).
From (b), we have a Lagrangian subgroup \(H=q_{D}(D')\) such that \(L_{q_{D},H}=L'\).
Thus, we have
\[
L_{\bullet}(q_{D},q_{D}(D')) = (L_{q_{D}},L_{q_{D},q_{D}(D')})=(L,L')=(\ell^{-r}g)\Lambda_{\bullet}.
\]
So we have the pair of lattices of the triple \((E^{n}/D,\lambda_{D},q_{D}(D'))\) for the \(\ell\)-power isogeny \(q_{D}\), and the above implies that \((q_{D},\ell^{-r}g)\) is a choice for this triple.
By definition of \(\Phi_{P}\), we have
\[
\Phi_{P}\bigl([(E^{n}/D,\lambda_{D},q_{D}(D'))]\bigr) = \Gamma (\ell^{-r}g)P=\Gamma gP.
\]
This proves the formula for \(\Phi_{P}^{-1}(\Gamma gP)\), and forgetting the level gives the corresponding statement for \(\Phi_{K}\) because of the commutativity of the square in (1).
Since \(g\in G\) was arbitrary, this proves surjectivity of (1) as well.
\end{proof}

For the subgroup \(K\), the bijection \(\Phi_{K}\) is studied in \cite{JordanZaytman2026,AikawaTanakaYamauchi2024,CorteRealSantosKirTaibiWesolowski2026}.

\section{The parahoric Hecke correspondence}
\label{section:5}

Let \(\bfT=(A,\lambda,H)\) be a triple representing a vertex \(x\), with a choice \((\phi,g)\) as in \eqref{eq:triple-choice}, and write \((L,L')=L_{\bullet}(\phi,H)=g\Lambda_{\bullet}\), i.e., \(L=L_{\phi}\) and \(L'=L_{\phi,H}\).
Then, \(\Phi_{P}(x)=\Gamma gP\) by Theorem \ref{theorem:vertices}.

\subsubsection*{What we know and what is left to establish}

The edges leaving \(x\) are defined:
there is one for each admissible kernel \(D\in \scrC(\bfT)\), with target vertex \(y_{D}=[\bfT/D]\) (Definition \ref{definition:kernel-graph}).
What is not yet known and that we need to determine is the corresponding double coset \(\Phi_{P}(y_{D})\).
By Theorem \ref{theorem:vertices}, \(\Phi_{P}(y_{D})\) is a double coset \(\Gamma g_{D}P\) for a choice \((\psi_{D},g_{D})\) for the triple \(\bfT/D\), a triple for which no choice has yet been made.
In this section, we explicitly make this choice directly from \((\phi,g)\) and \(D\), and show how to express \(\Phi_{P}(y_{D})\) directly through \(g\).
We do this as follows.
We take \(\psi_{D}=q_{D}\phi\) for the \(\ell\)-power isogeny, and compute the pair of lattices of the target \(\bfT/D\) for \(\psi_{D}\), this is \eqref{eq:edge-target-chain}, and determine the set of pairs obtained when \(D\) runs through \(\scrC(\bfT)\), which depends only on the pair \(g\Lambda_{\bullet}\).
Finally, we show that this set consists of the pairs \(\ell^{-1}gr\Lambda_{\bullet}\), where \(rP\) runs through the cosets contained in the double coset \(PaP\), showing that \(g_{D}=\ell^{-1}gr\).
In order to do this, we decompose the double coset \(PaP\) into cosets of the form \(M_{S}P\) indexed by symmetric matrices \(S\) over \(\kappa\), and compute the corresponding lattice pairs \(M_{S}\Lambda_{\bullet}\), and we show explicitly that the pair of lattices of the target \(\bfT/D\) is \(\ell^{-1}gM_{S}\Lambda_{\bullet}\), for the matrix \(S\) attached to \(D\), so that \(g_{D}=\ell^{-1}gM_{S}\).
This will be done in Theorem \ref{theorem:edges}.

\subsubsection*{From an edge to a pair of lattices.}

The target of an edge is already defined on the side of abelian varieties, so we can compute the corresponding pair of lattices.
Let \(D\in \scrC(\bfT)\).
By Definition \ref{definition:levels}, the corresponding edge with kernel \(D\) is the quotient isogeny \(q_{D}:(A,\lambda) \to (A/D,\lambda_{D})\), and its target is the triple \(\bfT/D=(A/D,\lambda_{D},H_{1})\), where \(H_{1}=q_{D}(H)\).
To attach a pair of lattices to the target triple \(\bfT/D\), we need a choice for that triple.
The natural choice for the \(\ell\)-power isogeny to \((A/D,\lambda_{D})\) is to take the isogeny \(\phi\) of the choice for \(\bfT\) followed by the quotient map:
\[
\psi_{D}=q_{D}\phi: (E^{n},\lambda_{0}) \xto{\phi} (A,\lambda) \xto{q_{D}} (A/D,\lambda_{D}).
\]
By Lemma \ref{lemma:quotient-triple}, \(H_{1}=q_{D}(H)=q_{D}(A[\ell])\).
By Lemma \ref{lemma:lattice-isogeny}, this is an \(\ell\)-power isogeny of multiplier \(\ell^{m+1}\) if \(\phi\) has multiplier \(\ell^{m}\).
So \(\psi_{D}\) is the \(\ell\)-power isogeny of a choice for \(\bfT/D\), and the pair of lattices of \(\bfT/D\) for \(\psi_{D}\) is, by definition,
\[
L_{\bullet}(\psi_{D},H_{1})=(L_{\psi_{D}},L_{\psi_{D},H_{1}}),
\]
since \(H_{1}\) is Lagrangian.
We can identify them precisely.
\begin{enumerate}[auto]
\item The first entry records the passage through \(q_{D}\).
Since \(D=\ker q_{D}\), by Lemma \ref{lemma:lattice-isogeny},
\[
L_{\psi_{D}}=L_{q_{D}\phi}=L_{\phi,\ker q_{D}}=L_{\phi,D}.
\]
\item The second entry records the new level.
Since \(A[\ell]=H\oplus D\) and \(D=\ker q_{D}\), we have \(H_{1}=q_{D}(H)=q_{D}(A[\ell])\).
By Lemma \ref{lemma:quotient-triple},
\[
L_{\psi_{D},H_{1}}=L_{\psi_{D},q_{D}(H)}=L_{\psi_{D},q_{D}(A[\ell])}=\ell^{-1}L_{\phi}.
\]
\end{enumerate}
Thus,
\begin{equation}
\label{eq:edge-target-chain}
L_{\bullet}(\psi_{D},H_{1})=(L_{\psi_{D}},L_{\psi_{D},H_{1}})=(L_{\phi,D},\ell^{-1}L_{\phi}).
\end{equation}
Thus, the edge given by \(D\) produces the lattice chain transition
\[
(L_{\phi},L_{\phi,H})=L_{\bullet}(\phi,H) \mapsto (L_{\phi,D},\ell^{-1}L_{\phi})=L_{\bullet}(\psi_{D},q_{D}(H)).
\]
The lattices track the following surfaces:
\[
\begin{tikzcd}[row sep=0em]
E^{n} \rar{\phi} & A \rar{q_{D}} & A/D \rar{q_{H_{1}}} & (A/D)/H_{1}\\
\Lambda \rar[symbol={\subset}] & L=L_{\phi} \rar[symbol={\subset}] & L_{\phi,D} \rar[symbol={\subset}] & \ell^{-1}L=\ell^{-1}L_{\phi}
\end{tikzcd}
\]
Observe that the second entry of the target pair \eqref{eq:edge-target-chain} depends neither on \(D\) nor on \(H\).
By Theorem \ref{theorem:vertices}, \(\Phi_{P}(y_{D})=\Gamma g_{D} P\) for every \(g_{D}\in G\) with \(g_{D}\Lambda_{\bullet}=L_{\bullet}(\psi_{D},H_{1})=(L_{\phi,D},\ell^{-1}L)\).
It remains to find such an element \(g_{D}\).

\subsection{The double coset \(PaP\)}

For \(X\in \rmop{M}_{n}(\Q_{\ell})\) and \(S\in \rmSym_{n}(\kappa)\), let \(S^{\circ}\in \rmSym_{n}(\Z_{\ell})\) be a lift of \(S\) (since \(S\) is symmetric, a symmetric lift can be chosen), and put
\[
\bfu(X) = \m{I_{n} & X \\ 0 & I_{n}},\quad
M_{S} = \bfu(S^{\circ})a = \m{\ell I_{n} & S^{\circ} \\ 0 & I_{n}}.
\]
We have \(\bfu(X)^{T} J \bfu(X)=J\) if and only if \(X\) is symmetric.
In that case, \(\bfu(X)\) is symplectic with multiplier \(1\), so for \(X\) symmetric, we have \(\bfu(X)\in \bfSp_{2n}(\Z_{\ell})\subset K\).
The lower left block of \(\bfu(X)\) is \(0\), in particular it is \(0\) mod \(\ell\), and \(P\) is the set of elements of \(K\) with this property, hence \(\bfu(X)\in P\).
Thus, \(\bfu(S^{\circ})\in P\), and \(M_{S} \in Pa\subset PaP\).
By Lemma \ref{lemma:basic-Lagrangian}, the Lagrangian complements of \(U_{0}=\kappa^{n}\oplus 0\) in \(\kappa^{2n}=\Lambda / \ell\Lambda\) are the subspaces \(D_{S}\), each one for exactly one matrix \(S\in \rmSym_{n}(\kappa)\).

We write \(D_{0}=0\oplus \kappa^{n}\) for the subspace \(D_{S}\) with \(S=0\).

We now want to decompose \(PaP\) into cosets \(gP\).

Recall that \(P\) is the set of \(u\in K\) such that the lower left block is zero mod \(\ell\), that is, for \(u=\tm{A & B \\ C & D}\in \rmop{M}_{2n}(\Q_{\ell})\), we have \(P=\{u\in K\mid C\in \ell \rmop{M}_{n}(\Z_{\ell})\}\).
For \(u\) of this block form,
\begin{equation}
\label{eq:block-conjugate-form}
a^{-1}ua= \m{ A & \ell^{-1}B \\ \ell C & D}.
\end{equation}

\begin{lemma}[Decomposition of \(PaP\)]
\label{lemma:decomposition-PaP}
\begin{enumerate}[auto]

\item The map
\[
P/(P\cap aPa^{-1}) \stosim PaP/P,\quad
u(P\cap aPa^{-1}) \mapsto uaP,
\]
is a bijection, and
\[
P\cap aPa^{-1} =\{u\in P \mid \bar{u}D_{0}=D_{0}\}.
\]
\item The elements \(\bfu(S^{\circ})\), \(S\in \rmSym_{n}(\kappa)\), form a complete set of representatives of \(P/(P\cap aPa^{-1})\).
Thus,
\[
PaP = \coprod_{S\in \rmSym_{n}(\kappa)} M_{S}P,
\]
the coset \(M_{S}P\) does not depend on the lift \(S^{\circ}\), and \(|PaP/P|=d\).
Moreover, \(M_{S}\Lambda_{\bullet}=(D_{S}^{\circ},\Lambda)\).
\end{enumerate}
\end{lemma}

For \(u=\tm{A & B \\ C & D}\in P\), the above description of \(P\cap aPa^{-1}\) may be restated explicitly as \(P\cap aPa^{-1}= \{u\in P \mid B\in \ell \rmop{M}_{n}(\Z_{\ell})\}\).

\begin{proof}
(1)
Put \(H_{a}=P\cap(aPa^{-1})\).
Since \(PaP=\bigcup_{u\in P} uaP\), the map \(u\mapsto uaP\) from \(P\) to \(PaP/P\) (the left cosets in \(PaP\)) is surjective.
We have \(uaP=u'aP\) if and only if \(a^{-1}u^{-1}u^{\prime}aP=P\), that is, if and only if \(a^{-1}u^{-1}u^{\prime}a\in P\), i.e., \(u^{-1}u^{\prime}\in aPa^{-1}=H_{a}\).
Thus, we have a bijection \(P/H_{a}\to PaP\), \(uH_{a} \mapsto uaP\).

For \(g\in G\), \(g\Lambda_{\bullet}=(g\Lambda,ga^{-1}\Lambda)\).
Since \(P=\Stab_{G}(\Lambda_{\bullet})\), we have \(aPa^{-1}=\Stab_{G}(a\Lambda_{\bullet})\), so \(H_{a}=P\cap (aPa^{-1})\) is the stabilizer of \(a\Lambda\) in in \(P\).
Now, \(a\Lambda = \ell \Lambda[e]\oplus \Lambda[f]=D_{0}^{\circ}\), and an element \(u\in K\) maps \(W^{\circ}\) onto \(\bar{u}W)^{\circ}\) for every subspace \(W\subset \kappa^{2n}\) since \(u\Lambda=\Lambda\).
So \(P\cap aPa^{-1}=\{u\in P \mid \bar{u}D_{0}=D_{0}\}\).

(2)
Let \(u\in P\).
Since \(u\in K=\bfGSp_{2n}(\Z_{\ell})\), we have \(u^{T}Ju=\nu(u)J\) with \(\nu(u)\in \Z_{\ell}^{\times}\).
By Proposition \ref{proposition:lattices-chains-to-orbits}, \(\bar{u}U_{0}=U_{0}\), so \(\bar{u}\) maps a Lagrangian complement to \(U_{0}\) to another one.
By Lemma \ref{lemma:basic-Lagrangian}, the Lagrangian complements are the \(D_{S}\), \(S\in \rmSym_{n}(\kappa)\), so \(\bar{u}\) permutes them.
By (1), for \(u,u'\in P\), we have \(\bar{u}D_{0}=\bar{u}'D_{0}\) if and only if \(u^{-1}u'\) stabilizes \(D_{0}\), i.e., \(u^{-1}u'\in P\cap aPa^{-1}\).
It follows that the map
\[
P/H_{a} \to \{D_{S}\mid S\in \rmSym_{n}(\kappa)\},\quad
uH_{a} \mapsto \bar{u} D_{0},
\]
is well-defined and injective.
For \(S\in \rmSym_{n}(\kappa)\) and \(y\in \Z_{\ell}^{n}\), we have \(\bfu(S^{\circ})(0,y)=(S^{\circ}y,y)\);
so if we denote reduction mod \(\ell\) by a bar, \(\bar{\bfu(S^{\circ})}D_{0}=D_{S}\).
This immediately shows that the map is bijective, that the elements \(\bfu(S^{\circ})\) form a set of coset representatives of \(P/H_{a}\), that the coset \(\bfu(S^{\circ})H_{a}\) depends only on \(S\), since it maps to \(\bfu(S)D_{0}\) under the above bijection;
there are precisely \(d=|\rmSym_{n}(\kappa)|\) cosets.
Combined with the bijection of (1), \(P/H_{a} \stosim PaP/P\), these coset representatives give the complete decomposition of \(PaP\) into the \(d\) cosets \(\bfu(S^{\circ})aP=M_{S}P\).

For \(z=(x,y)\in \Lambda\), with \(x,y\in \Z_{\ell}^{n}\), we have \(M_{S}z=(\ell x+S^{\circ}y,y)\), whose reduction mod \(\ell\) is \((Sy,y)\), so \(M_{S}\Lambda=D_{S}^{\circ}\), thus, \(\bfu(S)a\Lambda=D_{S}^{\circ}\).
Therefore,
\[
M_{S}\Lambda_{\bullet}
=\bfu(S^{\circ})(a\Lambda,\Lambda)
=(\bfu(S^{\circ})D_{0}^{\circ},\Lambda)
=(D_{S}^{\circ},\Lambda).\qedhere
\]
\end{proof}

\subsection{Hecke graphs and torsion coordinates at a vertex}

We now define the Hecke operator and the Hecke graph.

\begin{defn}
\label{definition:Hecke}
Let \(c\in G\).
We define the \emph{Hecke operator} of \(PcP\) acting on functions on \(\Gamma \bs G/P\) as the operator \(T_{PcP}\) with the following action:
\[
(T_{PcP}f)(\Gamma gP) = \sum_{rP\in PcP/P} f(\Gamma grP),
\]
and we define the \emph{Hecke graph} of \(PcP\) as the directed multigraph on the set of vertices \(\Gamma \bs G/P\), with one edge from \(\Gamma gP\) to \(\Gamma grP\) for each coset \(rP\in PcP/P\).
\end{defn}

This is well defined and independent of the representative \(g\):
if \(g'=\eta gv\) with \(\eta\in \Gamma\), \(v\in P\), then \(rP\mapsto v^{-1}rP\) is a permutation of \(PcP/P\) and \(\Gamma g'v^{-1}rP=\Gamma grP\).
At each vertex, the Hecke graph has \(d\) outgoing edges.

Let \(D\in \scrC(\bfT)\) be an admissible kernel.
By \eqref{eq:edge-target-chain}, the pair of lattices of \(\bfT/D\) for \(\psi_{D}\) is \((L_{\phi,D},\ell^{-1}L)\), with \(L=g\Lambda\), and by Lemma \ref{lemma:decomposition-PaP},
\[
\ell^{-1}gM_{S}\Lambda_{\bullet}=(\ell^{-1}gD_{S}^{\circ},\ell^{-1}L),
\]
for \(S\in \rmSym_{n}(\kappa)\).
We now compare the two pairs by transporting \(A[\ell]\) to \(\kappa^{2n}=\Lambda /\ell \Lambda\), where the subspaces \(D_{S}\) lie, by means of \(\beta_{\phi}\) and \(g^{-1}\).

\begin{defn}
\label{definition:torsion-isomorphism}
For a triple \(\bfT=(A,\lambda,H)\) and a choice \((\phi,g)\) for \(\bfT\), let \(L=L_{\phi}=g\Lambda\).
Let \(\sigma:A[\ell] \stosim \Lambda/\ell \Lambda=\kappa^{2n}\) be the composite isomorphism
\[
\sigma:A[\ell] \xto{\beta_{\phi}} \ell^{-1}L/L \xto{\times \ell} L/\ell L \xto{g^{-1}} \Lambda/\ell\Lambda = \kappa^{2n}.
\]
The last arrow is induced by \(g^{-1}:L \to \Lambda\).
Thus, \(\sigma=g^{-1} \circ (\ell \beta_{\phi})\), and \(\sigma(D) = g^{-1}W_{D}\) for every subgroup \(D\subset A[\ell]\) (see Definition \ref{definition:lattice-ell-power}).
\end{defn}

Here are the basic properties of \(\sigma\).

\begin{lemma}
\label{lemma:sigma-properties}
Keep the above notation.
\begin{enumerate}[auto]
\item \(L_{\phi,D} = \ell^{-1}g\sigma(D)^{\circ}\) for every subgroup \(D\subset A[\ell]\), and \(\sigma(H)=U_{0}\).
\item The map
\[
\scrL(A,\lambda)\to \rmLag(\kappa^{2n},\bar{b}_{0}),\quad
D \mapsto \sigma(D),
\]
is a bijection, and it maps \(\scrC(\bfT)\) onto \(\{D_{S}\mid S\in \rmSym_{n}(\kappa)\}\).
\end{enumerate}
\end{lemma}

\begin{proof}
Recall that \(L_{\phi,D}=\ell^{-1}W_{D}^{\circ}\).
We have \(W_{D}=g\, \sigma(D)\), and \(g\) maps the inverse image \(\sigma(D)^{\circ}\subset \Lambda\) onto the inverse image \(W_{D}^{\circ}\subset L\), so \(g\sigma(D)^{\circ}=W_{D}^{\circ}\), whence \(L_{\phi,D} = \ell^{-1}W_{D}^{\circ} = \ell^{-1}g\sigma(D)^{\circ}\).
Thus, for \(D=H\), we have \(L_{\phi,H}=\ell^{-1}g\sigma(H)^{\circ}\).
But also, by \eqref{eq:lattice-pair-choice}, \(L_{\phi,H}=ga^{-1}\Lambda=\ell^{-1}gU_{0}^{\circ}\), where we use the fact that \(\ell a^{-1}\Lambda= U_{0}^{\circ}\) (see the paragraph after Definition \ref{definition:lattice-chains-parahoric-subgroups}).
Thus, \(\sigma(H)=U_{0}\).

(2)
By Lemma \ref{lemma:lattice-isogeny}, \(D\) is Lagrangian if and only if \((L_{\phi},L_{\phi,D})\in\rmCh\), if and only if \(g^{-1}(L_{\phi},L_{\phi,D})=(\Lambda,\ell^{-1}\sigma(D)^{\circ})\in\rmCh\) by (1).
By Proposition \ref{proposition:lattices-chains-to-orbits}, this holds if and only if \(\sigma(D)\) is Lagrangian.
Since \(\sigma\) is an isomorphism and \(\sigma(H)=U_{0}\), we have \(D\cap H=0\) if and only if \(\sigma(D\cap H)=\sigma(D)\cap U_{0}=0\), if and only if \(\sigma(D)\) is a Lagrangian complement of \(U_{0}\).
Since the Lagrangian complements of \(U_{0}\) are exactly the subspaces \(D_{S}\), \(S\in \rmSym_{n}(\kappa)\), this establishes the bijection.
\end{proof}

For \(S\in \rmSym_{n}(\kappa)\), we put \(D(S)=\sigma^{-1}(D_{S})\in \scrC(\bfT)\).
The following diagram summarizes the action of \(\sigma\) (see Definitions \ref{definition:lattice-ell-power}, \ref{definition:torsion-isomorphism}, Lemma \ref{lemma:sigma-properties}):
\[
\begin{tikzcd}[row sep=0em]
A[\ell] \rar{\beta_{\phi}} & \ell^{-1}L/L \rar{\times \ell} & L/\ell L \rar{g^{-1}} & \Lambda /\ell \Lambda=\kappa^{2n},\\
H \rar[mapsto] & L'/L \rar[mapsto] &W_{H} \rar[mapsto] &U_{0},\\
D(S)\rar[mapsto] & L_{\phi,D(S)}/L \rar[mapsto] & W_{D(S)} \rar[mapsto] & S_{D}.
\end{tikzcd}
\]

\subsection{The edges of the graph}

Let \(u:\bfT \to \bfT'\) be an isomorphism of triples, with choice \((\phi',g')\) for \(\bfT'\), with map \(\sigma'\) and kernels \(D'(S)\).
By Theorem \ref{theorem:vertices}, there exists \(v\in P\) such that
\[
g'=\eta_{u} g v,\quad \eta_{u} = \rho(\eta_{u,0})\in \Gamma.
\]
We write \(\bar{v}\) for the reduction of \(v\) modulo \(\ell\).

\begin{thm}
\label{theorem:edges}
Keep the above notation for the map \(\sigma\) and the kernels \(D(S)\).
Let \((\phi,g)\) be a choice for a triple \(\bfT=(A,\lambda,H)\), and \(x=[\bfT]\).

\begin{enumerate}[auto]
\item \emph{Kernels and cosets.}
The map
\[
\scrC(\bfT) \to PaP/P,\quad
D(S) \mapsto M_{S}P,
\]
is a bijection.
For \(D=D(S)\), the pair of lattices of the target \(\bfT/D\) for \(\psi_{D}=q_{D}\phi\) is
\[
L_{\bullet}(\psi_{D},q_{D}(H))=(L_{\phi,D},\ell^{-1}L_{\phi})=\ell^{-1}gM_{S}\Lambda_{\bullet},
\quad\text{so}\quad
\Phi_{P}(y_{D(S)})=\Gamma gM_{S}P.
\]

\item \emph{Graph.}
For every vertex \(y\),
\[
w(x,y) = \# \{rP \in PaP /P \mid \Gamma grP = \Phi_{P}(y)\}.
\]
Thus, \(\Phi_{P}\) is an isomorphism from \(\scrD_{n}(p,\ell)\) onto the Hecke graph of \(PaP\), and
\[
U_{\ell}(f\circ \Phi_{P})=(T_{PaP}f)\circ \Phi_{P}
\]
for every complex-valued function \(f\) on \(\Gamma \bs G/P\).

\item \emph{Change of representative.}
Keep the above notation for \(u,(\phi',g'),\sigma',D'(S),v\), so that \(g'=\eta_{u}gv\).
Then,
\[
\sigma'\circ u = \bar{v}^{-1}\circ \sigma,\quad
u(D(S)) = D'(S') \Leftrightarrow M_{S'}P=v^{-1}M_{S}P.
\]

\item \emph{Incoming isogeny.}
The incoming isogeny \(q_{H}^{\dagger}:(A/H,\lambda_{H}) \to (A,\lambda)\) of \(\bfT\) satisfies
\[
\Phi_{K}\bigl([(A/H,\lambda_{H})]\bigr) = \Gamma ga^{-1}K,\quad
\Phi_{K}\bigl([(A,\lambda)]\bigr) = \Gamma gK.
\]
\end{enumerate}
\end{thm}

\begin{proof}
(1) By Lemma \ref{lemma:sigma-properties}, each admissible kernel is of the form \(D(S)=\sigma^{-1}(D_{S})\) for a unique symmetric \(S\in \rmSym_{n}(\kappa)\).
By Lemma \ref{lemma:decomposition-PaP}(2), the same matrices index the distinct cosets \(M_{S}P\) in \(PaP/P\).
Thus, we get the bijection \(D(S)\mapsto M_{S}P\).
For \(D=D_{S}\), the first equality is \eqref{eq:edge-target-chain}.
Since \(\sigma(D)=D_{S}\) and \(L_{\phi}=g\Lambda\), by Lemma \ref{lemma:sigma-properties}, \(L_{\phi,D}=\ell^{-1}g\sigma(D)^{\circ}=\ell^{-1}g D_{S}^{\circ}\).
Thus, by Lemma \ref{lemma:decomposition-PaP},
\[
(L_{\phi,D},\ell^{-1}L_{\phi}) = (\ell^{-1}gD_{S}^{\circ},\ell^{-1}g\Lambda)
=\ell^{-1}g(D_{S}^{\circ},\Lambda)=\ell^{-1}gM_{S}\Lambda_{\bullet}.
\]
By \eqref{eq:edge-target-chain}, this means that
\[
L_{\bullet}(\psi_{D},H_{1})=g_{D}\Lambda_{\bullet},\quad g_{D}=\ell^{-1}gM_{S}.
\]
Thus, the diagram
\[
\begin{tikzcd}[column sep=5em]
\scrC(\bfT) \rar{\sigma} \arrow[swap]{rd}{D\mapsto (L_{\phi,D},\ell^{-1}L)}& \{D_{S}\} \rar{D_{S} \mapsto M_{S}P} & PaP/P\arrow{ld}{rP \mapsto \ell^{-1}gr\Lambda_{\bullet}}\\
& \rmCh
\end{tikzcd}
\]
commutes.
By \eqref{eq:triple-choice}, \(g_{D}=\ell^{-1}gM_{S}\in G\) gives a choice \((\psi_{D},g_{D})\) for \(\bfT/D\).
Thus, the corresponding double coset is \(\Phi_{P}(y_{D})=\Gamma(\ell^{-1}gM_{S})P=\Gamma gM_{S}P\), since the scalar matrix \(\ell^{-1}I_{2n}\in \Gamma\).

(2)
By Definition \ref{definition:kernel-graph}, \(w(x,y)=|\scrC_{y}(\bfT)|\).
Since \(\Phi_{P}\) is injective (by Theorem \ref{theorem:vertices}), \(y_{D}=y\) if and only if \(\Phi_{P}(y_{D})=\Phi_{P}(y)\).
By (1), \(\Phi_{P}(y_{D(S)})=\Gamma gM_{S}P\), so the bijection \(D(S)\mapsto M_{S}P\) of (1) maps \(\scrC_{y}(\bfT)\) onto \(\{rP\in PaP/P\mid \Gamma grP=\Phi_{P}(y)\}\), which gives the formula for \(w(x,y)\).
Thus, the square
\[
\begin{tikzcd}[column sep=5em]
\scrC(\bfT) \dar[swap]{D\mapsto y_{D}} \rar{D(S) \mapsto M_{S}P}[swap]{\sim} &  PaP/P \dar{rP \mapsto \Gamma grP}\\
\scrX_{n}(p,\ell) \rar{\sim}[swap]{\Phi_{P}} & \Gamma \bs G /P
\end{tikzcd}
\]
commutes.
The map \(D(S)\mapsto M_{S}P\) is then a bijection from the edges leaving \(x\) onto the edges leaving \(\Phi_{P}(x)=\Gamma gP\) in the Hecke graph, and the target vertex \(y_{D(S)}\) in the bottom row is mapped to the target \(\Gamma gM_{S}P\) in \(\Gamma \bs G/P\) by (1).
Since \(\Phi_{P}\) is a bijection on the vertices by Theorem \ref{theorem:vertices}, this becomes an isomorphism of directed multigraphs, and the intertwining relation follows from summing a function over the edges leaving a vertex:
\begin{align*}
U_{\ell}(f\circ \Phi_{P})(x)
& = \sum_{D\in \scrC(\bfT)} f\circ \Phi_{P}(y_{D})
 = \sum_{rP\in PaP/P} f(\Gamma grP)\\
& = (T_{PaP}f)(\Gamma gP)
 = (T_{PaP}f)(\Phi_{P}(x)).
\end{align*}

(3) By Theorem \ref{theorem:vertices}, we have \(g'=\eta g v\) with \(\eta=\eta_{u}\in \Gamma\).
Now consider the diagram
\[
\begin{tikzcd}[column sep=5em]
A[\ell] \dar[swap]{u} \rar{\ell\beta_{\phi}} & L_{\phi}/\ell L_{\phi}\dar{\eta}
\rar{g^{-1}} & \Lambda/\ell\Lambda\dar{\bar{v}{}^{-1}}\\
A'[\ell] \rar[swap]{\ell\beta_{\phi'}} & L_{\phi'}/\ell L_{\phi'} \rar[swap]{g^{\prime-1}} & \Lambda / \ell\Lambda
\end{tikzcd}
\]
whose rows are \(\sigma\) and \(\sigma'\).
The left square commutes since \(\beta_{\phi'}\circ u = \eta\circ \beta_{\phi}\) by Lemma \ref{lemma:lattice-isogeny} (see also the diagram after Lemma \ref{lemma:lattice-isogeny}) and \(\eta\) commutes with multiplication by \(\ell\).
The right square commutes because the formula \(g'=\eta g v\) gives \(g^{\prime-1}\eta=v^{-1}g^{-1}\).
Then,
\begin{align*}
\sigma'\circ u
& = g^{\prime-1}\circ (\times\ell)\circ \beta_{\phi'})\circ u
 = g^{\prime-1}\circ \eta\circ (\times \ell) \circ \beta_{\phi}\\
& = v^{-1}\circ g^{-1} \circ  (\times \ell) \circ \beta_{\phi}
 = v^{-1}\circ g^{-1} \circ  (\times \ell) \circ \beta_{\phi}
 = \bar{v}^{-1}\circ \sigma.
\end{align*}
For the last equality, \(v^{-1}\) becomes \(\bar{v}^{-1}\) because \(\sigma\) takes values in \(\Lambda / \ell\Lambda\).
Since \(v\in P\subset K\), it preserves \(\Lambda\) and \(\ell\Lambda\) and its inverse induces \(\bar{v}^{-1}\).
Now,
\begin{align*}
u(D(S))=D'(S')
&\quad\Leftrightarrow\quad
\sigma'\circ u(D(S))=\sigma'(D'(S'))\\
&\quad\Leftrightarrow\quad
\sigma'\circ u(D(S))=D_{S'}\\
&\quad\Leftrightarrow\quad
\bar{v}^{-1} \circ \sigma(D(S))=D_{S'}\\
&\quad\Leftrightarrow\quad
\bar{v}^{-1} D_{S}=D_{S'}\\
&\quad\Leftrightarrow\quad
v^{-1} D_{S}^{\circ}=D_{S'}^{\circ}.
\end{align*}
By Lemma \ref{lemma:decomposition-PaP}, \(M_{S}\Lambda_{\bullet}=(D_{S}^{\circ},\Lambda)\).
Since \(v^{-1}\Lambda=\Lambda\) as \(v\in P\), we get \(v^{-1}M_{S}\Lambda_{\bullet}=(v^{-1}D_{S}^{\circ},\Lambda)\), and \(M_{S'}\Lambda_{\bullet}=(D_{S'}^{\circ},\Lambda)\).
Thus, we have \(u(D(S))=D'(S')\Leftrightarrow v^{-1}M_{S}\Lambda_{\bullet}=M_{S'}\Lambda_{\bullet}\).
Since \(P\) is the stabilizer of \(\Lambda_{\bullet}\), this holds if and only if \(M_{S'}^{-1}v^{-1}M_{S}\in P\), i.e., \(M_{S'}P=v^{-1}M_{S}P\).

(4)
Since \((\phi,g)\) is a choice for \(\bfT=(A,\lambda,H)\), the second formula is the definition of \(\Phi_{K}\) by Theorem \ref{theorem:vertices}.
For the first formula, we compute \(\Phi_{K}\) on the class of \((A/H,\lambda_{H})\), and for this we first need a corresponding triple and a choice for it.
The quotient isogeny \(q_{H}\) has multiplier \(\ell\) so belongs to \(\Isog_{\ell}((A,\lambda),(A/H,\lambda_{H}))\), so
\[
\bfT_{q_{H}} = (A/H,\lambda_{H},\ker q_{H}^{\dagger})
\]
is a triple by Definition \ref{definition:ell-isogeny-triple}.
By Lemma \ref{lemma:lattice-isogeny} applied to \(f=q_{H}\), whose kernel is \(H\), the composite \(q_{H}\phi\) is an \(\ell\)-power isogeny to \((A/H,\lambda_{H})\), and
\[
L_{q_{H}\phi} = L_{\phi,H} = ga^{-1}\Lambda,
\]
by \eqref{eq:lattice-pair-choice}.
Let \(g_{1}\in G\) be such that \((q_{H}\phi,g_{1})\) is a choice for \(\bfT_{q_{H}}\).
Then, \(g_{1}\Lambda=L_{q_{H}\phi} = ga^{-1}\Lambda\), so \(g_{1}K= ga^{-1}K\) by Proposition \ref{proposition:lattices-chains-to-orbits}.
Then,
\[
\Phi_{K}([(A/H,\lambda_{H})]) = \Gamma g_{1}K = \Gamma ga^{-1}K,
\]
by Theorem \ref{theorem:vertices}.
\end{proof}

Recall that the big isogeny graph \(\rmop{Gr}_{n}(\ell,p)\) of \cite[\S 6.1]{JordanZaytman2026} is the directed multigraph on \(\rmSS_{n}(p)\) whose edges leaving \([(A,\lambda)]\), for a fixed representative \((A,\lambda)\), are the elements \(D\in \scrL(A,\lambda)\), with target \([(A/D,\lambda_{D})]\).
We can define the Hecke graph of \(KaK\) on \(\Gamma \bs G/K\) as in Definition \ref{definition:Hecke} with \(K\) in place of \(P\).

\begin{corollary}
\label{corollary:forget-level}
Let \((\phi,g)\), \(\bfT=(A,\lambda,H)\), \(x=[\bfT]\) and \(\sigma\) be as in Theorem \ref{theorem:edges}, with \((A,\lambda)\) the representative of \(\pi(x)\).
\begin{enumerate}[auto]
\item The map
\[
KaK/K \to \rmLag(\kappa^{2n},\bar{b}_{0}),\quad
rK\mapsto r\Lambda /\ell \Lambda,
\]
is a bijection.
In particular, \(|KaK/K|=[K:P]\).

\item For \(D\in \scrL(A,\lambda)\) let \(r_{D}K\in KaK/K\) be the coset with \(r_{D}\Lambda/\ell\Lambda=\sigma(D)\).
Then we have a bijection
\[
\scrL(A,\lambda) \to KaK/K,\quad
D\mapsto r_{D}K,
\]
and \(\Phi_{K}([(A/D,\lambda_{D})])=\Gamma gr_{D}K\).
As a consequence, \(\Phi_{K}\) identifies \(\rmop{Gr}_{n}(\ell,p)\) with the Hecke graph of \(KaK\).

\item The diagram
\[
\begin{tikzcd}[column sep=5em]
\scrC(\bfT) \rar{D(S)\mapsto M_{D}P}\dar & PaP/P \rar{rP\mapsto \Gamma grP} \dar{rP\mapsto rK}& \Gamma \bs G/P\dar{\pr}\\
\scrL(A,\lambda) \rar[swap]{D\mapsto r_{D}K} & KaK/K \rar[swap]{rK\mapsto \Gamma grK} & \Gamma \bs G/K
\end{tikzcd}
\]
commutes.
The map \(rP\mapsto rK\) is injective, and its image consists of the cosets \(rK\) for which \(r\Lambda/\ell \Lambda\) is a complement of \(U_{0}\).
Equivalently, the edges leaving \(\pi(x)\) obtained by forgetting the level of an edge leaving \(x\) are those with \(D\cap H=0\).
\end{enumerate}
\end{corollary}

\begin{proof}
(1)
Since \(JaJ^{-1}=\ell a^{-1}\) and \(J\in K\), we have \(KaK=K(\ell a^{-1})K\).
Moreover, \(\ell a^{-1}\Lambda = U_{0}^{\circ}\), whose stabilizer in \(K\) is \(P\) by Proposition \ref{proposition:lattices-chains-to-orbits}, and a coset \(rK\) is determined by \(r\Lambda\) (by Proposition \ref{proposition:lattices-chains-to-orbits}).
Thus, \(kP\mapsto k\ell a^{-1}K\) is a bijection from \(K/P\) onto \(KaK/K\).
Since \(k\ell a^{-1}\Lambda = (\bar{k} U_{0})^{\circ}\), we have \(k\ell a^{-1}\Lambda /\ell\Lambda = \bar{k}U_{0}\), so the composite \(K/P \to KaK/K \to \rmLag(\kappa^{2n},\bar{b}_{0})\) is precisely the map \(kP \mapsto \bar{k}U_{0}\), which is a bijection by Proposition \ref{proposition:lattices-chains-to-orbits}.

(2)
Let \(D\in \scrL(A,\lambda)\) and let \(r_{D}K\) be the coset with \(r_{D}\Lambda/\ell\Lambda=\sigma(D)\).
By combining Lemma \ref{lemma:lattice-isogeny} and Proposition \ref{proposition:lattices-chains-to-orbits}, there is a unique \(kP\in K/P\) with \(\bar{k}U_{0}=\sigma(D)\).
By the proof of part (1), we see that \(r_{D}K=k\ell a^{-1}K\), hence \(D\mapsto r_{D}K\) is a bijection as the composite of the bijections \(\scrL(A,\lambda) \xto{\sigma} \rmLag(\kappa^{2n},\bar{b}_{0})\stosim KaK/K\).
Now we need to construct a choice for the triple \((A,\lambda,D)\).
By Lemma \ref{lemma:lattice-isogeny},
\[
L_{\phi,D} = \ell^{-1}g\sigma(D)^{\circ} = \ell^{-1}g(\bar{k}U_{0})^{\circ} = \ell^{-1}gkU_{0}^{\circ} = \ell^{-1}gk\ell a^{-1}\Lambda = gka^{-1}\Lambda.
\]
On the other hand, since \(k\in K\), we have \(L_{\phi}=g\Lambda = gk\Lambda\).
Together, we see that
\[
L_{\bullet}(\phi,D) = (gk\Lambda, gka^{-1}\Lambda) = gk\Lambda_{\bullet}.
\]
Thus, \((\phi,gk)\) is a choice for \((A,\lambda,D)\) by \eqref{eq:triple-choice}.
By Theorem \ref{theorem:edges}(4) with \(gk\) instead of \(g\) and \(D\) instead of \(H\),
\[
\Phi_{K}\bigl([(A/D,\lambda_{D})]\bigr) = \Gamma (gk)a^{-1}K.
\]
But \(r_{D}K=k\ell a^{-1}K=\ell (ka^{-1}K\), so
\[
\Gamma gr_{D}K = \Gamma gk\ell a^{-1}K = \Gamma (\ell I_{2n}) gka^{-1}K = \Gamma gka^{-1}K.
\]
We see that indeed, \(\Phi_{K}\bigl([(A/D,\lambda_{D})]\bigr) = \Gamma gr_{D}K\).
With the bijection \(\Phi_{K}\) on the vertices from Theorem \ref{theorem:vertices}, the bijection between outgoing edges and compatibility just proved, this shows that the directed multigraphs are isomorphic.

(3)
If \(D=D(S)\), then \(\sigma(D)=D_{S}\).
Then, by Lemma \ref{lemma:decomposition-PaP} \(r_{D}\Lambda=\sigma(D)^{\circ} = D_{S}^{\circ} = M_{S}\Lambda\), hence by the bijection of Proposition \ref{proposition:lattices-chains-to-orbits}, \(r_{D}K=M_{S}K\).
This makes the left square commute, the two maps being \(D(S)\mapsto M_{S}P\mapsto M_{S}K\) and \(D(S)\mapsto D(S) \mapsto r_{D(S)}K\).
The right square commutes by definition of \(\pr\): \(\pr(\Gamma grP)=\Gamma grK\).
Although the natural map \(G/P \to G/K\) is not injective in general, the restriction \(PaP/P \to KaK/K\) is injective, because it corresponds to the inclusion map \(\scrC(\bfT)\to \scrL(A,\lambda)\).
Thus, the image corresponds to cosets corresponding to Lagrangians such that \(D\cap H=0\), i.e., \(\sigma(D)\cap U_{0}=0\).
\end{proof}

Note that the edges leaving \(\Gamma gP\) and \(\Gamma gK\) are written with the \emph{same} representative \(g\).
If instead \(\Gamma gK\) is represented by \(h\), with \(g=\gamma hk\), \(\gamma\in\Gamma\) and \(k\in K\), the map on the outgoing edges becomes \(rP\mapsto krK\).

\subsection{Adelic double quotient}

The above can be formulated adelically.
Let \(\bbA_{\rmf}\) denotes the ring of finite adeles of \(\Q\).
For a prime \(q\), let \(K_{q}=\bfG(\Z_{q})\), so that \(K_{\ell}=K_{0}\) and \(K^{(\ell)}=\prod_{q\neq \ell} K_{q}\).
Let
\[
i:G_{0} = \bfG(\Q_{\ell}) \into \bfG(\bbA_{\rmf})
\]
be the inclusion of the factor at the prime \(\ell\).
For an open subgroup \(Q\subset K\) put \(Q_{0}=\rho^{-1}(Q)\subset K_{0}\).
Then, for every open subgroup \(Q\subset K\), it can be shown that we have a bijection
\[
\Gamma \bs G/Q \to \bfG(\Q) \bs \bfG(\bbA_{\rmf}) / (Q_{0}\times K^{(\ell)}).
\]

\section{Stabilizers, the adjoint, and the stationary measure}
\label{section:6}

We now refine our analysis of the graph.
We keep a triple \(\bfT=(A,\lambda,H)\) with class \(x\), a choice \((\phi,g)\) for \(\bfT\), the map \(\sigma\) and the kernels \(D(S)\).
For \(Q\in\{K,P\}\), let
\[
\Gamma_{g}^{Q} = g^{-1}\Gamma g\cap Q,
\]
a subgroup of \(G\).

\subsection{Automorphisms, fibers, multiplicities}

For \(u\in \Aut(A,\lambda)\), the element \(\eta_{u}=\rho(\eta_{u,0})\) with \(\eta_{u,0}=\phi^{-1}u\phi\), belongs to \(\Gamma\) by Lemma \ref{lemma:lattice-isogeny}.
We put
\[
k_{u} = g^{-1} \eta_{u} g \in G.
\]
For \(H'\in \scrL(A,\lambda)\), the subspace \(\sigma(H')\subset \kappa^{2n}\) is Lagrangian by Lemma \ref{lemma:sigma-properties}, so by the bijection of Proposition \ref{proposition:lattices-chains-to-orbits}(3), it is of the form \(\bar{k}U_{0}\) for some \(k\in K\).
The set of elements \(k\in K\) such that \(\bar{k}U_{0}=\sigma(H')\) form a single coset \(kP\) in \(K\) which is the inverse image of \(\bar{k}U_{0}\) under that bijection.
We write \(k_{H'}P\) for this coset.
Put \(b=[(A,\lambda)]\).

\begin{thm}
\label{theorem:refined-graph}
\begin{enumerate}[auto]
\item \emph{Automorphisms.}
The map
\[
\Aut(A,\lambda) \to \Gamma_{g}^{K},\quad
u\mapsto k_{u},
\]
is an isomorphism of groups mapping \(\Aut(\bfT)\) onto \(\Gamma_{g}^{P}\), and \(\sigma(uz)=\bar{k}_{u}\sigma(z)\) for \(z\in A[\ell]\).

\item \emph{Levels and fibers.}
The map
\[
\scrL(A,\lambda) \to K/P,\quad
H' \mapsto k_{H'}P,
\]
is a bijection, equivariant for the isomorphism \(\Aut(A,\lambda)\to \Gamma_{g}^{K}\) of (1), where \(\Gamma_{g}^{K}\) acts on \(K/P\) by left multiplication: \(k_{u(H')}P=k_{u}k_{H'}P\) for \(u\in \Aut(A,\lambda)\).
The square
\[
\begin{tikzcd}[column sep=5em]
&[-4em]\scrL(A,\lambda) \dar[swap]{H'\mapsto {[(A,\lambda,H')]}}\rar{H'\mapsto k_{H'}P}[swap]{\cong} & K/P\dar{kP\mapsto \Gamma gkP}\\
\scrX_{n}(p,\ell)\rar[symbol={\supset}]&\pi^{-1}([(A,\lambda)]) \rar{\cong}[swap]{\Phi_{P}} & \pr^{-1}(\Gamma gK) \rar[symbol={\subset}] &[-4em] \Gamma \bs G/P
\end{tikzcd}
\]
commutes, that is, \(\Phi_{P}([(A,\lambda,H')])=\Gamma gk_{H'}P\).
The lower arrow is the restriction of \(\Phi_{P}\) to the fiber.
The other arrows induce the bijections on the orbits of \(\Aut(A,\lambda)\) and of \(\Gamma_{g}^{K}\), respectively, giving the commutative square
\[
\begin{tikzcd}[column sep=7em]
\Aut(A,\lambda)\bs\scrL(A,\lambda) \dar{\cong}[swap]{\Aut(A,\lambda)H'\mapsto [(A,\lambda,H')]}\rar{\Aut(A,\lambda)\,H'\mapsto \Gamma_{g}^{K}k_{H'}P}[swap]{\cong} & \Gamma_{g}^{K}\bs K/P\dar{\Gamma_{g}^{K}kP\mapsto \Gamma gkP}[swap]{\cong}\\
\pi^{-1}([(A,\lambda)]) \rar{\cong}[swap]{\Phi_{P}} & \pr^{-1}(\Gamma gK)
\end{tikzcd}
\]
whose left down arrow is the bijection \eqref{eq:Lagrangians-up-to-automorphisms}
\item \emph{Multiplicities.}
The bijection \(\scrC(\bfT) \to PaP/P, D(S)\mapsto M_{S}P\) of Theorem \ref{theorem:vertices} is equivariant for the isomorphism \(\Aut(\bfT)\to \Gamma_{g}^{P}\) of (1), where \(\Gamma_{g}^{P}\) acts on \(PaP/P\) by left multiplication:
for \(u\in \Aut(\bfT)\),
\[
u(D(S))=D(S')\quad\Leftrightarrow\quad
k_{u}M_{S}P=M_{S'}P.
\]
For every vertex \(y\), the sets \(\scrC_{y}(\bfT)\) and \(\{rP\in PaP/P\mid \Gamma grP=\Phi_{P}(y)\}\) are stable under these actions, so the bijection
\[
\scrC_{y}(\bfT) \to \{rP\in PaP/P \mid \Gamma grP=\Phi_{P}(y)\},\quad
D(S)\mapsto M_{S}P,
\]
of Theorem \ref{theorem:edges} is equivariant.
Therefore, if \(r_{1}P,\ldots,r_{t}P\) are representatives of the orbits of \(\Gamma_{g}^{P}\) in \(\{rP\in PaP/P\mid \Gamma grP = \Phi_{P}(y)\}\), then
\[
w(x,y) = \sum_{i=1}^{t} [\Gamma_{g}^{P}: \Gamma_{g}^{P}\cap r_{i}Pr_{i}^{-1}].
\]
\end{enumerate}
\end{thm}

\begin{proof}
(1)
By Lemma \ref{lemma:lattice-isogeny}, the map \(u\mapsto \eta_{u}\) is a bijection from \(\Aut(A,\lambda)\) onto the stabilizer of \(L_{\phi}=g\Lambda\) in \(\Gamma\), which is \(\Gamma \cap gKg^{-1}\).
By Theorem \ref{theorem:vertices}, the map \(u\mapsto \eta_{u}\) is a bijection from \(\Aut(\bfT)\) onto the stabilizer of \(g\Lambda_{\bullet}\) in \(\Gamma\), which is \(\Gamma \cap gPg^{-1}\) by Proposition \ref{proposition:lattices-chains-to-orbits}.
It is clearly seen to be a homomorphism, and conjugation by \(g^{-1}\) then gives the assertion.
By Lemma \ref{lemma:lattice-isogeny}, \(\beta_{\phi}(u(z))=\eta_{u}\beta_{\phi}(z)\), so since \(\eta_{u}\) commutes with multiplication by \(\ell\),
\begin{align*}
\sigma(u(z))
& = g^{-1}\circ(\times \ell) \circ \beta_{\phi}\circ u(z)\\
& = g^{-1}\circ(\times \ell) \circ \eta_{u}\circ \beta_{\phi}(z)\\
& = (g^{-1}\circ\eta_{u}\circ g)\circ g^{-1}\circ (\times \ell)\circ\beta_{\phi}(z)\\
& = (\bar{k}_{u}\circ g^{-1}\circ (\times \ell)\circ\beta_{\phi})(z)\\
& = (\bar{k}_{u}\circ \sigma)(z).
\end{align*}
Since \(k_{u}\) acts on the image of \(\sigma\) which is \(\Lambda/\ell\Lambda\), the induced action is \(\bar{k}_{u}\).

(2)
As explained before, by Lemma \ref{lemma:sigma-properties} and Proposition \ref{proposition:lattices-chains-to-orbits}, the map \(H'\mapsto k_{H'}P\) is a bijection, as the composition of the bijections
\[
\scrL(A,\lambda) \xto{H'\mapsto \sigma(H')} \rmLag(\Lambda /\ell \Lambda,\bar{b}_{0}) \xto{\bar{k}U_{0} \mapsto kP} K/P.
\]
In particular, we have \(\bar{k}_{H'}U_{0} = \sigma(H')\).
Let \(k=k_{H'}\) to lighten notation.
Since \(k\Lambda=\Lambda\), we have \(\sigma(H')^{\circ}=kU_{0}^{\circ}\), so by Lemma \ref{lemma:sigma-properties}, \(L_{\phi,H'}=\ell^{-1}g\sigma(H')^{\circ}=\ell^{-1}gkU_{0}^{\circ}=gka^{-1}\Lambda\) since \(U_{0}^{\circ} = \ell a^{-1}\Lambda\).
Therefore,
\[
L_{\bullet}(\phi,H')=(gk\Lambda,\ell^{-1}gkU_{0}^{\circ})=gk\Lambda_{\bullet}.
\]
This means that \((\phi,gk)\) is a choice for the triple \((A,\lambda,H')\), so by Theorem \ref{theorem:vertices}, \(\Phi_{P}([(A,\lambda,H')])=\Gamma gk_{H'}P\), hence the square commutes.
Let \(u\in \Aut(A,\lambda)\).
By Part (1), \(\sigma(u(z))=\bar{k}_{u}\sigma(z)\) for \(z\in A[\ell]\), hence \(\sigma(u(H'))=\bar{k}_{u}\sigma(H')=\bar{k}_{u} \bar{k}U_{0}\), so we get \(k_{u(H')}P=k_{u}k_{H'}P\).

The left down isomorphism of the second square is \eqref{eq:Lagrangians-up-to-automorphisms}.
Since the top arrow \(\scrL(A,\lambda) \to K/P\) is an equivariant bijection by (1), and \(\Aut(A,\lambda)\cong \Gamma_{g}^{K}\), this induces the bijection for the top arrow of the second square.
Finally, the map \(K/P\to \pr^{-1}(\Gamma gK)\) is clearly surjective, because if \(\Gamma hP\) is in that fiber, then \(\Gamma hK=\Gamma gK\), hence we can write \(h=\eta gk\) for some \(\eta\in \Gamma\) and \(k\in K\), whence \(\Gamma hP=\Gamma gkP\).
In the fiber \(\pr^{-1}(\Gamma gK)\), we claim that two double cosets are equal, \(\Gamma gkP=\Gamma gk'P\), if and only if \(k'P=\delta kP\) for some \(\delta\in \Gamma_{g}^{K}\).
Indeed, assume that \(\Gamma gkP=\Gamma gk'P\).
Then, \(gk'=\eta gkv\) for some \(\eta\in \Gamma\), \(v\in P\).
Then, \(g^{-1}\eta g = k'v^{-1}k^{-1}\in g^{-1}\Gamma g \cap K=\Gamma_{g}^{K}\), so with \(\delta=g^{-1}\eta g\), we have \(k'= \delta kv\), hence \(k'P=\delta kP\).
Conversely, if \(k'P=\delta kP\) for some \(\delta\in \Gamma_{g}^{K}\), then \(\Gamma gk'P=\Gamma g\delta kP = \Gamma (g\delta g^{-1})gkP=\Gamma gkP\), since \(g\delta g^{-1}\in \Gamma\).
Thus, \(\Gamma gkP=\Gamma gk'P\) if and only if they belong to the same \(\Gamma_{g}^{K}\)-orbit.
Together with surjectivity, this establishes the last bijection of the second square.

(3)
By Theorem \ref{theorem:edges} for \(\bfT=\bfT'\), \(\phi'=\phi\), \(g'=g\).
Recall that \(k_{u}=g^{-1}\eta_{u}g\).
Then, we have \(u(D(S))=D(S')\) if and only if \(M_{S'}P=v^{-1}M_{S}P\), and \(g=\eta_{u}gv\), so that \(1=g^{-1}\eta_{u}gv=k_{u}v\), hence \(v^{-1}=k_{u}\), so we have \(u(D(S))=D(S')\) if and only if \(M_{S'}P=k_{u}M_{S}P\).
Let \(F:D(S)\mapsto M_{S}P\) be the map of Theorem \ref{theorem:edges}(1).
We have actions of \(\Aut(\bfT)\cong \Gamma_{g}^{P}\) on \(\scrC(\bfT)\) and on \(PaP/P\) by \(u\cdot D=u(D)\) and \(k_{u}\cdot (rP)=k_{u}rP\).
For \(u\in \Aut(\bfT)\), let \(D(S')=u(D(S))\).
Then,
\[
F(u\cdot D(S)) = F(u(D(S)))=F(D(S'))=M_{S'}P=k_{u}M_{S}P=k_{u} \cdot F(D(S)).
\]
Thus, \(D(S)\mapsto M_{S}P\) is equivariant for \(\Aut(\bfT)\cong \Gamma_{g}^{P}\).
The stabilizer of \(P\) in \(G\) is \(P\), so the stabilizer of \(rP\) in \(\Gamma_{g}^{P}\) is \(\Gamma_{g}^{P}\cap (rPr^{-1})\).
Let \(x=[\bfT]\) be a fixed source vertex, with choice \((\phi,g)\) and a target vertex \(y\).
From Definition \ref{definition:kernel-graph}, \(w(x,y)=|\scrC_{y}(\bfT)|\).
By Theorem \ref{theorem:vertices}, the bijection \(\scrC(\bfT) \to PaP/P\), \(D(S)\mapsto M_{S}P\), restricts to a bijection \(\scrC_{y}(\bfT) \to \{rP\in PaP/P \mid \Gamma grP=\Phi_{P}(y)\}\).
Let us call this set \(F_{y}\).
If \(rP\in F_{y}\) and \(\delta\in \Gamma_{g}^{P}\), then \(\Gamma g(\delta rP)=\Gamma(g\delta g^{-1})grP=\Gamma grP=\Phi_{P}(y)\), since \(g\delta g^{-1}\in \Gamma\).
Thus, \(F_{y}\) is stable, and this is a disjoint union of \(\Gamma_{g}^{P}\)-orbits;
The \(\Gamma_{g}^{P}\)-orbit \(\Gamma_{g}^{P}rP\) has cardinality the index of the stabilizer of the basepoint, \([\Gamma_{g}^{P}:\Gamma_{g}^{P}\cap (rPr^{-1})]\), hence the formula for \(w(x,y)\) follows.
\end{proof}

\subsection{The quotient \(\Gamma \bs G\)}

We need a few basic facts about algebraic groups and \(S\)-arithmetic groups, for which we refer the reader to the standard texts of Borel \cite{Borel1991}, Springer \cite{Springer1998}, Platonov--Rapinchuk \cite{PlatonovRapinchuk1994}, Raghunathan \cite{Raghunathan1972}, or Margulis \cite{Margulis1991}.
Recall that \(\bfG\) is an inner form of \(\bfGSp_{2n}\).
We work with the arithmetic quotient \(\Gamma \bs G\).
Let
\[
\Gamma^{1} = \Gamma \cap G^{+},\quad
D=\{\rmop{diag}(uI_{n},I_{n})\mid u\in \Z_{\ell}^{\times}\}.
\]
Since \(\Z_{\ell}\) is compact, the set \(D\) is compact, and the multiplier of an element of \(D\) is \(\nu(\rmop{diag}(uI_{n},I_{n}))=u\), and \(D\subset P\).

\subsubsection*{The semisimple group}

Recall that \(\nu(\rho(X))=\nu_{\bfG}(X)\) for \(X\in \Gamma_{0} = \bfG(\Z[1/\ell])\), so that \(\Gamma^{1}=\rho(\bfG^{1}(\Z[1/\ell]))\).
Since \(B\) is ramified at infinity, \(\bfG^{1}(\R)\) is compact, \(\bfG^{1}(\R)=\{X\in \rmop{M}_{n}(\bbH)\mid X^{*}X=I_{n}\}\).
By Borel-Harish-Chandra, if \(\Delta\) denotes the diagonal embedding of \(\bfG^{1}(\Z[1/\ell]))\) in \(\bfG^{1}(\R)\times \bfG^{1}(\Q_{\ell})\), this is a co-compact discrete subgroup, since \(\bfG_{\Q}^{1}\) is anisotropic.
Let \(\Omega\) be a corresponding compact fundamental domain, so that \(\bfG^{1}(\R)\times \bfG^{1}(\Q_{\ell})=\Delta\cdot\Omega\).
Projecting onto the split factor, we have \(\bfG^{1}(\Q_{\ell})=\bfG^{1}(\Z[1/\ell])\cdot\Omega_{\ell}\), with \(\Omega_{\ell}\) a compact set.
Since \(\bfG^{1}(\R)\) is compact, it follows that \(\bfG^{1}(\Z[1/\ell])\) is discrete in \(\bfG^{1}(\Q_{\ell})\), hence we conclude that \(\Gamma^{1}\) is a discrete co-compact subgroup of \(G^{+}\), so \(G^{+}=\Gamma^{1}\cdot C\) for some compact set \(C\subset G^{+}\).

\subsubsection*{The reductive group}

Passing to the reductive group, we have a short exact sequence
\[
1 \to G^{+} \to G \xto{\nu}  \Q_{\ell}^{\times} \to 1,\quad G^{+}=\bfSp_{2n}(\Q_{\ell}).
\]
Since \(\nu\) is surjective, its image is \(\Q_{\ell}^{\times}\), hence we have \(G/G^{+}\cong \Q_{\ell}^{\times}\).
Since \(\Q_{\ell}^{\times} = \ell^{\Z}\times \Z_{\ell}^{\times}=\nu(\Gamma)\nu(D)\), for any \(g\in G\), we can write \(\nu(g)=\ell^{m}u\) with \(m\in\Z\) and \(u\in \Z_{\ell}^{\times}\).
We can choose \(\gamma\in\Gamma\) with \(\nu(\gamma)=\ell^{m}\) and let \(d=\rmop{diag}(uI_{n},I_{n})\in D\).
Then, \(\nu(\gamma^{-1}gd^{-1})=\ell^{-m}(\ell^{m}u)u^{-1}=1\), hence \(\gamma^{-1}gd^{-1}\in G^{+}\), and we get \(g\in \Gamma G^{+}D\).
Thus, \(G= \Gamma G^{+}D\).
Since \(D\) is compact, \(\Gamma\bs G\) is compact.
For \(\gamma\in \Gamma\), we have \(\nu(\gamma)\in \Z_{\ell}^{\times}\) if and only if \(\nu(\gamma)=1\), i.e., \(\gamma \in G^{+}\), hence \(\Gamma \cap \nu^{-1}(\Z_{\ell}^{\times})=\Gamma^{-1}\), so discreteness of \(\Gamma^{1}\) implies discreteness of \(\Gamma\).

Let \(Q\subset G\) be a compact open subgroup.
Then, the stabilizer \(\Gamma\cap gQg^{-1}\) of the coset \(gQ\) in \(\Gamma\) is finite.
Since \(Q\) is open, \(G/Q\) is discrete, and \(\Gamma \bs G\) is compact, hence \(\Gamma \bs G/Q\) is finite.
It follows that for \(z=gP\in G/P\), if we define the stabilizer \(\Gamma_{z}=\Gamma \cap (gPg^{-1})\), the cardinality \(|\Gamma_{z}|\) depends only on \(\Gamma z\).

\subsubsection*{Measures on \(G\) and \(\Gamma \bs G\)}

Let \(\mu\) be Haar measure on \(G\), which is unimodular since it contains a lattice.
We normalize \(\mu\) so that \(\mu(P)=1\), since \(P\) is compact, and we let \(\mu_{\Gamma}\) be the corresponding right \(G\)-invariant measure on \(\Gamma \bs G\), with
\begin{equation}
\label{eq:quotient-integral-formula}
\int_{G} \varphi d\mu = \int_{\Gamma \bs G} \sum_{\eta\in\Gamma} \varphi(\eta h) d\mu_{\Gamma}(\Gamma h)\quad (\varphi \in L^{1}(G,\mu)).
\end{equation}
(See \cite[Theorem 1.5.3]{DeitmarEchterhoff2014} or \cite[Theorem 2.51]{Folland2016}.)

For any nonempty compact open subset \(X\subset G\) and any element \(c\in G\), we write \(\mu_{X}\) for the rescaled probability measure proportional to the restriction of Haar measure \(\mu\) to \(X\), so that \(\mu_{X} = \mu(X)^{-1}\mu|_{X}\).
We let \(\delta_{c}\) denote the point mass at \(c\), and write \(\omega \ast \omega'\) for the convolution of the measures \(\omega\) and \(\omega'\), the pushforward of \(\omega\otimes \omega'\) under the product map, and \(\check{\omega}\) the pushforward of \(\omega\) under the inverse map.
Note that for measurable functions \(f_{1},f_{2}:G\to \C\), the convolution is given by \((f_{1}\ast f_{2})(x)=\int_{G} f_{1}(y)f_{2}(y^{-1}x) dy\).
Since \(\mu\) is invariant under left translations, right translations, and inverses%
\footnote{Write \(\check{\mu}(A)=\mu(A^{-1})\);
then right invariance of \(\mu\) implies that \(\check{\mu}(gA)=\mu(A^{-1}g^{-1})=\mu(A^{-1})=\check{\mu}(A)\), so that \(\check{\mu}\) is a left Haar measure, and since \(P^{-1}=P\), both \(\mu\) and \(\check{\mu}\) give \(P\) mass one, hence they must coincide},
we obtain
\begin{equation}
\label{eq:basic-convolution-rules}
\delta_{c} \ast \mu_{X} = \mu_{cX},\quad
\mu_{X} \ast \delta_{c} = \mu_{Xc},\quad
\check{\mu}_{X} = \mu_{X^{-1}}.
\end{equation}
We claim that \(\mu_{QcQ}=\mu_{Q}\ast \delta_{c} \ast \mu_{Q}\).
The compact group \(Q\times Q\) acts transitively on \(QcQ\) by the conjugation representation, so \(QcQ\) is a homogeneous space of \(Q\times Q\), so \(QcQ\) carries a unique invariant probability measure.
Since \(\mu_{QcQ}\) and \(\mu_{Q} \ast \delta_{c} \ast \mu_{Q}\) are two such measures, they are equal:
\begin{equation}
\label{eq:left-right-average-measure}
\mu_{QcQ} = \mu_{Q} \ast \delta_{c} \ast \mu_{Q}.
\end{equation}

\subsubsection*{The quasi-regular representation}

Let \((\tau,\scrH)\) be the quasi-regular representation
\[
\scrH=L^{2}(\Gamma \bs G, \mu_{\Gamma}),\quad
(\tau(h)\xi)(\Gamma g) = \xi(\Gamma gh) \quad (h\in G),
\]
with inner product of functions \(\langle\;,\;\rangle_{\scrH}\), so that \(\tau\) is a unitary representation of \(G\) on \(\scrH\);
see \cite[\S\S 6.2, G.4]{BekkaHarpeValette2008}.
For any subgroup \(Q\subset G\), let \(\scrH^{Q}\) be the space of \(\tau(Q)\)-fixed vectors.
We write \(\one\) for the constant function.
A measure \(\omega\) defines a bounded convolution operator \(\tau(\omega)\) on \(\scrH\), defined weakly:
\[
\langle \tau(\omega)v,w\rangle_{\scrH} = \int_{G} \langle \tau(h)v,w\rangle_{\scrH} d\omega(h)\quad (v,w\in \scrH).
\]
(See \cite[\S G.4]{BekkaHarpeValette2008}.)
If \(\omega=\varphi \mu\), with \(\varphi \in L^{1}(G,\mu)\), we also write \(\tau(\varphi)\) for \(\tau(\omega)\), which is the operator \(\int_{G} \varphi(h) \tau(h) d\mu(h)\).
Now, for \(F\in \scrH\) and almost every \(\Gamma g\),
\begin{equation}
\label{eq:averaging-operator-measure}
(\tau(\omega) F)(\Gamma g) = \int_{G} F(\Gamma gh)\,d\omega(h).
\end{equation}
This defines \(\tau(\omega)F\) for \(F\in L^{1}(\Gamma \bs G,\mu_{\Gamma})\).
By the invariance of \(\mu_{\Gamma}\), we have
\begin{equation}
\label{eq:averaging-operator-measure-integral}
\int_{\Gamma \bs G} \tau(\omega) F d\mu_{\Gamma} 
= \omega(G)\int_{\Gamma \bs G} Fd\mu_{\Gamma}.
\end{equation}
We also record that
\begin{equation}
\label{eq:basic-operators-rules}
\tau(\delta_{c})=\tau(c),\quad
\tau(\omega\ast \omega')=\tau(\omega)\tau(\omega'),\quad
\tau(\omega)^{*}=\tau(\check{\omega}),
\end{equation}
and of course, similar identities for measures with densities in \(L^{1}(G)\).

\subsubsection*{Averaging and orthogonal projections}

Let \(Q\subset G\) be a compact open subgroup.
Consider the operator
\[
A_{Q} = \tau(\mu_{Q})=\int_{Q}\tau(q) d\mu_{Q}(q).
\]
Since \(\mu_{Q}\) is left \(Q\)-invariant, we have for any \(q_{0}\in Q\), \(\tau(q_{0})A_{Q}=\tau(\delta_{q_{0}}\ast \mu_{Q})=\tau(\mu_{Q})=A_{Q}\).
Thus, \(A_{Q}(\scrH)\subset \scrH^{Q}\).
For \(v\in \scrH^{Q}\), \(\tau(q)v=v\) so \(A_{Q}v=v\), so we get \(\rmop{im} A_{Q} = \scrH^{Q}\) and \(A_{Q}^{2}=A_{Q}\).
Moreover, \(\check{\mu}_{Q}=\mu_{Q}\), so \(A_{Q}^{*}=\tau(\check{\mu}_{Q})=A_{Q}\), so \(A_{Q}\) is self-adjoint, and is the orthogonal projection \(\scrH\to \scrH^{Q}\).

\subsubsection*{Functions on \(\Gamma \bs G/Q\)}

Since \(\Gamma \bs G/Q\) is finite, pullback%
\footnote{Let \(\pi_{Q}:\Gamma \bs G \to \Gamma \bs G/Q\), \(\Gamma g\mapsto \Gamma gQ\).
Pullback defines \(\pi_{Q}^{*}:\C^{Y} \to \scrH^{Q}\), \(f\mapsto f\circ \pi_{Q}\), so that for a function \(f\) on \(\Gamma \bs G/Q\), its pullback is \(\pi_{Q}^{*}f=f\circ \pi_{Q}\), \((\pi_{Q}^{*}f)(\Gamma g)=f(\Gamma gQ)\), thus pullback views \(f\) as a function on \(\Gamma \bs G\) that is constant on each fiber of \(\pi_{Q}\), i.e., each \(Q\)-orbit.}
along \(\Gamma g \mapsto \Gamma gQ\) gives a linear map
\[
\{f:\Gamma \bs G/Q \to \C\} \to \scrH^{Q},\quad
f\mapsto (\Gamma g \mapsto f(\Gamma gQ)).
\]
It is injective becasue orbits \(\Gamma gQ\) are nonempty open subsets of \(\Gamma \bs G\), hence have positive \(\mu_{\Gamma}\)-measure.
So a function mapping to the zero function in \(\scrH^{Q}\) must be the zero function.
This map is also surjective, because if \(F\in \scrH^{Q}\), then \(F=A_{Q}F\), and the formula for \(A_{Q}F\) given by
\[
(A_{Q}F)(\Gamma g) = \mu(Q)^{-1} \int_{Q} F(\Gamma gq)d\mu(q)
\]
gives an equivalent function which is constant on every orbit \(\Gamma gQ\).

\subsubsection*{Sums and integrals}

Let \(\mu_{\Gamma,Q}\) be the pushforward of \(\mu_{\Gamma}\) under the map \(\Gamma \bs G \to \Gamma \bs G/Q\).
This is a measure on a finite set.
For \(\varphi=\one_{gQ}\) in the quotient integration formula \eqref{eq:quotient-integral-formula}, the sum \(\sum_{\eta\in \Gamma} \one_{gQ}(\eta h)\) counts the set \(\{\eta\in \Gamma \mid \eta h\in gQ\}\).
The characteristic function is nonzero only when \(\Gamma h \subset \Gamma gQ\).
In that case, let \(\eta_{0}\in \Gamma\) and \(q_{0}\in Q\) such that \(\eta_{0}h=gq_{0}\).
Then, for \(\eta\in \Gamma\),
\[
\eta h \in gQ \Leftrightarrow
\eta \eta_{0}^{-1}gq_{0} \in gQ \Leftrightarrow
\eta \eta_{0}^{-1} \in gQg^{-1} \Leftrightarrow
\eta \in (\Gamma \cap gQg^{-1})\eta_{0}.
\]
Thus, the sum in \eqref{eq:quotient-integral-formula} is \(\sum_{\eta\in \Gamma} \one_{gQ}(\eta h)=|\Gamma \cap gQg^{-1}|\).
The left-hand side is \(\mu(gQ)=\mu(Q)\), whilte the right-hand side is \(|\Gamma \cap gQg^{-1}|\cdot \mu_{\Gamma,Q}(\Gamma gQ)\), hence
\begin{equation}
\mu_{\Gamma,Q}(\Gamma gQ)=\mu_{\Gamma}(\Gamma gQ)= \frac{\mu(Q)}{|\Gamma \cap gQg^{-1}|}.
\end{equation}

For \(F\in L^{1}(\Gamma \bs G,\mu_{\Gamma})\), put
\[
F_{Q}(\Gamma gQ)=(A_{Q}F)(\Gamma g) = \frac{1}{\mu(Q)} \int_{Q} F(\Gamma gq) \, d\mu(q).
\]
Then, by \eqref{eq:averaging-operator-measure-integral}, \(\int_{\Gamma \bs G} A_{Q}F d\mu_{\Gamma}=\int_{\Gamma \bs G} Fd\mu_{\Gamma}\).
Since \(A_{Q}F=F_{Q} \circ \pi_{Q}\) with \(\pi_{Q}:\Gamma \bs G \to \Gamma \bs G/Q\), we get
\[
\int_{\Gamma \bs G} A_{Q}F \, d\mu_{\Gamma} = \int_{\Gamma \bs G/Q} F_{Q}\, d\mu_{\Gamma,Q}=\sum_{\Gamma gQ\in \Gamma \bs G/Q} F_{Q}(\Gamma gQ)\mu_{\Gamma,Q}(\Gamma gQ).
\]
Thus, we get
\begin{equation}
\int_{\Gamma \bs G} F d\mu_{\Gamma} 
= \int_{\Gamma \bs G/Q} F_{Q}\, d\mu_{\Gamma,Q}
= \sum_{\Gamma gQ\in \Gamma \bs G/Q} \frac{1}{|\Gamma\cap gQg^{-1}|}\int_{Q} F(\Gamma gq) d\mu(q).
\end{equation}
If \(F\) is right \(Q\)-invariant, the right-most sum is a sum of values \(F(\Gamma gQ)\) with weights \(\mu(Q)/|\Gamma \cap gQg^{-1}|\).
In particular, for \(F=f_{1} \bar{f_{2}}\), with \(f_{1},f_{2}\in \scrH^{Q}\), this gives
\begin{equation}
\langle f_{1}, f_{2} \rangle_{\scrH}
=\int_{\Gamma \bs G / Q} f_{1} \bar{f_{2}} \, d\mu_{\Gamma,Q}
= \sum_{\Gamma gQ\in \Gamma \bs G/Q} \frac{\mu(Q)}{|\Gamma\cap gQg^{-1}|}f_{1}(\Gamma gQ) \bar{f_{2}(\Gamma gQ)}.
\end{equation}
Thus, we get an isometric isomorphism of Hilbert spaces
\[
L^{2}(\Gamma \bs G/Q,\mu_{\Gamma,Q}) \stosim \scrH^{Q}.
\]

For functions on the double quotient \(\Gamma \bs G/Q\), the inner product is given by pullback:
\[
\langle f_{1},f_{2}\rangle_{\Gamma,Q} = \langle \pi_{Q}^{*}f_{1},\pi_{Q}^{*}f_{2}\rangle_{\scrH}
= \sum_{\Gamma gQ \in \Gamma \bs G/Q} \frac{\mu(Q)}{|\Gamma\cap gQg^{-1}|} f_{1}(\Gamma gQ) \bar{f_{2}(\Gamma gQ)}.
\]
For \(Q=P\) the Siegel parahoric subgroup, with \(\mu(P)=1\) and \(\Gamma \cap gPg^{-1}=\Gamma_{gP}\), we write
\begin{equation}
\label{eq:inner-product-pullback}
\langle f_{1},f_{2} \rangle_{\Gamma}
=\langle f_{1},f_{2} \rangle_{\Gamma,P} = \sum_{\Gamma z \in \Gamma \bs G/P} \frac{1}{|\Gamma_{z}|} f_{1}(\Gamma z) \bar{f_{2}(\Gamma z)},
\end{equation}
for the inner product of two functions on \(\Gamma \bs G/P\).
Thus, for functions in \(\scrH^{P}\),
\[
\langle f_{1},f_{2}\rangle_{\Gamma} = \langle f_{1},f_{2}\rangle_{\scrH}.
\]
In particular, we get with \(f_{1}=f_{2}=\one\),
\begin{equation}
\label{eq:Gamma-measure-quotient}
\mu_{\Gamma}(\Gamma \bs G)=\langle \one,\one\rangle_{\Gamma} = \sum_{\Gamma z \in \Gamma \bs G/P} \frac{1}{|\Gamma_{z}|}.
\end{equation}
We define \(\varpi_{\Gamma}\) to be the probability measure on \(\Gamma \bs G/P\) proportional to \(\mu_{\Gamma,P}\), i.e., \(\varpi_{\Gamma}=\mu_{\Gamma}(\Gamma\bs G)^{-1}\mu_{\Gamma,P}\), and \(\varpi_{\Gamma}(\Gamma z)=\mu_{\Gamma}(\Gamma \bs G)^{-1} |\Gamma_{z}|^{-1}\) for \(z\in G/P\).
Put \(M=\mu_{\Gamma}(\Gamma\bs G)\), then \(\varpi_{\Gamma}=M^{-1}\mu_{\Gamma,P}\), and
\[
\langle f_{1},f_{2}\rangle_{\varpi_{\Gamma}} = \frac{1}{M}\langle f_{1},f_{2}\rangle_{\Gamma}.
\]
Thus,
\begin{equation}
\label{eq:weighted-inner-product}
\int_{\Gamma \bs G/P} f_{1} \bar{f_{2}} \, d\varpi_{\Gamma} = \sum_{\Gamma z\in \Gamma \bs G/P} \varpi_{\Gamma}(\Gamma z) f_{1}(\Gamma z) \bar{f_{2}(\Gamma z)} = \mu(\Gamma \bs G)^{-1}\, \langle f_{1},f_{2} \rangle_{\Gamma}.
\end{equation}

\subsubsection*{Hecke operators}

Let \(Q\subset G\) be a compact open subgroup and \(c\in G\).
The set \(QcQ\) is compact open and a disjoint union of \(rQ\) for \(rQ\in QcQ/Q\).
Each has measure \(\mu(Q)\), so \(\mu(QcQ)=|QcQ/Q|\cdot \mu(Q)\).
The \emph{Hecke operator} of \(QcQ\) on \(\scrH^{Q}\) is
\[
(T_{QcQ}f)(\Gamma g) = \sum_{rQ\in QcQ/Q} f(\Gamma gr) \quad (f\in \scrH^{Q}).
\]
For \(Q=P\) it is equivalent to the operator we gave before via the isometric isomorphism \(\scrH^{P}\cong L^{2}(\Gamma \bs G/P)\).
For \(f\in \scrH^{Q}\) and \(g\in G\), the function \(G\ni h\mapsto f(\Gamma gh)\) is constant on each coset \(rQ\), with value \(f(\Gamma gr)\).
Since each coset has measure \(\mu(Q)\), we have
\[
\int_{QcQ} f(\Gamma gh) d\mu(h) = \mu(Q) \sum_{rQ\in QcQ/Q} f(\Gamma gr).
\]
So by \eqref{eq:averaging-operator-measure},
\begin{align*}
\tau(\mu_{QcQ})f (\Gamma g)
& = \int_{G} f(\Gamma gh) d\mu_{QcQ}(h)\\
& = \frac{1}{|QcQ/Q|\cdot \mu(Q)} \int_{QcQ} f(\Gamma gh) d\mu(h)\\
& = \frac{1}{|QcQ/Q|} \sum_{rQ \in QcQ/Q} f(\Gamma gr)
= \frac{1}{|QcQ/Q|}(T_{QcQ}f)(\Gamma g).
\end{align*}
Thus,
\begin{equation}
\label{eq:Hecke-operator-regular-representation}
\tau(\mu_{QcQ})f = \frac{1}{|QcQ/Q|} \sum_{rQ\in QcQ/Q} \tau(r) f
=\frac{1}{|QcQ/Q|} (T_{QcQ}f) \quad (f\in \scrH^{Q}).
\end{equation}
Since \(\mu_{QcQ}\) has density \(\mu(QcQ)^{-1}\one_{QcQ}\), and \(\mu(QcQ)=|QcQ/Q|\cdot \mu(Q)\), this may be rewritten equivalently as
\[
T_{QcQ}f = \frac{1}{\mu(Q)} \tau(\one_{QcQ}) f = \frac{1}{\mu(Q)} \int_{QcQ} \tau(h)f d\mu(h)\quad (f\in \scrH^{Q}).
\]
In particular, since \(\mu(P)=1\), the parahoric Hecke operator \(T_{PcP}\) is the restriction to \(\scrH^{P}\) of the operator \(\tau(\one_{PcP})\) of the right regular representation.

In the next lemma, we identify the adjoint of the Hecke operator.

\begin{lemma}
\label{lemma:Hecke-operator-adjoint}
Let \(Q\subset G\) be a compact open subgroup and \(c\in G\).
Then,
\[
|Qc^{-1}Q/Q|=|QcQ/Q|,
\]
and the operators \(T_{QcQ},T_{Qc^{-1}Q}:\scrH^{Q}\to \scrH^{Q}\) are adjoint to each other:
\[
\langle T_{QcQ} f_{1},f_{2}\rangle_{\scrH} = \langle f_{1}, T_{Qc^{-1}Q}f_{2}\rangle_{\scrH} \quad (f_{1},f_{2}\in \scrH^{Q}).
\]
In particular, for \(Q=P\), this reads \(\langle T_{QcQ} f_{1},f_{2}\rangle_{\Gamma} = \langle f_{1}, T_{Qc^{-1}Q}f_{2}\rangle_{\Gamma}\).
\end{lemma}

\begin{proof}
The inverse of the set \(QcQ\) is \((QcQ)^{-1}=Qc^{-1}Q\), and \(\mu(Qc^{-1}Q)=\mu(QcQ)\) because \(\mu=\check{\mu}\).
Since \(\mu(QcQ)=|QcQ/Q|\cdot\mu(Q)=|Qc^{-1}Q/Q|\cdot\mu(Q)\), we get \(|QcQ/Q|=|Qc^{-1}Q/Q|\).
By \eqref{eq:Hecke-operator-regular-representation}, \eqref{eq:basic-operators-rules}, \eqref{eq:basic-convolution-rules}
\begin{align*}
\langle T_{QcQ} f_{1}, f_{2} \rangle_{\scrH} 
& = |QcQ/Q| \cdot \langle \tau(\mu_{QcQ})f_{1},f_{2} \rangle_{\scrH}\\
& = |QcQ/Q| \cdot \langle f_{1},\tau(\mu_{Qc^{-1}Q})f_{2} \rangle_{\scrH}\\
& = |Qc^{-1}Q/Q| \cdot \langle f_{1},\tau(\mu_{Qc^{-1}Q})f_{2} \rangle_{\scrH}
 =  \langle f_{1},T_{Qc^{-1}Q}f_{2} \rangle_{\scrH}.
\end{align*}
For \(Q=P\), the inner product on \(\scrH^{P}\) is given by pullback \eqref{eq:inner-product-pullback}.
\end{proof}

In the special case \(Q=P\), the inner product \(\langle \;,\;\rangle_{\Gamma}\) for functions on \(\Gamma\bs G/P\) corresponds to the adelic inner product defined by Gross (see \cite[Proposition (6.9)]{Gross1999} and the adelic description given above).

\subsection{Random walks on \(\Gamma \bs G/P\)}

By Lemma \ref{lemma:decomposition-PaP}, \(|PaP/P|=d\).
We define the operators
\[
\bfM_{\Gamma} = \tau(\mu_{PaP})|_{\scrH^{P}}=\frac{1}{d} T_{PaP},\quad
\bfM_{\Gamma}^{*} = \tau(\mu_{Pa^{-1}P})|_{\scrH^{P}}=\frac{1}{d} T_{Pa^{-1}P},
\]
acting on complex-valued functions on \(\Gamma \bs G/P\).
These are the normalized operators corresponding to those from Lemma \ref{lemma:Hecke-operator-adjoint}.

Let \(\scrX=\scrX_{n}(p,\ell)\).
Let \(x=[\bfT]\in \scrX\) and \(b=[(A,\lambda)]\in \rmSS_{n}(p)\).
Put
\begin{alignat*}{2}
m(x)
& = \frac{1}{|\Aut(x)|},&\quad
m_{K}(b)
& = \frac{1}{|\Aut(A,\lambda)|},\\
|m|
& = \sum_{x} m(x),&\quad
\varpi(x)
& = \frac{m(x)}{|m|}.
\end{alignat*}
On complex-valued functions on \(\scrX_{n}(p,\ell)\), we consider the (weighted) inner product
\[
\langle F_{1},F_{2}\rangle_{m} = \sum_{x} m(x) \, F_{1}(x) \bar{F_{2}(x)},
\]
and we define \(U_{\ell}^{*}\) to be the adjoint of \(U_{\ell}\) for this inner product.
We write \(\one\) for the constant function equal to \(1\) everywhere.
For \(z=gP\in G/P\), let \(\Gamma_{z}=\Stab_{\Gamma}(z)=\Gamma\cap gPg^{-1}\) be its stabilizer in \(\Gamma\).
Let
\[
N_{S} = \m{ \ell^{-1} I_{n} & 0 \\ S^{\circ} & I_{n}}\quad (S\in \rmSym_{n}(\kappa)).
\]

\begin{thm}
\label{theorem:stationary-measure}
\begin{enumerate}[auto]
\item \emph{Adjoint.}
For \(z=g'P\in G/P\) and the vertex \(x\in\scrX_{n}(p,\ell)\) with \(\Phi_{P}(x)=\Gamma g'P\), the stabilizer \(\Gamma_{z}\) is finite of order \(m(x)^{-1}\).
Moreover, \(U_{\ell}^{*}(f\circ \Phi_{P})=(T_{Pa^{-1}P}f)\circ \Phi_{P}\) for every function \(f:\Gamma \bs G/P\to\C\), and
\[
Pa^{-1}P=\coprod_{S\in \rmSym_{n}(\kappa)} N_{S}P,\quad
(U_{\ell}^{*}F)(y) = \frac{1}{m(y)} \sum_{x} m(x)\, w(x,y) \, F(x).
\]

\item \emph{Stationary measure.}
For every vertex \(y\),
\[
\sum_{x} m (x) w(x,y) = d m(y).
\]
Thus, \(\varpi\) is a stationary probability measure for the random walk with transition probabilities \(w(x,y)/d\).

\item \emph{Forgetting the level.}
For every \(b\in \rmSS_{n}(p)\),
\[
\sum_{x\in \pi^{-1}(b)} m(x) = [K:P]\, m_{K}(b).
\]
Thus, the pushforward of \(\varpi\) under \(\pi:\scrX_{n}(p,\ell)\to \rmSS_{n}(p)\) is the unique probability measure proportional to \(m_{K}\), and \(|m|=[K:P]\sum_{b\in\rmSS_{n}(p)} m_{K}(b)\).
\end{enumerate}
\end{thm}

\begin{proof}
(1)
Let \(g'\in G\).
By Theorem \ref{theorem:vertices}, we have a vertex \(x=\Phi_{P}^{-1}(\Gamma g'P)\).
We pick a representative triple \(\bfT\) for \(x\), and a choice \((\phi,g)\) for \(\bfT\) as in \eqref{eq:triple-choice}.
Then, \(\Gamma g'P=\Phi_{P}(x)=\Gamma gP\).
Thus, there are \(\eta\in\Gamma\) and \(v\in P\) such that \(g'=\eta gv\).
Then, with \(\Gamma_{g}^{P}=g^{-1}\Gamma g\cap P=g^{-1}(\Gamma \cap gPg^{-1})g\),
\begin{align*}
\Gamma \cap g'Pg^{\prime-1}
& = \Gamma \cap (\eta gvPv^{-1}g^{-1}\eta^{-1})
 = \Gamma \cap (\eta gPg^{-1}\eta^{-1})\\
& = \eta(\Gamma \cap gPg^{-1})\eta^{-1}
 = \eta g\Gamma_{g}^{P} g^{-1}\eta^{-1}.
\end{align*}
This is a conjugate of \(\Gamma_{g}^{P}\), hence isomorphic to \(\Aut(\bfT)\) by Theorem \ref{theorem:refined-graph}, which is finite of order \(m(x)^{-1}\).
For \(\Phi_{P}(x)=\Gamma gP\), we have \(|\Gamma_{gP}|^{-1}=m(x)\), so the bijection \(\Phi_{P}\) (Theorem \ref{theorem:vertices}) transforms the inner product \(\langle \;,\;\rangle_{\Gamma}\) into \(\langle \;,\;\rangle_{m}\):
\begin{align}
\label{eq:Gamma-m-inner-product}
\langle f_{1},f_{2}\rangle_{\Gamma}
& = \sum_{\Gamma gP\in \Gamma \bs G/P} \frac{1}{|\Gamma_{gP}|} f_{1}(\Gamma gP) \bar{f_{2}(\Gamma gP)} \\
\nonumber
& = \sum_{\Gamma gP\in \Gamma \bs G/P} m(x) f_{1}(\Phi_{P}(x)) \bar{f_{2}(\Phi_{P}(x))} \\
\nonumber
& =\langle f_{1}\circ \Phi_{P}, f_{2}\circ \Phi_{P}\rangle_{m}.
\end{align}
For \(f_{1}=f_{2}=\one\), with \eqref{eq:Gamma-measure-quotient}, this gives
\begin{equation}
\label{eq:Gamma-measure-quotient-m}
|m| = \mu_{\Gamma}(\Gamma \bs G),\quad\text{hence}\quad
\varpi(x) = \varpi_{\Gamma}(\Phi_{P}(x)) \quad (x\in \scrX).
\end{equation}
By Theorem \ref{theorem:edges}, \(U_{\ell}(f\circ \Phi_{P}) = (T_{PaP}f)\circ \Phi_{P}\).
Together with Lemma \ref{lemma:Hecke-operator-adjoint}, for any two functions \(f_{1},f_{2}\) on \(\Gamma \bs G/P\), we get
\begin{align*}
\langle U_{\ell}(f_{1}\circ \Phi_{P}),f_{2}\circ \Phi_{P}\rangle_{m}
&=\langle (T_{PaP}f_{1})\circ \Phi_{P},f_{2}\circ \Phi_{P}\rangle_{m}\\
&=\langle (T_{PaP}f_{1}),f_{2}\rangle_{\Gamma}
=\langle f_{1},T_{Pa^{-1}P}f_{2}\rangle_{\Gamma}\\
&=\langle f_{1}\circ \Phi_{P},(T_{Pa^{-1}P}f_{2})\circ \Phi_{P}\rangle_{m}.
\end{align*}
Since \(\Phi_{P}\) is bijective, every function on the vertices is of the form \(f_{1}\circ \Phi_{P}\), so we conclude the formula for the adjoint:
 \(U_{\ell}^{*}(f_{2}\circ \Phi_{P})=(T_{Pa^{-1}P}f_{2})\circ \Phi_{P}\).
For the explicit shape, let \(F_{i}\), \(i=1,2\) be functions on the vertices.
Then,
\begin{align*}
\langle U_{\ell} F_{1},F_{2}\rangle_{m}
&=\sum_{x} m(x) \left(\sum_{y} w(x,y)F_{1}(y)\right)\bar{F_{2}(x)}\\
&=\sum_{y} F_{1}(y) \sum_{x} m(x) w(x,y)\bar{F_{2}(x)}\\
&=\sum_{y} m(y)\,F_{1}(y) \bar{\left(\frac{1}{m(y)}\sum_{x} m(x) w(x,y)F_{2}(x)\right)}.
\end{align*}
But also, this is equal to
\[
\langle F_{1},U_{\ell}^{*}F_{2}\rangle_{m} = \sum_{y} m(y) F_{1}(y) \bar{(U_{\ell}^{*}F_{2})(y)}.
\]
We conclude that
\[
(U_{\ell}^{*}F)(y) = \frac{1}{m(y)} \sum_{x} m(x)\, w(x,y) \, F(x).
\]
Thus, the adjoint sums over incoming edges \(x\to y\) with weights \(m(x)w(x,y)/m(y)\).

It remains to prove the coset decomposition.
Observe that for any element \(\omega\), conjugation gives \(\omega(rP)\omega^{-1} = (\omega r\omega^{-1})(\omega P\omega^{-1})\), so we seek an element \(\omega\) such that \(\omega P \omega^{-1}=P\).
So we need an element \(\omega\) normalizing \(P\).
Then, \(\omega(PaP)\omega^{-1}=P(\omega a \omega^{-1})P\).
To carry \(a\) to \(a^{-1}\), we can scale by \(\ell\), so we require \(\omega a \omega^{-1} = \ell a^{-1}\).
The following element meets those requirements.
Let
\[
\bfj = Ja = \m{0 & I_{n} \\ - \ell I_{n} & 0 },\quad
\bfj^{-1}=\m{0 & -\ell^{-1}I_{n} \\ I_{n} & 0 },\quad
\bfj^{2}=-\ell I_{2n}.
\]
Then, we have \(\bfj^{T}J\bfj=\ell J\), so \(\bfj\in G\) with multiplier \(\nu(\bfj)=\ell\).
Recall that \(\Lambda_{\bullet}=(\Lambda,a^{-1}\Lambda)\).
For a block vector \((x,y)\), we have \(\bfj(x,y)=(y,-\ell x)\).
Now let \(p=\tm{A & B \\ \ell C & D}\in P\).
Then,
\[
\bfj p \bfj^{-1} = \m{\ell C & D \\ - \ell A & - \ell B}\cdot \m{0 & - \ell^{-1}I_{n} \\ I_{n} & 0}
=\m{D & - C \\ - \ell B & A}.
\]
Since \(p\in K\), \(\det(p)\in \Z_{\ell}^{\times}\) and \(\nu(p)\in \Z_{\ell}^{\times}\), hence this computation shows that \(\bfj p \bfj^{-1}\in P\).
We conclude that \(\bfj P \bfj^{-1}\subset P\), so \(\bfj\) normalizes \(P\).
Since \(\bfj^{2}\) is central, the scalar cancels when conjugating by \(\bfj\), hence conjugation by \(\bfj\) is an involution.
Applying conjugation by \(\bfj\) to the inclusion then shows that \(\bfj P\bfj^{-1}=P\).
Now, conjugating \(a=\tm{\ell I_{n} & 0 \\ 0 & I_{n}}\) gives
\[
\bfj a \bfj^{-1} = \m{0 & I_{n} \\ - \ell^{2} I_{n} & 0 } \cdot \m{0 & -\ell^{-1}I_{n} \\ I_{n} &0} = \m{I_{n} & 0 \\ 0 & \ell I_{n}} = \ell a^{-1}.
\]
It follows that
\[
\ell^{-1}\bfj (PaP)\bfj^{-1}=\ell^{-1}(\bfj P\bfj^{-1} )(\bfj a \bfj^{-1}) (\bfj P\bfj^{-1})
=\ell^{-1} P (\ell a^{-1}) P = Pa^{-1}P.
\]
Consider the map
\[
\Psi:PaP/P \to P a^{-1}P/P,\quad
rP \mapsto \ell^{-1} \bfj r \bfj^{-1}P.
\]
It is well-defined, for \(p\in P\), \(\ell^{-1}\bfj(rp)\bfj^{-1}=(\ell^{-1}\bfj r \bfj^{-1})(\bfj p\bfj^{-1})\in \ell^{-1}\bfj r \bfj^{-1}P\).
It is easily seen to be a bijection, with inverse \(sP \mapsto \ell \bfj^{-1}s\bfj P\).
We now compute the images of the representatives of the coset decomposition.
Let \(S\in \rmSym_{n}(\kappa)\).
Since the coset \(M_{S}P\) does not depend on the lift \(S^{\circ}\), we can represent the coset \(M_{-S}P\) using the lift \(-S^{\circ}\), so that
\begin{align*}
M_{-S}P
& = \bfu(-S^{\circ})aP,\\
\bfu(-T)a
& = \m{I_{n} & -S^{\circ} \\ 0 & I_{n}} \m{\ell I_{n} & 0 \\ 0 & I_{n}}
 = \m{\ell I_{n} & -S^{\circ} \\ 0 & I_{n}}.
\end{align*}
Then we compute the image directly:
\[
\bfj \bfu(-S^{\circ})a = \m{0 & I_{n} \\ - \ell I_{n} & 0 } \m{\ell I_{n} &  -S^{\circ} \\ 0 & I_{n}} = \m{0 & I_{n} \\ -\ell^{2} I_{n} & \ell S^{\circ}}.
\]
Hence,
\begin{align*}
\ell^{-1} \bfj \bfu(-S^{\circ}) a \bfj^{-1}
& = \ell^{-1} \m{0 & I_{n} \\ -\ell^{2} I_{n} & \ell S^{\circ}} \cdot \m{0 & - \ell^{-1}I_{n} \\ I_{n} & 0}\\
& = \ell^{-1} \m{I_{n} & 0 \\ \ell S^{\circ} & \ell I_{n}}
 = N_{S}.
\end{align*}
Thus, \(\Psi(M_{-S}P)=N_{S}P\).
Since \(M_{-S}P\) is independent of the lift, the coset \(N_{S}P\) as well.
Since \(S\mapsto -S\) just permutes the elements of \(\rmSym_{n}(\kappa)\), this proves the decomposition.

(2)
We now deterrmine the stationary measure.
From the formula of the adjoint, take \(f\equiv 1\) on \(\Gamma \bs G/P\).
Then, \(f\circ \Phi_{P}=\one\) on the vertex set, so by (1),
\[
U_{\ell}^{*}\one = U_{\ell}^{*}(f\circ \Phi_{P}) = (T_{Pa^{-1}P}f)\circ \Phi_{P} = (df)\circ \Phi_{P} = d \one,
\]
since for the function \(f\equiv 1\), the function \(T_{Pa^{-1}P}f\) counts the number of cosets in the double coset \(Pa^{-1}P\), which is \(d\), as the disjoint union is indexed by \(\rmSym_{n}(\kappa)\).
On the other hand, we also have from (1) that
\[
(U_{\ell}^{*}\one)(y) = \frac{1}{m(y)} \sum_{x} m(x) w(x,y) =d.
\]
This identifies the stationary measure.

(3)
Forgetting the level, by \eqref{eq:Lagrangians-up-to-automorphisms}, The vertices in the fiber over \(b=[(A,\lambda)]\) correspond to orbits of the action of \(\Aut(A,\lambda)\) on \(\scrL(A,\lambda)\) (by \(u\cdot H = u(H)\)).
Let \(\Omega\) be an orbit, let \(H'\in \Omega\), and let \(x_{\Omega}=[(A,\lambda,H')]\).
By definition \ref{definition:levels}, the stabilizer of \(H'\) is
\[
\Aut(A,\lambda)_{H'}=\{u\in \Aut(A,\lambda) \mid u(H')=H'\} = \Aut(A,\lambda,H').
\]
The orbit-stabilizer theorem then gives \(|\Omega| \cdot |\Aut(A,\lambda,H')|= |\Aut(A,\lambda)|\).
Thus,
\[
m(x_{\Omega})= \frac{1}{|\Aut(A,\lambda,H')|}=\frac{|\Omega|}{|\Aut(A,\lambda)|}
=|\Omega|\cdot m_{K}(b).
\]
Now, summing over each vertex of the fiber \(\pi^{-1}(b)\), equivalently, over each orbit once, we get
\[
\sum_{x\in \pi^{-1}(b)} m(x) = \sum_{\Omega\in \Aut(A,\lambda)\bs \scrL(A,\lambda)} |\Omega|\cdot m_{K}(b)
=m_{K}(b) \cdot |\scrL(A,\lambda)|.
\]
By Theorem \ref{theorem:refined-graph}, \(\scrL(A,\lambda)\cong K/P\), so we obtain
\[
\sum_{x\in \pi^{-1}(b)}m(x)=[K:P]\cdot m_{K}(b),
\]
which proves the identity.

Finally, summing over \(b\),
\begin{align*}
|m|
& = \sum_{x\in \scrX_{n}(p,\ell)} m(x)
 = \sum_{b\in \rmSS_{n}(p)} \sum_{x\in \pi^{-1}(b)} m(x)\\
& = \sum_{b\in \rmSS_{n}(p)} [K:P]\cdot m_{K}(b)
 = [K:P]\cdot\sum_{b\in \rmSS_{n}(p)} m_{K}(b).
\end{align*}
This completes the proof.
\end{proof}

\subsection{Characters}

We need to parametrize our maximal split diagonal torus of matrices
\[
t = \rmop{diag}(x_{1},\ldots,x_{n},y_{1},\ldots,y_{n})\in G,\quad x_{i}y_{i} = \nu(t).
\]
The condition \(x_{i}y_{i}=\nu(t)\) follows from the similitude relation \(t^{T}Jt=\nu(t)J\).
It follows that the diagonal torus consists of matrices of the form
\[
t = \rmop{diag}(t_{1},\ldots,t_{n},ct_{1}^{-1},\ldots,ct_{n}^{-1})\in G.
\]

\begin{defn}
The maximal diagonal torus of \(\bfGSp_{2n}\) is the closed subgroup \(\bfA\subset \bfGSp_{2n}\) over \(\Q_{\ell}\) such that
\[
\bfA(R)=\left\{\m{D & 0 \\ 0 & cD^{-1}} \mid D=\rmop{diag}(t_{1},\ldots,t_{n}),\, t_{1},\ldots,t_{n},c\in R^{\times}\right\},
\]
for every commutative \(\Q_{\ell}\)-algebra \(R\).
We let \(A=\bfA(\Q_{\ell})\subset G\) and write \(t=\rmop{diag}(D,cD^{-1})\) for the elements of \(\bfA(R)\).
Thus, \(\bfA\cong \bfG_{m}^{n+1}\).
The maps
\[
t_{r}:\bfA \to \bfG_{m},\quad
t\mapsto t_{r} \;\;(1\leq r\leq n),\quad
c:\bfA \to \bfG_{m},\quad
t\mapsto c,
\]
are characters of \(\bfA\).
We write \(X^{*}(\bfA)\) for the character group of \(\bfA\), written multiplicatively.
\end{defn}

For diagonal matrices \(X,Y\in \GL_{n}(R)\), we have
\[
\rmop{diag}(X,Y)^{T}J\rmop{diag}(X,Y)=\m{0 & XY \\ - XY & 0},
\]
so \(\rmop{diag}(X,Y)\in \bfGSp_{2n}(R)\) if and only if \(XY=cI_{n}\) for some \(c\in R^{\times}\), and then the multiplier is \(\nu(\rmop{diag}(X,Y))=c\).
Hence, \(\bfA(R)\) is the group of diagonal matrices of \(\bfGSp_{2n}(R)\) and \(\nu(t)=c\) for \(t=\rmop{diag}(D,cD^{-1})\), and \(c=\nu|_{\bfA}\).
Now the map
\[
\bfA \to \bfG_{m}^{n+1},\quad
t\mapsto (t_{1}(t),\ldots, t_{n}(t),c(t)),
\]
is an isomorphism of group schemes over \(\Q_{\ell}\), so \(\bfA\) is an \((n+1)\)-dimensional \(\Q_{\ell}\)-split torus, and \(X^{*}(\bfA)\) is a free abelian group with basis \(t_{1},\ldots,t_{n},c\).
The element \(a=\tm{\ell I_{n} & 0 \\ 0 & I_{n}}\in A\) and \(t_{r}(a)=\ell\) for every \(r\), and \(c(a)=\ell\).
(See \cite[\S 8]{Borel1991}.)

\subsubsection*{Lie algebras and roots}

Let \(\Q_{\ell}[v]\) be the \(\Q_{\ell}\)-algebra of dual numbers, with \(v^{2}=0\).
For any closed subgroup scheme \(\bfH\subset \bfGL_{2n}\), its Lie algebra is \(\rmop{Lie}(\bfH)=\ker(\bfH(\Q_{\ell}[v]) \to \bfH(\Q_{\ell}))\), the kernel of the homomorphism induced by \(v\mapsto 0\).
For \(X\in \rmop{M}_{2n}(\Q_{\ell})\), the matrix \(I_{2n}+vX\) is invertible with inverse \(I_{2n}-vX\), and every element of \(\GL_{2n}(\Q_{\ell}[v])\) which reduces to \(I_{2n}\) is of this form for a unique \(X\).
We identify \(\rmop{Lie}(\bfGL_{2n})\) with \(\bf\rmop{M}_{2n}(\Q_{\ell})\) by \(I_{2n}+vX\mapsto X\).
Then,
\[
\rmop{Lie}(\bfH) = \{X\in \rmop{M}_{2n}(\Q_{\ell})\mid I_{2n}+vX\in \bfH(\Q_{\ell}[v])\}.
\]
The group \(\bfH(\Q_{\ell})\subset \bfH(\Q_{\ell}[v])\) acts on \(\rmop{Lie}(\bfH)\) by the adjoint representation, and \(h(I_{2n}+vX)h^{-1}=I_{2n}+vhXh^{-1}\):
\[
\rmop{Ad}(h):\rmLie(\bfH) \to \rmLie(\bfH),\quad
X\mapsto hXh^{-1}\quad (h\in \bfH(\Q_{\ell})).
\]
For a character \(\chi\) of \(\bfA\), we put
\[
\rmLie(\bfGSp_{2n})_{\chi} = \{X\in \rmLie(\bfGSp_{2n}) \mid \Ad(t)X = \chi(t)X ~\text{for all}~ t\in A\}.
\]
The \emph{roots} of \(\bfA\) in \(\bfGSp_{2n}\) are the nontrivial characters \(\chi\neq 1\) of \(\bfA\) for which the \emph{root space} is non-trivial.

We write
\begin{equation}
\label{eq:Lie-GSp}
\frakg
 = \left\{X = \m{A & B \\ C & \mu I_{n} - A^{T}}\mid A\in \rmop{M}_{n}(\Q_{\ell}),\, B,C\in \rmSym_{n}(\Q_{\ell}),\, \mu\in \Q_{\ell}\right\},
\end{equation}
a vector space of dimension \(n^{2}+n(n+1)+1=2n^{2}+n+1\).

The following lemma summarizes the Lie algebra and root data of \(\bfA\) in \(\bfGSp_{2n}\).
We state it formally for completeness.

\begin{lemma}
\label{lemma:Lie-GSp}
\begin{enumerate}[auto]
\item \(\rmLie(\bfGSp_{2n})=\frakg\), and \(\nu(I_{2n}+vX)=1+v\mu\) for \(X\in \frakg\) as in \eqref{eq:Lie-GSp}.
\item For \(t=\rmdiag(D,cD^{-1})\in A\) and \(X\in \frakg\) as in \eqref{eq:Lie-GSp},
\[
\Ad(t)X
=\m{D_{t}AD_{t}^{-1} & c^{-1}D_{t} B D_{t} \\ cD_{t}^{-1}CD_{t}^{-1} & \mu I_{n} - D_{t}^{-1}A^{T}D_{t}}.
\]
Thus, \(\Ad(t)\) maps
\[
a_{rs} \mapsto t_{r}t_{s}^{-1} a_{rs},\quad
b_{rs} \mapsto c^{-1}t_{r}t_{s} b_{rs},\quad
c_{rs} \mapsto ct_{r}^{-1}t_{s}^{-1} c_{rs},
\]
and does not change \(\mu\).

\item The centralizer of \(\bfA\) in \(\bfGSp_{2n}\) is \(\bfA\), hence \(\bfA\) is a maximal torus of \(\bfGSp_{2n}\), maximal \(\Q_{\ell}\)-split.

\item The roots of \(\bfA\) in \(\bfGSp_{2n}\) are the \(2n^{2}\) characters
\begin{equation}
\label{eq:roots}
t_{r}t_{s}^{-1}\;\;(r\neq s),\quad
c^{-1}t_{r}t_{s}\;\;(r\leq s),\quad
ct_{r}^{-1}t_{s}^{-1}\;\;(r\leq s),
\end{equation}
where \(1\leq r,s\leq n\).
Each root space has dimension \(1\), and the subspace of \(\frakg\) fixed by \(\Ad(A)\) is \(\rmLie(\bfA)\), of dimension \(n+1\).
\end{enumerate}
\end{lemma}

\section{Harmonic analysis and a spectral gap}
\label{section:7}

The random walk on \(\Gamma \bs G/P\) is given by the convolution operator obtained from the probability measure \(\mu_{PaP}\), whose convolution powers we shall see are the measures \(\mu_{Pa^{j}P}\).
This will let us study the powers of the operator \(T_{PaP}\) via the operators \(\tau(a^{j})\).

Let
\[
c_{n}(\ell) = [K:P] = \prod_{i=1}^{n} (\ell^{i}+1),\quad
\Xi_{j} = \ell^{-j/2} \left(1+j\frac{\ell-1}{\ell+1}\right) \quad (j\geq 0).
\]
Observe the special case \(\Xi_{1} = 2\sqrt{\ell}/(\ell+1)\).
The constant \(\Xi_{j}\), which depends on \(j\), comes from the \emph{Harish-Chandra \(\Xi\)-function} of \(\bfPGL_{2}(\Q_{\ell})\), which we denote simply by \(\Xi(x)\) for \(x\in \Q_{\ell}\):
\[
\Xi(x) = \Xi_{\bfPGL_{2}(\Q_{\ell})}\m{x & 0 \\ 0 & 1}.
\]
Then, the formula from \cite{Oh2002} gives
\[
\Xi(\ell^{j})=\ell^{-j/2} \left(\frac{j(\ell-1)+(\ell+1)}{\ell+1}\right)
=\ell^{-j/2} \left(1+\frac{j(\ell-1)}{\ell+1}\right)=\Xi_{j}.
\]

\subsection{Powers and fixed vectors}

For a subset \(X\subset G\) and \(j\geq 1\) we write \(X^{j}\) for the set of products of \(j\) elements of \(X\), we put \((PaP)^{0}=P\) and \((KaK)^{0}=K\).
Recall that from \eqref{eq:Hecke-operator-regular-representation} and our explicit decomposition \(PaP=\bigcup_{S} M_{S}P\), we have
\[
T_{PaP}f= \sum_{rP\in PaP/P} \tau(r) f = \sum_{S\in \rmSym_{n}(\kappa)} \tau(M_{S})f \quad (f\in \scrH^{P}).
\]

\begin{lemma}
\label{lemma:convolution-Cartan-power}
\begin{enumerate}[auto]
\item \emph{Convolution powers.}
For \(j\geq 1\), the \(j\)-th convolution power of \(\mu_{PaP}\) is
\[
\mu_{PaP}^{*j} = \mu_{Pa^{j}P}.
\]
Thus, for functions \(f_{1},f_{2}\) in \(\scrH^{P}\) and \(j\geq 0\), we have
\[
d^{-j}\, \langle T_{PaP}^{j} f_{1}, f_{2} \rangle_{\scrH} = \langle \tau(a^{j})f_{1},f_{2}\rangle_{\scrH}.
\]
\item \emph{Double cosets of \(P\).}
For \(j\geq 0\),
\[
(PaP)^{j} = Pa^{j}P = \coprod_{X} \bfu(X) a^{j}P,
\]
where \(X\) runs through a set of representatives of \(\rmSym_{n}(\Z_{\ell})/\rmSym_{n}(\ell^{j}\Z_{\ell})\).
So \(|Pa^{j}P/P|=d^{j}\).

\item \emph{Double cosets of \(K\).}
For \(j\geq 0\), we have \(Pa^{j}P \subset Ka^{j}K \subset (KaK)^{j}\), and the map
\[
Pa^{j}P/P \to Ka^{j}K/K,\quad
rP\mapsto rK,
\]
is injective.
\end{enumerate}
\end{lemma}

\begin{proof}
(1)
By Lemma \ref{lemma:decomposition-PaP}, \(PaP\) is the disjoint union of the \(d\) sets \(M_{S}P\), each of Haar measure \(1\).
By \eqref{eq:basic-convolution-rules}, \(\mu_{M_{S}P}=\delta_{M_{S}}\ast \mu_{P}\), and the normalization factor of \(d\) then gives
\[
\mu_{PaP} = \frac{1}{d}\sum_{S\in \rmSym_{n}(\kappa)} \delta_{M_{S}} \ast \mu_{P}.
\]
Since \(\mu_{P} \ast \mu_{PaP}=\mu_{PaP}\), by induction on \(j\), we get
\begin{align*}
\mu_{PaP}^{\ast j}
& = \frac{1}{d^{j}} \sum_{(S_{1},\ldots,S_{j})\in \rmSym_{n}(\kappa)^{j}} \delta_{M_{S_{1}}}\ast \cdots \ast \delta_{M_{S_{j}}} \ast \mu_{P}\\
& = \frac{1}{d^{j}} \sum_{(S_{1},\ldots,S_{j})\in \rmSym_{n}(\kappa)^{j}} \delta_{M_{S_{1}}\cdots M_{S_{j}}} \ast \mu_{P}.
\end{align*}
Since \(M_{S}=\bfu(S^{\circ})a\) and \(a\bfu(Y)=\bfu(\ell Y)a\), we get
\[
M_{S_{1}}M_{S_{2}} = \bfu(S_{1}^{\circ})a \bfu(S_{2}^{\circ})a=\bfu(S_{1}^{\circ})\bfu(\ell S_{2}^{\circ})a^{2}=\bfu(S_{1}^{\circ}+\ell S_{2}^{\circ})a^{2}.
\]
Thus, iterating, we get, with \(Y=\sum_{i=1}^{j} \ell^{i-1} S_{i}^{\circ}\in \rmSym_{n}(\Z_{\ell})\), \(\bfu(Y)\in P\),
\[
M_{S_{1}} \cdots M_{S_{j}} = \bfu(Y) a^{j}\in Pa^{j}P.
\]
Thus, by \eqref{eq:basic-convolution-rules},
\[
\mu_{PaP}^{\ast j} = \frac{1}{d^{j}} \sum_{(S_{1},\ldots,S_{j})\in \rmSym_{n}(\kappa)^{j}} \mu_{\bfu(Y)a^{j}P}.
\]
Thus, \(\mu_{PaP}^{\ast j}\) is a probability measure supported on \(Pa^{j}P\).
From \(\mu_{P} \ast \mu_{PaP}=\mu_{PaP}=\mu_{PaP}\ast \mu_{P}\), we see that \(\mu_{PaP}^{\ast j}\) is left and right \(P\)-invariant.
By the same uniqueness argument leading to \eqref{eq:left-right-average-measure}, it must be equal to \(\mu_{Pa^{j}P}\).
This proves the first claim.

For the second claim, for \(f\in \scrH^{P}\) and \(j\geq 1\), by \eqref{eq:left-right-average-measure} and \eqref{eq:basic-operators-rules},
\[
\bfM_{\Gamma}^{j} f = \tau(\mu_{PaP}^{\ast j})f
=\tau(\mu_{Pa^{j}P})f
=\tau(\mu_{P}\ast \delta_{a^{j}} \ast \mu_{P})f
=\tau(\mu_{P})\tau(a^{j}) \tau(\mu_{P})f.
\]
The averaging operator \(\tau(\mu_{P})=A_{P}\) is the orthogonal projection (self-adjoint) onto \(\scrH^{P}\), so if \(f\in \scrH^{P}\), then \(A_{P}f=f\).
Since \(\bfM_{\Gamma}^{j}=d^{-j} T_{PaP}^{j}f=\tau(\mu_{PaP})^{j}\),
\begin{align*}
d^{-j} \langle T_{PaP}^{j}f_{1},f_{2}\rangle_{\scrH}
& = \langle \bfM_{\Gamma}^{j}f_{1},f_{2}\rangle_{\scrH}
 = \langle \tau(\mu_{P})\tau(a^{j})\tau(\mu_{P})f_{1},f_{2}\rangle_{\scrH}\\
& = \langle A_{P}\tau(a^{j})A_{P}f_{1},f_{2}\rangle_{\scrH}
 = \langle \tau(a^{j})A_{P}f_{1},A_{P}^{*}f_{2}\rangle_{\scrH}\\
& = \langle \tau(a^{j})f_{1},f_{2}\rangle_{\scrH}.
\end{align*}
This completes the proof of (1).

(2)--(3)
For \(j=0\) this is clear.
Let \(j\geq 1\).
By Lemma \ref{lemma:decomposition-PaP}, \(PaP=\bigcup_{S} M_{S}P\).
Since \(PM_{S}P=PaP\) for every \(S\), as with the computation in (1), we see by induction on \(j\) that \((PaP)^{j}\) is the union of the cosets \(M_{S_{1}}\cdots M_{S_{j}}P\), and by the computations of (1), each of them is of the form \(\bfu(X)a^{j}P\) for some \(X\in \rmSym_{n}(\Z_{\ell})\).
Since \(\bfu(X)\in P\), this implies \((PaP)^{j}\subset Pa^{j}P\).
The reverse inclusion holds because \(a^{j}\in (PaP)^{j}\) and \((PaP)^{j}\) is stable under multiplication by \(P\) on the left and on the right.
So every coset of \(Pa^{j}P/P\) is of the form \(\bfu(X)a^{j}P\) with \(X\in\rmSym_{n}(\Z_{\ell})\), and conversely these cosets are contained in \(Pa^{j}P\).
The exact same argument with \(P\) replaced by \(K\) shows that \(Ka^{j}K\subset (KaK)^{j}\), because \(a^{j}\in (KaK)^{j}\) and \((KaK)^{j}\) is stable under multiplication by \(K\) on both sides, and \(Pa^{j}P\subset Ka^{j}K\) is clear since \(P\subset K\).

Now we prove the disjointness of cosets in the decomposition of \(Pa^{j}P\), and the injectivity of \(rP\mapsto rK\).
Let \(Q\) denote either \(P\) or \(K\).
Two cosets \(gQ=g'Q\) coincide if and only if \(g^{-1}g'\in Q\).
Let \(X,X'\in \rmSym_{n}(\Z_{\ell})\), and 
Then, the cosets \(\bfu(X)a^{j}Q=\bfu(X')a^{j}Q\) coincide if and only if \(a^{-j}\bfu(X'-X)a^{j}=\bfu(\ell^{-j}(X'-X))\in Q\).
Membership in \(Q=K\) means that \(\ell^{-j}(X'-X)\in \rmSym_{n}(\Z_{\ell})\).
But membership in \(P\) and \(K\) are the same, because the matrix already has lower-left block zero (hence also zero mod \(\ell\)).
Thus, the cosets \(\bfu(X)a^{j}P=\bfu(X')a^{j}P\) coincide if and only if \(X'-X\in \rmSym_{n}(\ell^{j}\Z_{\ell})\), if and only if \(\bfu(X)a^{j}K=\bfu(X')a^{j}K\), if and only if \(X\equiv X^{\prime} \pmod{\ell^{j}}\).
Thus, the cosets are indexed by \(\rmSym_{n}(\Z_{\ell})/\rmSym_{n}(\ell^{j}\Z_{\ell})\cong \rmSym_{n}(\Z/\ell^{j}\Z)\).
Hence, there are \(\ell^{j}\) possibilities per entry, and \(n(n+1)/2\) such possible entries, hence \(d^{j}\) distinct cosets.
This also directly implies injectivity of the map \(rP\mapsto rK\) by the above equivalence.
\end{proof}

Note that if \(k\) is a local field, and \(\bfG\) is a connected reductive algebraic group over \(k\), then the group \(\bfG(k)^{+}\) in \cite{Oh2002} is the subgroup of \(\bfG(k)\) generated by unipotent \(k\)-split subgroups.
The \(k\)-split unipotent subgroups \(\bfU\subset \bfGSp_{2n}\) all lie in \(\bfSp_{2n}\) because the character \(\nu\) is trivial on \(\bfU\), and conversely, every \(k\)-split unipotent subgroup of \(\bfSp_{2n}\) is a \(k\)-split unipotent subgroup of \(\bfGSp_{2n}\).
Thus, \(\bfGSp_{2n}(k)^{+}=\bfSp_{2n}(k)^{+}\).
Since \(\bfSp_{2n}\) is simply connected, almost \(k\)-simple and \(k\)-isotropic, by \cite[Theorem I.2.3.1(a)]{Margulis1991} (who refers to \cite{PrasadRaghunathan1985}), we get \(\bfSp_{2n}(k)^{+}=\bfSp_{2n}(k)\).
Thus, \(G^{+} = \ker(\nu)=\bfSp_{2n}(\Q_{\ell})\).
In full generality, this is the Kneser--Tits problem.
Of course, in our case, this is also follows from the fact that the symplectic group is generated by symplectic transvections (e.g., \cite[Chapter III, Theorem 3.25, p.~139]{Artin1957} or \cite[\S 2.1]{OMeara1978}).
Let \(\scrH_{0}\) denote the orthogonal complement of \(\scrH^{G^{+}}\) in \(\scrH\), so that \(\scrH=\scrH_{0}\oplus \scrH^{G^{+}}\), and we let \(\scrH_{0}^{P}=\scrH^{P}\cap \scrH_{0}\).

We identify \(G^{+}\)-invariant vectors.

\begin{lemma}[\(G^{+}\)-fixed vectors]
\label{lemma:invariant-vectors}
\begin{enumerate}[auto]
\item \(G=\Gamma G^{+}P\).
\item \(\scrH^{P} \cap \scrH^{G^{+}}=\C \one\).
\item \((\tau,\scrH_{0})\) is a subrepresentation of \((\tau,\scrH)\)  without nonzero \(G^{+}\)-invariant vectors.
Moreover,
\begin{align*}
\scrH^{P} \cap \scrH_{0}
& = \{f\in \scrH^{P} \mid \langle f,\one\rangle_{\scrH} = 0\},\\
\langle f,\one\rangle_{\Gamma}
& = \langle f,\one\rangle_{\scrH}
 = \sum_{\Gamma z \in \Gamma \bs G/P} \frac{f(\Gamma z)}{|\Gamma_{z}|}.
\end{align*}
and this subspace is stable under \(T_{PcP}\) for every \(c\in G\).
\end{enumerate}
\end{lemma}

\begin{proof}
(1)
Let \(g\in G\) and write \(\nu(g)=\ell^{i}c\) with \(i\in\Z\) and \(c\in \Z_{\ell}^{\times}\).
By Lemma \ref{lemma:strong-approximation}, there exists \(\eta\in \Gamma\) with \(\nu(\eta)=\ell^{i}\).
Then, \(\nu(\eta^{-1}g)=c\), which removes the valuation of the multiplier.
Let \(k_{c} = \tm{cI_{n} & 0 \\ 0 &I_{n}}\in P\), so that \(k_{c}^{T}Jk_{c}=cJ\), hence \(k_{c}\) has multiplier \(\nu(k_{c})=c\).
Since \(c\) is a unit, we get \(k_{c}\in K\).
Since also \(k_{c}\) commutes with \(a=\tm{\ell I_{n} & 0 \\ 0 & I_{n}}\), we get \(ak_{c}a^{-1}=k_{c}\in K\), hence \(k_{c}\in K\cap a^{-1}Ka=P\) by Proposition \ref{proposition:lattices-chains-to-orbits}.
So let \(h=\eta^{-1}g k_{c}^{-1}\), then \(\nu(h)=1\), so \(h\in G^{+}\), hence \(g=\eta hk_{c} \in \Gamma G^{+}P\).

Let \(\xi\in \scrH^{P}\cap \scrH^{G^{+}}\), which we represent by a function constant on the sets \(\Gamma gP\).
For \(h\in G^{+}\), we have \(\tau(h)\xi=\xi\), so \(\xi(\Gamma gh)=\xi(\Gamma g)\) almost everywhere, and since \(\xi\) is locally constant, they must agree everywhere, so \(\xi(\Gamma gh)=\xi(\Gamma g)\) for all \(g\in G\) and \(h\in G^{+}\).
For \(g=\eta h k_{c}\) as in (1), we have
\[
\xi(\Gamma g)= \xi(\Gamma \eta hk_{c}) = \xi(\Gamma hk_{c}) = \xi(\Gamma h) = \xi(\Gamma).
\]
Thus \(\xi\) is constant.

(3)
Since \(G^{+}=\ker(\nu)\), it is normal in \(G\), so \(\scrH^{G^{+}}\) is \(\tau(G)\)-invariant:
for \(\xi\in \scrH^{G^{+}}\), \(g\in G\), \(h\in G^{+}\), we have \(\tau(h)\tau(g)\xi=\tau(g)\tau(g^{-1}hg)\xi=\tau(g)\xi\), since \(g^{-1}hg\in G^{+}\).
since \(\tau\) is unitary, the complement \(\scrH_{0}\) is also invariant, and \(\tau(G)\) preserves the decomposition \(\scrH=\scrH^{G^{+}}\oplus \scrH_{0}\), and the orthogonal projection \(\bfp\) onto \(\scrH^{G^{+}}\) commutes with \(\tau(G)\).
Let \(\xi\in \scrH^{P}\) and \(q\in P\).
Then, \(\tau(q)\bfp \xi = \bfp \tau(q) \xi = \bfp \xi\).
Thus, \(\bfp \xi\in \scrH^{G^{+}}\cap \scrH^{P}\) is fixed by \(P\) and by \(G^{+}\).
Thus, \(\bfp\xi\) is constant, \(\bfp \xi= \alpha \one\) for some \(\alpha\in \C\).
Since \(\xi-\bfp \xi\in \scrH_{0}=(\scrH^{G^{+}})^{\perp}\), it is also orthogonal to \(\one\).
Thus, \(\langle (\xi-\bfp \xi),\one\rangle_{\scrH} = 0\), and therefore,
\[
\langle \xi,\one\rangle_{\scrH} = \langle \bfp \xi,\one\rangle_{\scrH}= \alpha \langle \one, \one\rangle_{\scrH} = \alpha\,\mu_{\Gamma}(\Gamma \bs G).
\]
Thus,
\[
\bfp \xi = \frac{\langle \xi,\one\rangle_{\scrH}}{\mu_{\Gamma}(\Gamma \bs G)}\, \one.
\]
It follows that for \(\xi\in \scrH^{P}\),
\[
\xi\in \scrH_{0} 
\quad\Leftrightarrow\quad
\bfp \xi =0
\quad\Leftrightarrow\quad
\langle \xi,\one\rangle_{\scrH}=0.
\]
This proves the description of \(\scrH^{P}\cap \scrH_{0}\).

For the last claim, let \(f\in \scrH^{P}\cap \scrH_{0}\) and \(c\in G\).
Then, \(T_{PcP}f\in \scrH^{P}\) by construction, and from the expression \(T_{PcP} f = \sum_{rP\in PcP/P} \tau(r)f\), every term \(\tau(r)f\in \scrH_{0}\) since \(f\in \scrH_{0}\).
Therefore, the sum is in \(\scrH_{0}\), hence \(T_{PcP}f\in \scrH^{P}\cap \scrH_{0}\).
\end{proof}

\subsection{Uniform pointwise bounds for matrix coefficients}

In order to apply Oh's theorem \cite[Theorem 1.1]{Oh2002}, we need to choose a \emph{strongly orthogonal} system of positive roots.
Recall that \(\bfGSp_{2n}\) is a connected, reductive, split group over \(\Q_{\ell}\), \(G=\bfGSp_{2n}(\Q_{\ell})\), \(G^{+}=\bfSp_{2n}(\Q_{\ell})\).

\subsubsection*{The roots}

We now match our notation to \cite{Oh2002}.
Recall Lemma \ref{lemma:Lie-GSp}.
A root \(\chi\) of a maximal \(\Q_{\ell}\)-split torus is multipliable if \(\chi^{2}\) is also a root, and nonmultipliable otherwise (see \cite[\S 2.1]{BorelTits1965}).
The roots are all nonmultipliable, so we let \(\Phi\) be this set of (nonmultipliable) roots \eqref{eq:roots}, which coincides with the set \(\Phi\) in \cite{Oh2002}.
Thus,
\[
\Phi=\{t_{r}t_{s}^{-1}\;(r\neq s)\}\cup
\{c^{-1}t_{r}t_{s}\;(r\leq s),\}\cup
\{ct_{r}^{-1}t_{s}^{-1}\;(r\leq s)\}\subset X^{*}(\bfA)
\]
\((1\leq r,s\leq n)\).
Now let \(\Phi^{+}\) be the set of the roots \(t_{r}^{-1}t_{s}\) for \(r<s\) and \(ct_{r}^{-1} t_{s}^{-1}\) for \(r\leq s\):
\[
\Phi^{+}=\{t_{r}t_{s}^{-1}\;(r< s)\}\cup
\{ct_{r}^{-1}t_{s}^{-1}\;(r\leq s)\}
\quad (1\leq r,s\leq n) .
\]
Since \(\bfGSp_{2n}\) is split and \(\bfA\) is maximal, these are also the absolute roots.
These choices agree with those from \cite[(3.9)]{KnightyLi2019} (where additive notation is used).
Here we denote the characters by \(c,t_{1},\ldots,t_{n}\) multiplicatively, and in \cite{KnightyLi2019}, they are \(e_{0},e_{1},\ldots,e_{n}\).
Then, the simple roots are
\[
\alpha_{i} = t_{i}^{-1} t_{i+1} \;\;(1\leq i\leq n-1),\quad
\alpha_{n} = c t_{n}^{-2}.
\]
In the notation of \cite[\S 2.1]{Oh2002}, with \(\ell\) as uniformizer, since every character of \(\bfA\) takes values in \(\ell^{\Z}\) on \(a^{j}\), and
\[
\alpha_{i}(a^{j})=1\quad(1\leq i<n),\quad
\alpha_{n}(a^{j})=\ell^{-j},
\]
we have \(a^{j}\in A^{+}\) for every \(j\geq 0\).

\subsubsection*{The strongly orthogonal system}

Recall (see \cite[\S 3.3, Definnition]{Oh2002}) that two distinct positive roots \(\alpha,\beta\) are \emph{strongly orthogonal} if neither \(\alpha\beta\) nor \(\alpha\beta^{-1}\) is a root.
A strongly orthogonal system of \(\Phi\) is a subset of \(\Phi^{+}\) such that distinct positive roots are pairwise strongly orthogonal.
Put
\[
\gamma_{i}=c t_{i}^{-2} \in \Phi^{+} \quad (1\leq i\leq n).
\]
For \(i\neq k\), neither \(\gamma_{i}\gamma_{k} = c^{2} t_{i}^{-2}t_{k}^{-2}\) nor \(\gamma_{i} \gamma_{k}^{-1}=t_{i}^{-2}t_{k}^{2}\) is a root, so the set \(\{\gamma_{1},\ldots,\gamma_{n}\}\) is a strongly orthogonal system.
Moreover,
\[
\gamma_{i}(a^{j}) = \ell^{j} \ell^{-2j} = \ell^{-j}
\]
for every \(i\).

We can now obtain the matrix coefficients estimates.
Recall that a vector \(v\) is \(K\)-finite if its \(K\)-span is finite dimensional (for a unitary representation).

\begin{theorem}[H. Oh]
\label{theorem:Oh}
Let \(n\geq 2\) and let \((\varrho,\calV)\) be a unitary representation of \(G=\bfGSp_{2n}(\Q_{\ell})\) without nonzero \(\bfSp_{2n}(\Q_{\ell})\)-invariant vectors.
Let \(v,w\in \calV\) be \(K\)-finite unit vectors, with \(\delta_{v},\delta_{w}\) for the dimensions of the \(\varrho(K)\)-spans.
Then, for every \(j\geq 0\),
\[
|\langle \varrho(a^{j})v,w\rangle| \leq (\delta_{v}\,\delta_{w})^{1/2}\, \Xi_{j}^{n}.
\]
\end{theorem}

\begin{proof}
Since \(G\) is split, \(\Omega=\{e\}\) in \cite[Theorem 1.1]{Oh2002} (see \cite[\S 2.1, Remark (2)]{Oh2002} which gives the Cartan decomposition \(G=KA^{+}K\) for split groups, or \cite[\S 1]{Oh2002a}).

Thus, in \cite[Theorem 1.1]{Oh2002}, there is no factor \([K:K\cap dKd^{-1}]\).
Then, each all factors in the product over \(\scrS\) in \cite[Theorem 1.1]{Oh2002} are the same:
\[
\prod_{\gamma\in \scrS} \Xi_{\bfPGL_{2}(\Q_{\ell})}(\gamma(a^{j}))
=\Xi_{\bfPGL_{2}(\Q_{\ell})}(\ell^{-j})^{n}.
\]
But since \(\rmdiag(\ell^{-j},1)=\ell^{-i}\rmdiag(1,\ell^{i})\), \(\rmdiag(\ell^{-j},1)\) has the same class in \(\bfPGL_{2}(\Q_{\ell})\) as \(\rmdiag(1,\ell^{i})\), it follows that \(\Xi_{-j}=\Xi_{\bfPGL_{2}(\Q_{\ell})}(\ell^{-j})=\Xi_{\bfPGL_{2}(\Q_{\ell})}(\ell^{j})=\Xi_{j}\).
This completes the proof.
\end{proof}

\subsection{Spectral gap and mixing on \(\Gamma \bs G/P\)}

We work on \(\Gamma \bs G/P\).
On \(\scrH^{P}\), the inner product with respect to the measure \(\varpi_{\Gamma}\) is \(\mu_{\Gamma}(\Gamma \bs G)^{-1}\langle \;,\;\rangle_{\Gamma}\) by \eqref{eq:weighted-inner-product}, so adjoints and operator norms coincide for both.
For functions \(f_{1}\), \(f_{2}\) on \(\Gamma \bs G/P\), put
\[
\langle f_{1}, f_{2} \rangle_{\varpi_{\Gamma}}
=\int_{\Gamma \bs G/P} f_{1} \bar{f_{2}} \, d\varpi_{\Gamma}
=\frac{\langle f_{1},f_{2}\rangle_{\Gamma}}{\mu_{\Gamma}(\Gamma \bs G)},\quad
\|f_{i}\|_{\varpi_{\Gamma}} = \langle f_{i},f_{i} \rangle_{\varpi_{\Gamma}}^{1/2}.
\]
(The second identity is \eqref{eq:weighted-inner-product}.)
So \(\langle \;,\;\rangle_{\Gamma}\) and \(\langle\;,\;\rangle_{\varpi_{\Gamma}}\) give the same adjoints and norms of operators on \(\scrH^{P}\).

\subsubsection*{Random walks on \(\Gamma \bs G/P\)}

Let \(Y=\Gamma \bs G/P\).
This is a finite set.
For a finite positive measure \(\zeta\) on \(Y\), we write \(\zeta(\Gamma z)\), \(z\in G/P\), for the mass of the point \(\Gamma z\), and \(\delta_{\Gamma z}\) is the point mass at \(\Gamma z\).
For a finite positive measure \(\zeta\), we write \(\zeta_{\Gamma}=\zeta/\varpi_{\Gamma}\) for the density of \(\zeta\) with respect to \(\varpi_{\Gamma}\), i.e., the map \(\Gamma z \mapsto \zeta(\Gamma z)/\varpi_{\Gamma}(\Gamma z)\).
Thus, \(\int_{\Gamma \bs G/P} f\, d\zeta = \langle f, \zeta_{\Gamma} \rangle_{\varpi_{\Gamma}}\) for \(f:\Gamma \bs G/P\to\C\).
Let \(\zeta\) be a probability measure on \(Y\), and let \(\omega\) be a left \(P\)-invariant probability measure \(\omega\) on \(G\).
Then, \(\tau(\omega)\) maps \(\scrH^{P}\) to itself because \(\tau(\omega)=\tau(\mu_{P}\ast \omega)=A_{P}\tau(\omega)\) by \eqref{eq:basic-operators-rules}.
And by \eqref{eq:averaging-operator-measure}, maps nonnegative functions to nonnegative functions, and \(\one\) to \(\one\).
We define the convolution \(\zeta\ast \omega\) to be the unique measure on \(\Gamma \bs G/P\) such that
\begin{equation}
\label{eq:RW-convolution-def}
\int_{Y} f\, d(\zeta\ast \omega) = \int_{Y} \tau(\omega) f \, d\zeta \quad (f\in \scrH^{P}).
\end{equation}
In particular, by \eqref{eq:averaging-operator-measure}, \(\delta_{\Gamma gP}\ast \omega\) is the pushforward of \(\omega\) under the map \(h\mapsto \Gamma ghP\), and by \eqref{eq:basic-operators-rules}, \((\zeta\ast\omega)\ast \omega'=\zeta\ast(\omega\ast\omega')\) if \(\omega'\) is also a probability measure which is left \(P\)-invariant.

The \emph{random walk on \(\Gamma \bs G/P\)} is given by \(\zeta\mapsto \zeta\ast \mu_{PaP}\), moving from \(\Gamma gP\) to \(\Gamma grP\), where \(rP\) is chosen uniformly in \(PaP/P\), and the transition operator is \(\tau(\mu_{PaP})|_{\scrH^{P}}=\bfM_{\Gamma}\).
The measure after \(j\) steps is \(\zeta\ast \mu_{PaP}^{\ast j}=\zeta\ast \mu_{Pa^{j}P}\) by Lemma \ref{lemma:convolution-Cartan-power}.
Note that \(\mu_{PaP}^{\ast 0}=\mu_{P}\) by definition.
By \eqref{eq:RW-convolution-def} and \eqref{eq:basic-operators-rules},
\begin{equation}
\label{eq:RW-Markov-operator}
\int_{Y} f\, d(\zeta\ast \mu_{PaP}^{\ast j}) = \int_{Y} \bfM_{\Gamma}^{j} f \, d\zeta \quad (f\in \scrH^{P},\, j\geq 0).
\end{equation}
The measure \(\varpi_{\Gamma}\) is stationary, i.e., \(\varpi_{\Gamma} \ast \mu_{PaP}=\varpi_{\Gamma}\).
By \eqref{eq:weighted-inner-product},
\[
\int_{Y} \bfM_{\Gamma} f \, d\varpi_{\Gamma} = \frac{1}{\mu(\Gamma \bs G)}\langle \bfM_{\Gamma} f,\one\rangle_{\Gamma}
=\frac{1}{\mu_{\Gamma}(\Gamma \bs G)} \langle f, \bfM_{\Gamma}^{\ast}\one\rangle_{\Gamma},
\]
and \(\bfM_{\Gamma}^{\ast}\one=\one\).

\begin{theorem}[Spectral gap and mixing on \(\Gamma \bs G/P\)]
\label{theorem:spectral-gap-G}
\begin{enumerate}[auto]
\item \emph{Powers and spherical averages.}
The operators \(T_{PaP}\) and \(T_{Pa^{-1}P}\) on \(\scrH^{P}\) are adjoint to each other.
They each map \(\one\) to \(d\cdot \one\), and \(\scrH_{0}^{P}\) into itself.
For every \(j\geq 0\),
\[
\lVert d^{-j} T_{PaP}^{j} |_{\scrH_{0}^{P}}\rVert 
=\lVert d^{-j} T_{Pa^{-1}P}^{j} |_{\scrH_{0}^{P}}\rVert 
\leq c_{n}(\ell) \, \Xi_{j}^{n},
\]
that is,
\[
\lVert \bfM_{\Gamma}^{j}|_{\scrH_{0}^{P}}\rVert\leq c_{n}(\ell)\Xi_{j}^{n}.
\]

\item \emph{Eigenvalues.}
The eigenvalue \(d\) of \(T_{PaP}\) on \(\scrH^{P}\) has algebraic multiplicity \(1\), and every other eigenvalue \(\theta\in\C\) of \(T_{PaP}\) satisfies
\[
|\theta| \leq d \cdot \ell^{-n/2} = \ell^{n^{2}/2}.
\]

\item \emph{Mixing.}
For every probability measure \(\zeta\) on \(\Gamma \bs G/P\) and every \(j\geq 0\),
\[
\bigl\|(\zeta \ast \mu_{PaP}^{\ast j})_{\Gamma}-\one\bigr\|_{\varpi_{\Gamma}} \leq 
 c_{n}(\ell) \, \Xi_{j}^{n} \, \|\zeta_{\Gamma}- \one\|_{\varpi_{\Gamma}}.
\]
As a consequence,
\[
\sum_{\Gamma z\in \Gamma \bs G/P} |(\zeta \ast \mu_{PaP}^{\ast j})(\Gamma z)-\varpi_{\Gamma}(\Gamma z)| \leq c_{n}(\ell) \, \Xi_{j}^{n} \, \left( \sum_{\Gamma z \in \Gamma \bs G/P} \frac{\zeta(\Gamma z)^{2}}{\varpi_{\Gamma}(\Gamma z)}-1\right)^{1/2}.
\]
In particular, \(\varpi_{\Gamma}\) is the unique stationary probability measure of the random walk on \(\Gamma \bs G/P\).

\item \emph{Connectivity.}
There exists an integer \(j_{0}\) such that \(G=\Gamma g P a^{j}P\) for every \(g\in G\) and every \(j\geq j_{0}\).
\end{enumerate}
\end{theorem}

\begin{proof}
(1)
We already know that the two operators are adjoint by Lemm \ref{lemma:Hecke-operator-adjoint}.
They map \(\one\) to \(d\cdot\one\) because \(|PaP/P|=|Pa^{-1}P/P|=d\) by Lemma \ref{lemma:Hecke-operator-adjoint} and Lemma \ref{lemma:decomposition-PaP}.
The space \(\scrH_{0}^{P}=\scrH_{0} \cap \scrH^{P}\) is stable under both Hecke operators by Lemma \ref{lemma:invariant-vectors}.
Let \(f_{i}\in \scrH_{0}^{P}\) be unit vectors, \(i=1,2\) of \(\scrH\).
The representation \(\tau\) defines a representation of \(G\) on \(\scrH_{0}\) without \(G^{+}\)-invariant vectors.
We may therefore apply Theorem \ref{theorem:Oh}.
Since the vectors \(f_{i}\) are \(P\)-invariant, the map \(\rmop{Ind}_{P}^{K}(\one_{P}))\cong \C[K/P] \to V_{i}\), \([kP]\mapsto \tau(k)f_{i}\) is surjective, so the span of \(\tau(K)f_{i}\) has dimension at most \([K:P]=c_{n}(\ell)\).
Thus, Theorem \ref{theorem:Oh} yields
\[
\bigl|\langle d^{-j} T_{PaP}^{j} f_{1}, f_{2} \rangle_{\scrH} \bigr|
=\bigl|\langle \tau(a^{j}) f_{1}, f_{2} \rangle_{\scrH} \bigr| \leq c_{n}(\ell) \, \Xi_{j}^{n}.
\]
Since \(\scrH_{0}^{P}\) is stable under \(T_{PcP}\) by Lemma \ref{lemma:invariant-vectors}, taking the supremum over \(f_{2}\) yields the bound for \(T_{PaP}\), and similarly we get it for \(T_{Pa^{-1}P}\).

(2)
Let \(\bfB=\bfM_{\Gamma}|_{\scrH_{0}^{P}}\).
If \(\theta'\) is an eigenvalue of \(\bfG\), then by (1), \(|\theta'|^{j}\leq c_{n}(\ell) \, \Xi_{j}^{n}\) for all \(j\geq 1\).
Therefore, by the spectral radius formula,
\[
|\theta'| \leq \lim_{j\to\infty} c_{n}(\ell)^{1/j} \ell^{-n/2} \left(1+j\frac{\ell-1}{\ell+1}\right)^{n/j} = \ell^{-n/2}<1.
\]
We have a decomposition \(\scrH^{P}=\C \one \oplus \scrH_{0}^{P}\) which is stable under \(\bfM_{\Gamma}\), and \(\bfM_{\Gamma}\one=\one\), so the characteristic polynomials of \(\bfM_{\Gamma}\) and \(\bfB\) in the indeterminate \(X\) satisfy
\[
\det(X - \bfM_{\Gamma}) = (X-1) \cdot \det(X-\bfB), \quad \det(1-\bfB)\neq 0,
\]
because \(1\) is not an eigenvalue of \(\bfB\) by the eigenvalue bound.
So the algebraic multiplicity is one.
Since \(T_{PaP}|_{\scrH_{0}^{P}}=d\cdot \bfM_{\Gamma}|_{\scrH_{0}^{P}}\) and \(d=\ell^{n(n+1)/2}\).

(3)
Let \(\zeta_{\Gamma} =\zeta/\varpi_{\Gamma}\), and recall that \(\int_{\Gamma \bs G/P} f\, d\zeta = \langle f, \zeta_{\Gamma} \rangle_{\varpi_{\Gamma}}\) for \(f\in \scrH^{P}\).
For \(f\in \scrH^{P}\), we have by \eqref{eq:RW-Markov-operator},
\begin{align*}
\langle f,(\zeta \ast \mu_{PaP}^{\ast j})_{\Gamma}\rangle_{\varpi_{\Gamma}}
& = \int_{\Gamma \bs G/P} f \, d(\zeta\ast \mu_{PaP}^{\ast j})
 = \int_{\Gamma \bs G/P} \bfM_{\Gamma}^{j} f \, d\zeta\\
& = \langle \bfM_{\Gamma}^{j}f,\zeta_{\Gamma}\rangle_{\varpi_{\Gamma}}
 = \langle f,(\bfM_{\Gamma}^{*})^{j}\zeta_{\Gamma}\rangle_{\varpi_{\Gamma}}.
\end{align*}
Since this holds for all \(f\in \scrH^{P}\) and both \((\zeta\ast \mu_{PaP}^{\ast j})_{\Gamma}\) and \((\bfM_{\Gamma}^{*})^{j}\zeta_{\Gamma}\) belong to \(\scrH^{P}\), we may pick \(f=(\zeta\ast \mu_{PaP}^{\ast j})_{\Gamma}-(\bfM_{\Gamma}^{*})^{j}\zeta_{\Gamma}\) to obtain \(\|(\zeta\ast \mu_{PaP}^{\ast j})_{\Gamma}-(\bfM_{\Gamma}^{*})^{j}\zeta_{\Gamma}\|_{\varpi_{\Gamma}}^{2}=0\), hence \((\zeta\ast \mu_{PaP}^{\ast j})_{\Gamma}=(\bfM_{\Gamma}^{*})^{j}\zeta_{\Gamma}\).
Since \(\bfM_{\Gamma}^{*}\one=\one\), we get
\[
(\zeta\ast \mu_{PaP}^{\ast j})_{\Gamma} - \one
=(\bfM_{\Gamma}^{*})^{j}(\zeta_{\Gamma}-\one).
\]
But \(\langle \zeta_{\Gamma},\one\rangle_{\varpi_{\Gamma}}=1\) since \(\zeta\) is a probability measure.
Since \(\varpi_{\Gamma}\) is also a probability measure, we have \(\langle \one,\one\rangle_{\varpi_{\Gamma}}=1\), hence we conclude \(\langle \zeta_{\Gamma}-\one,\one\rangle_{\varpi_{\Gamma}}=0\).
Since \(\langle\;,\;\rangle_{\Gamma}=\mu(\Gamma \bs G)\cdot \langle\;,\;\rangle_{\varpi_{\Gamma}}\), we get \(\langle \zeta_{\Gamma}-\one,\one\rangle_{\Gamma}=0\).
Since \(\zeta_{\Gamma}-\one\in \scrH^{P}\), by Lemma \ref{lemma:invariant-vectors}, we get \(\zeta_{\Gamma}-\one\in\scrH_{0}^{P}\).
By (1),
\[
\|(\bfM_{\Gamma}^{*})^{j}(\zeta_{\Gamma}-\one)\|_{\varpi_{\Gamma}} 
\leq\bigl\|(\bfM_{\Gamma}^{*})^{j}|_{\scrH_{0}^{P}}\bigr\|\cdot\|\zeta_{\Gamma}-\one\|_{\varpi_{\Gamma}} 
\leq c_{n}(\ell) \, \Xi_{j}^{n} \, \|\zeta_{\Gamma}-\one\|_{\varpi_{\Gamma}}.
\]
This completes the proof of the first part of (3).
The second inequality follows from Cauchy-Schwarz, expanding the square, and (1):
\begin{align*}
\sum_{\Gamma z\in \Gamma \bs G/P}& |(\zeta \ast \mu_{PaP}^{\ast j})(\Gamma z)-\varpi_{\Gamma}(\Gamma z)| \\
&=\int_{\Gamma \bs G/P} |(\zeta \ast \mu_{PaP}^{\ast j})_{\Gamma}-\one|\, d\varpi_{\Gamma}\\
&\leq \|(\zeta \ast \mu_{PaP}^{\ast j})_{\Gamma}-\one\|_{\varpi_{\Gamma}}\\
&\leq c_{n}(\ell)\Xi_{j}^{n}\,\|\zeta _{\Gamma}-\one\|_{\varpi_{\Gamma}}\\
&= c_{n}(\ell) \, \Xi_{j}^{n} \, \left( \sum_{\Gamma z \in \Gamma \bs G/P} \frac{\zeta(\Gamma z)^{2}}{\varpi_{\Gamma}(\Gamma z)}-1\right)^{1/2}.
\end{align*}
We already know that \(\varpi_{\Gamma}\) is stationary.
Let \(\zeta\) be stationary, so that \(\zeta \ast \mu_{PaP}^{\ast j}=\zeta\) for \(j\geq 0\).
Then we just let \(j\to\infty\), or use the mixing bound:
\[
\|\zeta_{\Gamma}-\one\|_{\varpi_{\Gamma}}\leq 
c_{n}(\ell) \, \Xi_{j}^{n} \, \|\zeta_{\Gamma}-\one\|_{\varpi_{\Gamma}} \xto[j\to\infty]{}0.
\]
Thus, \(\zeta_{\Gamma}=\one\), i.e., \(\zeta=\varpi_{\Gamma}\).

(4)
Let \(g\in G\) and \(j\geq 1\).
Let \(\zeta_{j}\) be the law of the random walk after \(j\) steps, starting at \(x=\Gamma gP\).
Let \(y=\Gamma g_{1}P\).
Put \(\omega_{j}=\mu_{Pa^{j}P}\), so that \(\zeta_{j}=\delta_{\Gamma gP} \ast \omega_{j}\), which is the pushfoward of \(\omega_{j}\) under the map \(q_{g}:h\mapsto \Gamma ghP\).
Thus, \(\zeta_{j}(\{y\})>0\) if and only if \(\omega_{j}(q_{g}^{-1}(\{y\}))>0\).
Now, \(\omega_{j}=\mu_{Pa^{j}P}=\mu(Pa^{j}P)^{-1}\mu|_{Pa^{j}P}\), so
\begin{align*}
\zeta_{j}(\{y\})
 = \frac{\mu(Pa^{j}P\cap q_{g}^{-1}(\{y\}))}{\mu(Pa^{j}P)}
 = \frac{\mu(\{ h\in Pa^{j}P \mid \Gamma ghP = \Gamma g_{1}P\})}{\mu(Pa^{j}P)}.
\end{align*}
Thus, \(\zeta_{j}(\{y\})>0\) if and only if \(\mu(F_{y})>0\), where we write \(F_{y}=\{ h\in Pa^{j}P \mid \Gamma ghP = \Gamma g_{1}P\}\).
Equivalently, \(F_{y}\neq \emptyset\), for if \(h\in F_{y}\), then by \(P\)-invariant, we have a whole open set \(hP\subset F_{y}\), and \(\mu(F_{y})\geq \mu(hP)=\mu(P)=1\).
Since \(\Gamma ghP=\Gamma g_{1}P\) means precisely that \(g_{1}\in \Gamma ghP\), we get that \(\zeta_{j}(\{y\})>0\) if and only if \(F_{y}\neq \emptyset\), if and only if there exists \(h\in Pa^{j}P\) such that \(g_{1} \in \Gamma ghP\), i.e., \(g_{1}\in \bigcup_{h\in Pa^{j}P} \Gamma ghP=\Gamma gPa^{j}P\).
By (3), \(|\zeta_{j}(y)-\varpi_{\Gamma}(y)|\to 0\) as \(j\to\infty\) since \(\Xi_{j}\to 0\).
Since \(\varpi_{\Gamma}(y)>0\) there exists \(J(x,y)\geq 1\) such that \(\zeta_{j}(y)> \varpi_{\Gamma}(y)/2>0\) for every \(j\geq J(x,y)\).
Let \(j_{0}\) to be the largest \(J(x,y)\) over all pairs \((x,y)\), and the result follows,
\end{proof}

\subsection{Back to varieties}

We now translate this back to the setting of abelian varieties, which is a formality at this point.
We put for complex-valued functions on \(\scrX=\scrX_{n}(p,\ell)\),
\begin{align*}
\bfM
& = \frac{1}{d}U_{\ell},\\
\langle F_{1},F_{2}\rangle_{\varpi}
& = \sum_{x\in \scrX} \varpi(x) F_{1}(x) \bar{F_{2}(x)}
 = \frac{1}{|m|} \langle F_{1},F_{2}\rangle_{m},\\
L_{0}^{2}(\scrX,\varpi)
& = \{F:\scrX\to \C \mid \langle F,\one\rangle_{\varpi} = 0\}.
\end{align*}
So \(\bfM\) is the Markov operator of the random walk (Theorem \ref{theorem:stationary-measure}), with transition probabilities \(\bfM(x,y)=w(x,y)/d\).
Since \(\langle \;,\;\rangle_{\varpi}=|m|^{-1}\langle\;,\;\rangle_{m}\), its adjoint for \(\langle\;,\;\rangle_{\varpi}\) is \(\bfM^{*}=d^{-1}U_{\ell}^{*}\).
Norms on \(\scrX\) are taken with respect to \(\langle\;,\;\rangle_{\varpi}\).
By the intertwining relations of Theorem \ref{theorem:edges} and Theorem \ref{theorem:stationary-measure}, \eqref{eq:Gamma-m-inner-product} and \eqref{eq:Gamma-measure-quotient-m}, for \(f,f_{1},f_{2}\in \scrH^{P}\), we have
\refstepcounter{equation}\label{eq:kernel-graph-transfer}
\begin{align}
\tag{\theequation a}
\langle f_{1}\circ \Phi_{P}, f_{2} \circ \Phi_{P}\rangle_{\varpi} & = \int_{\Gamma \bs G/P} f_{1} \bar{f_{2}} \, d\varpi_{\Gamma},\\
\tag{\theequation b}
\bfM(f\circ \Phi_{P}) & = (\bfM_{\Gamma}f) \circ \Phi_{P},\\
\tag{\theequation c}
\bfM^{*}(f\circ \Phi_{P}) & = (\bfM_{\Gamma}^{*}f) \circ \Phi_{P}.
\end{align}
Since \(\Phi_{P}\) is a bijection, the map \(f\mapsto f\circ \Phi_{P}\) is an isometric isomorphism
\[
(\scrH^{P},\langle \;,\;\rangle_{\varpi_{\Gamma}}) \to (\scrX\to\C,\langle\;,\;\rangle_{\varpi}),
\]
mapping \(\scrH_{0}^{P}\) onto \(L_{0}^{2}(\scrX,\varpi)\).

\subsubsection*{Walks}

From the definition of the graph (Definition \ref{definition:kernel-graph}), for \(x,y\in \scrX\), a walk of length \(j\geq 1\) from \(x\) to \(y\) in the graph \(\scrD_{n}(p,\ell)\) is a sequence \((D_{1},\ldots,D_{j})\) of edges such that \(D_{1}\) leaves \(x\), \(D_{i+1}\) leaves the target of \(D_{i}\) for each \(1\leq i<j\), and the target of \(D_{j}\) is \(y\).
If \(y=x\), the walk is closed.
For \(j\geq 0\), we write \(\bfM^{j}(x,y)\) for the corresponding transition probability of \(\bfM^{j}\), so that \((\bfM^{j}F)(x)= \sum_{y\in \scrX} \bfM^{j}(x,y) F(y)\) for every complex-valued function \(F:\scrX\to\C\).
There are \(w(x,y)=d\bfM(x,y)\) edges from \(x\) to \(y\), the number of walks of length \(j\) from \(x\) to \(y\) is \(d^{j}\bfM^{j}(x,y)\).
Thus, given a starting probability measure \(\mu_{0}\) on \(\scrX\) and \(j\geq 0\), \(\mu_{j}(y)=\sum_{x\in \scrX} \mu_{0}(x) \bfM^{j}(x,y)\) is the law of the random walk after \(j\) steps.
This is the same as with convolution, except that we do not have an a priori group structure to use for \(\scrD_{n}(p,\ell)\) hence the random walk has to be defined as a standard Markov chain.

\subsubsection*{Laws}

Let \(\mu_{0}\) be a (starting) probability measure on \(\scrX\), and let \(\zeta\) be the pushforward probability measure \(\Gamma \bs G/P\) under \(\Phi_{P}\), \(\zeta=(\Phi_{P})_{*}\mu_{0}\), so that \(\zeta(\Phi_{P}(x))=\mu_{0}(x)\) for \(x\in \scrX\).
For \(f\in \scrH^{P}\) and \(j\geq 0\), equations \eqref{eq:kernel-graph-transfer} imply by iteration that \(\bfM^{j}(f\circ \Phi_{P})=(\bfM_{\Gamma}^{j}f)\circ\Phi_{P}\).
Moreover, using \eqref{eq:RW-Markov-operator}, we get
\begin{align*}
\sum_{y\in \scrX} &\mu_{j}(y) f(\Phi_{P}(y))\\
&=\sum_{y\in \scrX} \sum_{x\in \scrX}\mu_{0}(x) \bfM^{j}(x,y) f(\Phi_{P}(y))\\
&=\sum_{x\in \scrX} \mu_{0}(x)\left(\sum_{y\in \scrX} \bfM^{j}(x,y) f(\Phi_{P}(y))\right)\\
&=\sum_{x\in \scrX} \mu_{0}(x)\bigl((\bfM^{j}(f\circ \Phi_{P}))(x)\bigr)
=\sum_{x\in \scrX} \zeta(\Phi_{P}(x))(\bfM_{\Gamma}^{j}f)(\Phi_{P}(x))\\
&=\sum_{\Gamma z \in \Gamma \bs G/P} \zeta(\Gamma z)(\bfM_{\Gamma}^{j}f)(\Gamma z)
 = \int_{\Gamma \bs G/P} \bfM_{\Gamma}^{j} f \, d\zeta\\
& = \int_{\Gamma \bs G/P} f \, d(\zeta \ast \mu_{PaP}^{\ast j}).
\end{align*}
We can use the test function \(f=\one_{\{\Phi_{P}(y)\}}\) for \(y\in \scrX\).
Since \(\Phi_{P}\) is bijective, \(\one_{\{\Phi_{P}(y)\}}(\Phi_{P}(x))=\one_{\{y\}}(x)\), and we obtain
\begin{equation}
\label{eq:kernel-graph-law-j}
\mu_{j}(y) = (\zeta \ast \mu_{PaP}^{\ast j})(\Phi_{P}(y))\quad (y\in \scrX).
\end{equation}
In particular, if \(\mu_{0}\) is the point mass at \(x_{0}\in \scrX\), and we write \(\zeta_{j}^{\Gamma z}=\delta_{\Gamma z} \ast \mu_{PaP}^{\ast j}\) for the law of the random walk after \(j\) steps on \(\Gamma \bs G/P\) starting at \(\Gamma z=\Phi_{P}(x)\),
\begin{equation}
\label{eq:kernel-graph-transition-j}
\bfM^{j}(x,y) = \zeta_{j}^{\Phi_{P}(x)} (\Phi_{P}(y))\quad (x,y\in \scrX).
\end{equation}

We can now state the spectral gap theorem directly on the isogeny graph, and in view of our explanations, the proof is immediate.
Theorem \ref{theorem:spectral-gap-isogeny-graph} below follows immediately from Theorem \ref{theorem:spectral-gap-G}.

\begin{thm}[Spectral gap and mixing]
\label{theorem:spectral-gap-isogeny-graph}
\begin{enumerate}[auto]
\item \emph{Powers.}
The subspace \(L_{0}^{2}(\scrX,\varpi)\) is stable under \(\bfM\) and \(\bfM^{*}\), and for every \(j\geq 1\),
\[
\lVert \bfM^{j}|_{L_{0}^{2}(\scrX,\varpi)}\rVert
=\lVert (\bfM^{*})^{j}|_{L_{0}^{2}(\scrX,\varpi)}\rVert\leq c_{n}(\ell)\Xi_{j}^{n}.
\]

\item \emph{Eigenvalues.}
The eigenvalue \(d\) of \(U_{\ell}\) has algebraic multiplicity \(1\), and every other eigenvalue \(\theta\in\C\) of \(U_{\ell}\) satisfies
\[
|\theta| \leq d \cdot \ell^{-n/2} = \ell^{n^{2}/2}.
\]

\item \emph{Mixing.}
For every probability measure \(\mu_{0}\) on \(\scrX\), if \(\mu_{j}\) is the law of the random walk at step \(j\), we have
\[
\sum_{y\in \scrX} |\mu_{j}(y)-\varpi(y)| \leq c_{n}(\ell) \, \Xi_{j}^{n} \, \left( \sum_{x\in \scrX} \frac{\mu_{0}(x)^{2}}{\varpi(x)}-1\right)^{1/2}.
\]

\item \emph{Connectivity.}
There exists an integer \(j_{0}\) such that for every \(j\geq j_{0}\) and all vertices \(x,y\), there is a walk of length \(j\) from \(x\) to \(y\) in \(\scrD_{n}(p,\ell)\).
In particular, the graph is strongly connected and aperiodic, and \(\varpi\) is its unique stationary probabiliry measure.
\end{enumerate}
\end{thm}

\printbibliography

\end{document}